\documentclass{article}

\usepackage[letterpaper, margin=1in]{geometry}
\usepackage{amsmath,amssymb}
\usepackage{bm}
\usepackage{booktabs}
\usepackage{multirow}
\usepackage{graphicx}
\usepackage[amsmath,thmmarks]{ntheorem}
\usepackage{authblk}
\usepackage{xcolor}
\usepackage{comment}
\definecolor{darkgreen}{rgb}{0.0,0.5,0.0}
\usepackage[colorlinks,linkcolor=red,citecolor=darkgreen,urlcolor=blue,hypertexnames=false]{hyperref}
\hypersetup{
  pdftitle={Nonconvex Stochastic Gradient Sampling at Second Order Accuracy via Noise Correction},
}
\usepackage[numbers,square,comma,sort&compress]{natbib}

\newcommand{\Le}{\leqslant}
\newcommand{\Ge}{\geqslant}
\newcommand{\norm}[1]{\lVert #1 \rVert}
\newcommand{\D}{\mathrm{d}}
\newcommand{\widebar}[1]{\overline{#1}}

\newtheorem{theorem}{Theorem}
\newtheorem{lemma}{Lemma}
\newtheorem{assumption}{Assumption}
\newenvironment{proof}[1][Proof]{\par\medskip\noindent\textit{#1.}\ }{\hfill$\square$\par\medskip}

\numberwithin{equation}{section}

\title{Nonconvex Stochastic Gradient Sampling at Second Order Accuracy via Noise Correction}
\author[1]{Xuda Ye}
\author[2]{Yuliang Wang}
\author[1]{Guang Lin}
\author[1]{Cindy Xiangrui Kong}
\affil[1]{Department of Mathematics, Purdue University, West Lafayette, IN 47907}
\affil[2]{Department of Mathematics, Duke University, Durham, NC 27708}
\date{}

\begin{document}
\maketitle

\begin{abstract}
We build a class of stochastic gradient integrators with second order accuracy via noise correction. The integrators multiply the injected Gaussian noise of the stochastic gradient Leimkuhler--Matthews (SGLM) integrator by a noise factor, obtained by applying a scalar function, the noise corrector, to the eigenvalues of an estimate of the covariance of the batch gradient from the same batch. For nonconvex potentials that are strongly convex outside a ball, every noise corrector satisfying a polynomial bound and every batch size $P \Ge 2$, we prove that the numerical bias is of second order in the step size $h$ and that the mean square error of the time average of $N$ samples is bounded by a constant times $(Nh)^{-1} + h^4$. Under Gaussian gradient noise and an additional polynomial bound on the square of the noise corrector, we separate the coefficient of $h^2$ in the numerical bias into explicit terms from discretization and noise correction. In a Bayesian image deblurring problem, the noise correction reduces the errors of SGLM.


\end{abstract}

\section{Introduction}
\label{sec: intro}

Sampling from a target distribution $\pi(x) \propto e^{-U(x)}$ on $\mathbb R^d$ is a basic task in Bayesian inference and statistical physics. When $U$ is a sum over a large data set, only a stochastic gradient $g(x;\xi)$ is affordable, an unbiased estimator of $\nabla U(x)$ computed from a random sample $\xi$ such as a mini-batch. The most popular sampler of this kind is stochastic gradient Langevin dynamics (SGLD) \citep{welling2011bayesian}, the Euler--Maruyama discretization of the overdamped Langevin dynamics with $g$ in place of $\nabla U$. With a step size $h$, the numerical invariant distribution of SGLD, the distribution of its samples in the stationary state, has a bias of first order in $h$ \citep{vollmer2016exploration} with two sources \citep[Corollary~3]{ye2026sglm}: the stochastic gradient error, caused by the gradient noise $g(x;\xi) - \nabla U(x)$, and the discretization error of Euler--Maruyama, which is of first order even with the full gradient \citep{talay1990expansion}.

The stochastic gradient Leimkuhler--Matthews (SGLM) integrator of our earlier work \citep{ye2026sglm} keeps the second order discretization error of the Leimkuhler--Matthews (LM) integrator \citep{leimkuhler2013rational}, and its bias of first order comes from the gradient noise alone. Removing this bias requires a compensation for the gradient noise. The noise corrections studied earlier keep a discretization error of first order or are analyzed only formally, and a bias of second order with stochastic gradients has been obtained only for finite-sum potentials or for a constant covariance of the gradient noise; Section~\ref{sec: related} reviews these works.

We present a general noise correction approach that removes the bias of first order of SGLM. At each step, the batch gradient is the average of $P$ independent stochastic gradients, its covariance is estimated from the same batch, and the injected Gaussian noise is multiplied by a noise factor, obtained by applying a scalar function, the noise corrector, to the eigenvalues of this estimate. The resulting noise-corrected SGLM (NC-SGLM) integrators use twice as many stochastic gradients per step as SGLD with the same batch size. The error analysis requires the noise corrector to satisfy only two explicit bounds, which together form the polynomial bound, and needs no global bound on the covariance of the gradient noise. To the best of our knowledge, our results are the first to establish second order accuracy with a batch covariance correction.

Our proof is built upon the modified discrete Poisson equation developed in \citep{ye2026sglm}. The proof requires the potential $U$ to be strongly convex only outside a ball and the moments of the stochastic gradient to grow at most linearly in $|x|$, together with regularity conditions. The test function $f$ has bounded derivatives of orders $1$ to $4$, while \citep{ye2026sglm} treats Lipschitz test functions. Under these conditions, for every noise corrector satisfying the polynomial bound and every batch size $P \Ge 2$, Theorem~\ref{thm: mse} bounds the mean square error (MSE) of the time average of $N$ samples $(Z_k)_{k \Ge 0}$ of NC-SGLM,
\begin{equation}
    \mathbb E \Biggl[ \biggl| \frac1N \sum_{k=0}^{N-1} f(Z_k) - \pi(f) \biggr|^2 \Biggr] \Le C \Bigl( \frac{1}{Nh} + h^4 \Bigr) ,
    \label{eq: intro mse}
\end{equation}
where $\pi(f) := \int_{\mathbb R^d} f\, \D\pi$ and the constant $C$ does not depend on $N$, $h$, $P$ or the noise corrector. An MSE of $\varepsilon^2$ is then reached with $N$ of order $\varepsilon^{-5/2}$, against $\varepsilon^{-3}$ for SGLD \citep[Theorem~9]{vollmer2016exploration}, which makes NC-SGLM advantageous when a high accuracy is desired. Theorem~\ref{thm: uniform weak} bounds the weak error of NC-SGLM against the overdamped Langevin dynamics uniformly in time. Theorem~\ref{thm: bias} expands the numerical bias $\pi_h(f) - \pi(f)$, where $\pi_h$ is the distribution of the samples of NC-SGLM in the stationary state,
\begin{equation}
    \bigl| \pi_h(f) - \pi(f) - h^2\, \mathsf K^{\mathrm{LM}}(f) \bigr| \Le C \Bigl( \frac{h^2}{P} + h^3 \Bigr) ,
    \label{eq: intro bias}
\end{equation}
where $\mathsf K^{\mathrm{LM}}(f)$ is the coefficient of $h^2$ in the numerical bias of LM with the full gradient. Under Gaussian gradient noise and an additional polynomial bound on the square of the noise corrector, Theorem~\ref{thm: gaussian bias} gives the coefficient of $h^2$ explicitly,
\begin{equation}
    \lim_{h \to 0} \frac{\pi_h(f) - \pi(f)}{h^2} = \mathsf K^{\mathrm{LM}}(f) + \frac1P\, \mathsf K^{\mathrm{SG}}(f) ,
    \label{eq: intro gaussian}
\end{equation}
with a coefficient $\mathsf K^{\mathrm{SG}}(f)$ given by the covariance of the gradient noise. The noise corrector of the covariance-corrected SGLD (CC-SGLD) \citep{das2023utilising} does not satisfy the polynomial bound, and Theorems~\ref{thm: mse}, \ref{thm: uniform weak} and~\ref{thm: bias} extend to the corresponding NC-SGLM integrator when the moments of the gradient noise are bounded uniformly in $x$. The second order accuracy at every batch size $P \Ge 2$ is a limit behavior as $h \to 0$; at a finite step size, the accuracy of NC-SGLM is formally related to the probability of capping, the probability that an eigenvalue of the covariance estimate exceeds $2/h$.

Section~\ref{sec: related} reviews the related works. Section~\ref{sec: integrator} introduces NC-SGLM and the noise correctors and analyzes the bias formally. Section~\ref{sec: results} states the main theorems and compares NC-SGLM with SGLM, and Section~\ref{sec: experiments} presents the numerical experiments. Section~\ref{sec: conclusion} concludes, and the proofs are in the appendices.

\section{Related works}
\label{sec: related}

Variance reduction \citep{dubey2016variance, chatterji2018theory, baker2019control} reduces the stochastic gradient error of SGLD. A noise correction compensates for the gradient noise by reducing the injected noise, with the covariance of the gradient noise in the modified SGLD \citep{vollmer2016exploration} or with an estimate of it from an independent batch in CC-SGLD \citep{das2023utilising}. Stochastic gradient Fisher scoring (SGFS) \citep{ahn2012bayesian} reduces the injected noise with an online average of the empirical covariance of the batch gradients. These variants of SGLD keep the Euler--Maruyama step and its first order discretization error.

For the underdamped Langevin dynamics, stochastic gradient Hamiltonian Monte Carlo (SGHMC) \citep{chen2014stochastic} corrects the injected noise in a scheme of Euler type, and the stochastic gradient UBU (SG-UBU), built on the UBU integrator \citep{sanz2021wasserstein}, has a bias of first order caused by the gradient noise \citep{paulin2026theoretical, lu2025mse}. A bias of second order with stochastic gradients has been obtained only in very special settings. For finite-sum potentials under global convexity, SG-UBU attains it with a forward and a backward sweep over mini-batches of the summands \citep{paulin2025sampling}, and variance-reduced variants of SG-UBU attain it at step sizes below a threshold \citep{lu2025mse}. Adaptive Langevin dynamics attains a bias of second order when the covariance of the gradient noise is constant \citep{sekkat2023minibatching}. These constructions rely on the finite-sum structure of $U$ or on a constant covariance, and do not apply to a general stochastic gradient $g(x;\xi)$.

Apart from these settings, most stochastic gradient integrators studied earlier have a bias of first order, which comes from the stochastic gradient error, the discretization error, or both. In contrast, the noisy gradient integrator (NOGIN) \citep{matthews2018langevin} is a pioneering work that combines a second order discretization of the underdamped Langevin dynamics with a correction of the momentum damping according to the gradient noise. However, the derivation of its bias of second order in $h$ is formal and assumes that the covariance of the gradient noise is known exactly.

A parallel line of work bounds the number of queries to a stochastic or noisy oracle needed to reach a prescribed accuracy \citep{chatterji2022oracle, dalalyan2017user, durmus2019analysis, cheng2018underdamped, huang2024faster, roy2022stochastic, chen2026stochastic}. In these works, the step size, the batch size and the number of iterations are set from the target accuracy and from the constants of the problem, such as the smoothness constant of $U$ and the variance of the gradient noise. In contrast, NC-SGLM is an explicit update whose definition involves no constant of $U$ or of the gradient noise, and the user chooses only the step size, the batch size and the noise corrector.

\section{Noise correction in the SGLM integrator}
\label{sec: integrator}

This section introduces the noise correction of SGLM with a general noise corrector, together with four choices of the noise corrector.
The stochastic gradient $g(x;\xi)$ satisfies the unbiasedness condition $\mathbb E_\xi[g(x;\xi)] = \nabla U(x)$, where $\xi$ is the random variable that carries the randomness of the stochastic gradient, and $\mathbb E_\xi$ is the expectation over $\xi$ at fixed $x$.

\subsection{SGLD and SGLM for the overdamped Langevin dynamics}
\label{subsec: sgld}

The overdamped Langevin dynamics
\begin{equation}
    \D X_t = -\nabla U(X_t)\, \D t + \sqrt2\, \D B_t ,
    \label{eq: overdamped langevin}
\end{equation}
with $(B_t)_{t \Ge 0}$ a standard Brownian motion in $\mathbb R^d$, has the invariant distribution $\pi$. For a batch size $P \Ge 2$, we draw a batch $\bm\xi := \bigl( \xi^{(1)}, \dots, \xi^{(P)} \bigr)$ of $P$ independent copies of $\xi$, and form the batch gradient,
\begin{equation}
	\hat g_P(x;\bm\xi) := \frac1P \sum_{p=1}^P g(x;\xi^{(p)}) \in \mathbb R^d,
	\label{eq: batch gradient}
\end{equation}
where the hat and the subscript $P$ distinguish it from a single stochastic gradient $g(x;\xi)$.

Let $h > 0$ be the step size, and let $(\bm\xi_k)_{k \Ge 0}$ be batches and $(\chi_k)_{k \Ge 0}$ be vectors drawn from $\mathcal N(0, I_d)$ with $I_d$ the $d \times d$ identity matrix, all mutually independent. SGLD is the Euler--Maruyama discretization of \eqref{eq: overdamped langevin} with the batch gradient in place of $\nabla U$,
\begin{equation}
    Z_{k+1} = Z_k - h\, \hat g_P(Z_k;\bm\xi_k) + \sqrt{2h}\, \chi_k .
    \label{eq: sgld}
    \tag{SGLD}
\end{equation}

SGLM is the stochastic gradient version of the LM integrator \citep{leimkuhler2013rational}, and is studied as a variant of SGLD in \citep{ye2026sglm}. Its samples use each Gaussian vector in two consecutive steps,
\begin{equation*}
    Z_{k+1} = Z_k - h\, \hat g_P(Z_k;\bm\xi_k) + \sqrt{\frac h2}\, \bigl( \chi_k + \chi_{k+1} \bigr) ,
\end{equation*}
where the batch gradient $\hat g_P$ is the stochastic gradient of \citep{ye2026sglm}. With $Y_k := Z_k - \sqrt{h/2}\, \chi_k$, SGLM is equivalently the Markov chain $(Y_k)_{k\Ge0}$ in $\mathbb R^{d}$ with the update
\begin{equation}
    Z_k = Y_k + \sqrt{\frac h2}\, \chi_k , \quad
    Y_{k+1} = Y_k - h\, \hat g_P(Z_k;\bm\xi_k) + \sqrt{2h}\, \chi_k .
    \label{eq: sglm}
    \tag{SGLM}
\end{equation}
Although $(Y_k)_{k\Ge0}$ is the Markov chain, the samples that approximate the target distribution are $(Z_k)_{k\Ge0}$. With the full gradient $\nabla U$ in place of $\hat g_P$, \eqref{eq: sglm} is the Markovian form of LM, and the samples have a discretization error of order $h^2$.

\subsection{A general noise correction approach}
\label{subsec: noise correction}

With $v^{\otimes 2} := v v^\top$ for $v \in \mathbb R^d$, the covariance matrix of $g(x;\xi)$ is
\begin{equation}
    \mathcal C(x) := \mathbb E_\xi\Bigl[ \bigl( g(x;\xi) - \nabla U(x) \bigr)^{\otimes 2} \Bigr] \in \mathbb R^{d\times d}.
    \label{eq: covariance}
\end{equation}
With $\mathbb E_{\bm\xi}$ the expectation over the batch at fixed $x$, the covariance of $\hat g_P(x;\bm\xi)$ in \eqref{eq: batch gradient} is
\begin{equation}
	\mathbb E_{\bm\xi}\Bigl[ \bigl( \hat g_P(x;\bm\xi) - \nabla U(x) \bigr)^{\otimes 2} \Bigr] =
	\frac1{P^2}  \sum_{p=1}^P \mathbb E_{\bm\xi}\Bigl[ \bigl( g(x;\xi^{(p)}) - \nabla U(x) \bigr)^{\otimes 2}\Bigr] =
	\frac1{P}\,\mathcal C(x),
	\label{eq: batch covariance}
\end{equation}
where the cross terms vanish since $\xi^{(1)}, \dots, \xi^{(P)}$ are independent and each $g(x;\xi^{(p)}) - \nabla U(x)$ has mean $0$ by the unbiasedness condition. The batch approximation of $\mathcal C(x)/P$ is
\begin{equation}
    \hat{\mathcal C}_P(x;\bm\xi) := \frac1{P(P-1)} \sum_{p=1}^P \bigl( g(x;\xi^{(p)}) - \hat g_P(x;\bm\xi) \bigr)^{\otimes 2} \in \mathbb R^{d\times d} , \qquad \mathbb E_{\bm\xi}\bigl[ \hat{\mathcal C}_P(x;\bm\xi) \bigr] = \frac1P\, \mathcal C(x) ,
    \label{eq: covariance approximation}
\end{equation}
where the identity for the mean follows again from the independence of $\xi^{(1)}, \dots, \xi^{(P)}$.

Noise correction multiplies the Gaussian noise injected in each step by a matrix formed from $\hat{\mathcal C}_P$ through a \emph{noise corrector}, a measurable function $\mathcal S_h : [0,\infty) \to \mathbb R$. The error analysis requires the noise corrector to satisfy the following \emph{polynomial bound}.

\medskip
\noindent\colorbox{gray!10}{\begin{minipage}{\dimexpr\linewidth-2\fboxsep\relax}
For every $h>0$ and $\lambda \Ge 0$, the noise corrector $\mathcal S_h$ satisfies
\begin{equation}
    \bigl| \mathcal S_h(\lambda) - 1 \bigr| \Le \min\Bigl\{ 1, \frac{h\lambda}2 \Bigr\} , \qquad
    \Bigl| \mathcal S_h(\lambda) - 1 + \frac{h\lambda}4 \Bigr| \Le \frac{(h\lambda)^2}8 .
    \label{eq: corrector conditions}
\end{equation}
\end{minipage}}
\medskip

The noise corrector $\mathcal S_h$ acts on the symmetric positive semidefinite matrix $\hat{\mathcal C}_P(x;\bm\xi)$ through its eigenvalues: the noise factor $\mathcal S_h\bigl( \hat{\mathcal C}_P(x;\bm\xi) \bigr) \in \mathbb R^{d\times d}$ has the eigenvectors of $\hat{\mathcal C}_P(x;\bm\xi)$, and each eigenvalue $\lambda$ of $\hat{\mathcal C}_P(x;\bm\xi)$ is replaced by $\mathcal S_h(\lambda)$. The NC-SGLM integrator multiplies the injected noise $\sqrt{2h}\, \chi_k$ of \eqref{eq: sglm} by the noise factor at $Y_k$, and is the Markov chain $(Y_k)_{k\Ge0}$ in $\mathbb R^{d}$ with the update
\begin{equation}
    Z_k = Y_k + \sqrt{\frac h2}\, \chi_k , \quad
    Y_{k+1} = Y_k - h\, \hat g_P(Z_k;\bm\xi_k) + \sqrt{2h}\, \mathcal S_h\bigl( \hat{\mathcal C}_P(Y_k;\bm\xi_k) \bigr) \chi_k ,
    \label{eq: nc sglm}
    \tag{NC-SGLM}
\end{equation}
whose samples are $(Z_k)_{k\Ge0}$. NC-SGLM is thus a class of integrators, one for each noise corrector $\mathcal S_h$. For a test function $f$, the MSE of the time average of $N$ samples is
\begin{equation}
    \mathrm{MSE}(N, h) := \mathbb E \Biggl[ \biggl| \frac1N \sum_{k=0}^{N-1} f(Z_k) - \pi(f) \biggr|^2 \Biggr] ,
    \label{eq: mse}
\end{equation}
where the expectation is over the batches and the Gaussian vectors, from a given initial value $Y_0 \in \mathbb R^d$.

The covariance correction (CC) of CC-SGLD \citep{das2023utilising} is the noise corrector
\begin{equation}
    \mathcal S_h^{\mathrm{CC}}(\lambda) = 1 - \frac{h\lambda}4 ,
    \label{eq: cc corrector}
\end{equation}
with the linear noise factor $I_d - \frac h4\, \hat{\mathcal C}_P(x;\bm\xi)$. The corresponding integrator \eqref{eq: nc sglm} is called CC-SGLM. CC does not satisfy the polynomial bound \eqref{eq: corrector conditions} for $h\lambda > 4$ and amplifies the injected noise for $h\lambda > 8$. With unbounded variance of the gradient noise, the eigenvalues of $\hat{\mathcal C}_P(Y_k;\bm\xi_k)$ can exceed $4/h$ for large $|Y_k|$, which could lead to the instability of CC. CC-SGLD sets the covariance estimate to $0$ at large $|x|$ as a safeguard. We do not employ this safeguard because it introduces a discontinuous correction. CC without safeguard also enables a clearer comparison with other noise correctors.

We further consider three noise correctors, the root correction (RC), the stable correction (SC) and the inverse correction (IC),
\begin{equation}
    \mathcal S_h^{\mathrm{RC}}(\lambda) = \Bigl( 1 - \frac{h\lambda}2 \Bigr)_+^{\frac12} , \qquad
    \mathcal S_h^{\mathrm{SC}}(\lambda) = \Bigl( 1 - \frac{h\lambda}4 \Bigr)_+ , \qquad
    \mathcal S_h^{\mathrm{IC}}(\lambda) = \Bigl( 1 + \frac{h\lambda}4 \Bigr)^{-1} ,
    \label{eq: correctors}
\end{equation}
where $t_+ := \max\{t, 0\}$ for $t \in \mathbb R$. Each of the three noise correctors satisfies the polynomial bound \eqref{eq: corrector conditions} and takes values in $[0,1]$, so that its noise factor never amplifies the injected noise. The corresponding integrators \eqref{eq: nc sglm} are called RC-SGLM, SC-SGLM and IC-SGLM, respectively.

RC is the default choice: when $h\lambda \Le 2$ for every eigenvalue $\lambda$ of $\hat{\mathcal C}_P(Y_k;\bm\xi_k)$, the identity
\begin{equation}
    2h\, \mathcal S_h^{\mathrm{RC}}\bigl( \hat{\mathcal C}_P(Y_k;\bm\xi_k) \bigr)^2 = 2h I_d - h^2\, \hat{\mathcal C}_P(Y_k;\bm\xi_k)
    \label{eq: rc identity}
\end{equation}
holds exactly. For an eigenvalue $\lambda > 2/h$, the positive part sets the corresponding eigenvalue of $\mathcal S_h^{\mathrm{RC}}\bigl( \hat{\mathcal C}_P(Y_k;\bm\xi_k) \bigr)$ to $0$, and we say that $\mathcal S_h^{\mathrm{RC}}\bigl( \hat{\mathcal C}_P(Y_k;\bm\xi_k) \bigr)$ is capped.
SC is CC with the positive part, $\mathcal S_h^{\mathrm{SC}}(\lambda) = \mathcal S_h^{\mathrm{CC}}(\lambda)_+$, so that $\mathcal S_h^{\mathrm{SC}}\bigl( \hat{\mathcal C}_P \bigr) = \mathcal S_h^{\mathrm{CC}}\bigl( \hat{\mathcal C}_P \bigr)$ when $h\lambda \Le 4$ for every eigenvalue $\lambda$ of $\hat{\mathcal C}_P$. IC needs no positive part, and its noise factor is $\mathcal S_h^{\mathrm{IC}}\bigl( \hat{\mathcal C}_P(x;\bm\xi) \bigr) = \bigl( I_d + \frac h4\, \hat{\mathcal C}_P(x;\bm\xi) \bigr)^{-1}$.

Computing the noise factor $\mathcal S_h\bigl( \hat{\mathcal C}_P(x;\bm\xi) \bigr)$ requires in general the eigendecomposition of $\hat{\mathcal C}_P(x;\bm\xi)$, which is expensive in high dimensions.

\subsection{Formal analysis of the second order bias}
\label{subsec: formal analysis}

The numerical biases of SGLD and SGLM are of first order in $h$, and their coefficients of $h$ separate the discretization error from the gradient noise. Let $\mathcal L := \Delta - \nabla U \cdot \nabla$ be the generator of \eqref{eq: overdamped langevin} and $e^{t\mathcal L}$ its semigroup. For a Lipschitz test function $f$, the function
\begin{equation}
    \phi_0(x) := \int_0^\infty \bigl( (e^{t\mathcal L} f)(x) - \pi(f) \bigr)\, \D t , \qquad x \in \mathbb R^d ,
    \label{eq: poisson solution}
\end{equation}
solves the Poisson equation \citep[Section~3.3]{ye2026sglm}
\begin{equation}
    -\mathcal L \phi_0(x) = f(x) - \pi(f) , \qquad x \in \mathbb R^d .
    \label{eq: poisson}
\end{equation}
The Poisson equation is widely used in the analysis of integrators for stochastic differential equations \citep{mattingly2010convergence, ye2026mse}. When the variance of the gradient noise is bounded uniformly in $x$, our earlier work \citep{ye2026sglm} proves the existence of the numerical invariant distributions $\pi_h^{\mathrm{SGLD}}$ and $\pi_h^{\mathrm{SGLM}}$ of SGLD and SGLM, and derives the explicit coefficients of $h$ in their numerical biases \citep[Corollaries~3 and~2]{ye2026sglm}. With the batch gradient $\hat g_P$, whose covariance is $\mathcal C/P$ by \eqref{eq: batch covariance}, the coefficients are
\begin{align}
    \lim_{h\to0} \frac{\pi_h^{\mathrm{SGLD}}(f) - \pi(f)}{h} & = \frac12\, \pi\bigl( \nabla^2 \phi_0 : \nabla^2 U \bigr) + \frac1{2P}\, \pi\bigl( \nabla^2 \phi_0 : \mathcal C \bigr) ,
    \label{eq: sgld bias} \\
    \lim_{h\to0} \frac{\pi_h^{\mathrm{SGLM}}(f) - \pi(f)}{h} & = \frac1{2P}\, \pi\bigl( \nabla^2 \phi_0 : \mathcal C \bigr) ,
    \label{eq: sglm bias}
\end{align}
where $:$ denotes the full contraction of matrices. In \eqref{eq: sgld bias}, the term with $\nabla^2 U$ comes from the error of the Euler--Maruyama discretization and remains with the full gradient, and the term with $\mathcal C$ comes from the gradient noise. SGLM removes the term with $\nabla^2 U$, since LM has a discretization error of second order, and the coefficient \eqref{eq: sglm bias} of SGLM comes from the gradient noise alone.

The term with $\mathcal C$ in \eqref{eq: sglm bias} reflects a broken fluctuation--dissipation relation \citep{kubo1966fluctuation}: the overdamped Langevin dynamics keeps $\pi$ invariant by the balance between the drift $-\nabla U \cdot \nabla$ and the diffusion $\Delta$ in $\mathcal L$. In a step of SGLM from $Y_k$, the batch noise $\hat g_P(Z_k;\bm\xi_k) - \nabla U(Z_k)$ has mean $0$ given $Y_k$ and $\chi_k$, and the term $-h\, (\hat g_P(Z_k;\bm\xi_k) - \nabla U(Z_k))$ that it contributes to the step $Y_{k+1} - Y_k$ has, by \eqref{eq: batch covariance} at $x = Z_k$, the covariance
\begin{equation}
    h^2\, \mathbb E_{\bm\xi_k}\Bigl[ \bigl( \hat g_P(Z_k;\bm\xi_k) - \nabla U(Z_k) \bigr)^{\otimes 2} \Bigr] = \frac{h^2}{P}\, \mathcal C(Z_k) ,
    \label{eq: batch noise covariance}
\end{equation}
which is $h^2\, \mathcal C(Y_k)/P$ up to higher order terms. This covariance adds the diffusion $\frac{h}{2P}\, \mathcal C : \nabla^2$ to $\mathcal L$ without a matching drift, and the linear response to this extra diffusion gives the coefficient \eqref{eq: sglm bias}.

Noise correction restores the fluctuation--dissipation relation by reducing the injected noise. Given $Y_k$ and $\bm\xi_k$, the injected noise $\sqrt{2h}\, \mathcal S_h\bigl( \hat{\mathcal C}_P(Y_k;\bm\xi_k) \bigr) \chi_k$ of NC-SGLM has the covariance $2h\, \mathcal S_h\bigl( \hat{\mathcal C}_P(Y_k;\bm\xi_k) \bigr)^2$. By the polynomial bound \eqref{eq: corrector conditions} and the mean in \eqref{eq: covariance approximation}, up to a term of order $h^3$,
\begin{equation}
    \mathbb E_{\bm\xi_k}\Bigl[ 2h\, \mathcal S_h\bigl( \hat{\mathcal C}_P(Y_k;\bm\xi_k) \bigr)^2 \Bigr] = 2h I_d - \frac{h^2}{P}\, \mathcal C(Y_k) .
    \label{eq: injected covariance}
\end{equation}
Up to higher order terms, the reduction $h^2\, \mathcal C(Y_k)/P$ in \eqref{eq: injected covariance} cancels the covariance \eqref{eq: batch noise covariance}. The other terms of the step leave this cancellation intact: the noise correction $\sqrt{2h}\, \bigl( \mathcal S_h( \hat{\mathcal C}_P(Y_k;\bm\xi_k) ) - I_d \bigr) \chi_k$ is of order $h$ by the bound on $|\mathcal S_h(\lambda) - 1|$ in the polynomial bound \eqref{eq: corrector conditions}, with a coefficient independent of $\chi_k$ given $Y_k$, and the batch noise has mean $0$ given $Y_k$ and $\chi_k$, so that their products with the other terms of the step have expectations of higher order. The extra diffusion of SGLM is thus removed, the coefficient \eqref{eq: sglm bias} vanishes for NC-SGLM, and the bias of NC-SGLM is formally of second order, the order of the discretization error of LM. RC exactly restores the fluctuation--dissipation relation: when $\mathcal S_h^{\mathrm{RC}}\bigl( \hat{\mathcal C}_P(Y_k;\bm\xi_k) \bigr)$, with $\mathcal S_h^{\mathrm{RC}}$ in \eqref{eq: correctors}, is not capped for almost every batch $\bm\xi_k$, \eqref{eq: rc identity} gives \eqref{eq: injected covariance} without the term of order $h^3$.

In \eqref{eq: nc sglm}, the batch gradient is evaluated at $Z_k$ and the noise factor at $Y_k$, so the stochastic gradients of each batch $\bm\xi_k$ are evaluated at both points, and NC-SGLM uses twice as many stochastic gradients as \eqref{eq: sglm} with the same batch size. Evaluating the noise factor at $Y_k$ keeps the mean of the step: since $Y_k$ and $\bm\xi_k$ are independent of $\chi_k$, the noise correction has mean $0$ given $Y_k$, and the step of NC-SGLM has the mean of the step of \eqref{eq: sglm}. Evaluated at $Z_k$, the noise factor would depend on $\chi_k$, and the noise correction would in general shift the mean of the step and leave a bias of first order.

SGHMC \citep{chen2014stochastic} and SGFS \citep{ahn2012bayesian} also reduce the injected noise to restore the fluctuation--dissipation relation, and neither work provides an error analysis of its scheme.

\section{Error analysis results}
\label{sec: results}

This section states the bound on the MSE of NC-SGLM in Theorem~\ref{thm: mse}, the uniform-in-time weak error in Theorem~\ref{thm: uniform weak} and the expansion of the numerical bias in Theorem~\ref{thm: bias}. It then compares these results with those of SGLM and bounds the probability of capping in Theorem~\ref{thm: capping}. Finally, it gives the explicit coefficient of $h^2$ under Gaussian noise in Theorem~\ref{thm: gaussian bias}. The proofs are in Appendices~\ref{app: mse}--\ref{app: gaussian}.

\subsection{Notations and assumptions}
\label{subsec: assumptions}

The Euclidean norm on $\mathbb R^d$ is $|\cdot|$, and $\norm{\cdot}$ is the operator norm of matrices and tensors, such as the derivative $\nabla^i U(x)$ of order $i$. We write $\norm{\nabla^i \varphi}_\infty := \sup_{x \in \mathbb R^d} \norm{\nabla^i \varphi(x)}$ for a function $\varphi$. For tensors $T$ and $T'$ of the same order, $T : T'$ is their full contraction, which extends the contraction of matrices in \eqref{eq: sglm bias}. For $v \in \mathbb R^d$ and an integer $j \Ge 1$, the tensor power $v^{\otimes j}$ is the tensor of order $j$ with entries $v_{i_1} \cdots v_{i_j}$, which extends $v^{\otimes 2} = v v^\top$. For symmetric matrices $A$ and $B$, $A \succeq B$ means that $A - B$ is positive semidefinite. When the chain $(Y_k)_{k \Ge 0}$ of \eqref{eq: nc sglm} has a unique invariant distribution $\mu_h$, the distribution of $Z_k$ when $Y_k$ is distributed as $\mu_h$ is
\begin{equation}
    \pi_h := \mu_h * \mathcal N\Bigl( 0, \frac h2\, I_d \Bigr) .
    \label{eq: numerical invariant}
\end{equation}
Although $(Z_k)_{k \Ge 0}$ does not form a Markov chain, we refer to $\pi_h$ as the numerical invariant distribution of NC-SGLM, as the MSE in \eqref{eq: mse} is computed with respect to $(Z_k)_{k \Ge 0}$.

The analysis uses the following assumptions on the potential, the test function and the stochastic gradient.

\begin{assumption}
\label{ass: U}
For a constant $M > 0$, $U \in C^8(\mathbb R^d)$ satisfies
\begin{equation}
    |\nabla U(0)| \Le M , \qquad \max_{2 \Le i \Le 8}\, \norm{\nabla^i U(x)} \Le M , \qquad \forall x \in \mathbb R^d ,
    \label{eq: U bounds}
\end{equation}
and there are constants $m > 0$ and $R \Ge 0$ such that $\nabla^2 U(x) \succeq m I_d$ for $|x| \Ge R$.
\end{assumption}

\begin{assumption}
\label{ass: f}
For a constant $L > 0$, $f \in C^4(\mathbb R^d)$ satisfies
\begin{equation}
    \max_{1 \Le j \Le 4}\, \norm{\nabla^j f(x)} \Le L , \qquad \forall x \in \mathbb R^d .
    \label{eq: f bounds}
\end{equation}
\end{assumption}

\begin{assumption}
\label{ass: g}
For every $\xi$, $g(\cdot;\xi) \in C^2(\mathbb R^d)$, with $(x,\xi) \mapsto \nabla g(x;\xi)$ measurable, and, with the constant $M$ of Assumption~\ref{ass: U}, for every $x \in \mathbb R^d$,
\begin{equation}
    \Big(\mathbb E_\xi\bigl[ |g(x;\xi)|^{24} \bigr]\Big)^{\frac1{24}} \Le M (1 + |x|) , \qquad
    \mathbb E_\xi\biggl[ \sup_{|x'-x| \Le 1} \norm{\nabla g(x';\xi)}^2 \biggr] \Le M^2 .
    \label{eq: g bounds}
\end{equation}
The Laplacian $\Delta \mathcal C$ of the covariance in \eqref{eq: covariance}, with entries $(\Delta \mathcal C)_{ij} = \sum_{k=1}^d \partial_k^2 \mathcal C_{ij}$, satisfies, for every $x \in \mathbb R^d$,
\begin{equation}
    \norm{\Delta \mathcal C(x)} \Le M (1 + |x|)^2 .
    \label{eq: covariance laplacian}
\end{equation}
\end{assumption}

Assumption~\ref{ass: U} is \citep[Assumption~1]{ye2026sglm} with the bound on $\nabla^8 U$ added. Compared with \citep[Assumption~2]{ye2026sglm}, Assumption~\ref{ass: g} requires $g(\cdot;\xi) \in C^2(\mathbb R^d)$ instead of $C^1(\mathbb R^d)$, the moment of order $24$ instead of $12$ and the bound \eqref{eq: covariance laplacian}, and drops the bound on the variance of the gradient noise uniform in $x$: the gradient noise may grow linearly in $|x|$ and its covariance quadratically. In particular, Assumption~\ref{ass: g} covers the stochastic gradient $g(x;\xi) = (1 + \xi) \nabla U(x)$ of the random potential $(1 + \xi) U(x)$ with $\mathbb E \xi = 0$ and $\mathbb E |\xi|^{24} < \infty$, with $M$ replaced by a constant depending only on $M$, $d$ and $\mathbb E |\xi|^{24}$.

Throughout, $C$ denotes a positive constant depending only on $m$, $M$, $R$ and $d$, which changes from line to line, and $h_0 \in (0,1]$ an upper bound on $h$ with the same dependence. Since the polynomial bound \eqref{eq: corrector conditions} involves no parameters other than $h$ and $\lambda$, $C$ and $h_0$ do not depend on the noise corrector. The notation $\mathcal O(\cdot)$ denotes a term bounded by $C$ times its argument. Throughout this section, $\mathcal S_h$ is a noise corrector satisfying the polynomial bound \eqref{eq: corrector conditions}.

\subsection{MSE and uniform-in-time weak error}
\label{subsec: theorems}

Theorem~\ref{thm: mse} bounds the MSE \eqref{eq: mse} of NC-SGLM from a given initial value $Y_0$.

\begin{theorem}
\label{thm: mse}
Under Assumptions~\ref{ass: U}--\ref{ass: g}, there are $h_0 \in (0,1]$ and $C$, depending only on $m$, $M$, $R$ and $d$, such that for every $h \in (0,h_0]$, every batch size $P \Ge 2$, every $N \Ge 1$ and every $Y_0 \in \mathbb R^d$, the MSE \eqref{eq: mse} of the samples of \eqref{eq: nc sglm} satisfies
\begin{equation}
    \mathrm{MSE}(N, h) \Le C L^2 \biggl[ \bigl( 1 + |Y_0| \bigr)^2 \frac{1}{Nh} + \bigl( 1 + |Y_0| \bigr)^{12} h^4 \biggr] .
    \label{eq: mse bound}
\end{equation}
\emph{(Proof in Appendix~\ref{app: mse}.)}
\end{theorem}

For LM with the full gradient and a Lipschitz test function, \citep[Theorem~3]{ye2026sglm} gives a bound of the same form with $h^4 \log^2\frac1h$ in place of $h^4$; for NC-SGLM, \eqref{eq: mse bound} holds at every batch size $P \Ge 2$. Theorem~\ref{thm: mse} shows that NC-SGLM has second order accuracy in the MSE. With $h$ of order $\varepsilon^{1/2}$ and $N$ of order $\varepsilon^{-5/2}$, the MSE is $\mathcal O(\varepsilon^2)$ as $\varepsilon \to 0$ already with $P = 2$, at the cost of $N$ steps with $2P$ stochastic gradients each, that is, $\mathcal O(\varepsilon^{-5/2})$ stochastic gradients.

For $Y_0 \in \mathbb R^d$, let $(Y_0(t))_{t \Ge 0}$ be the solution of the overdamped Langevin dynamics \eqref{eq: overdamped langevin} with the initial value $Y_0(0) = Y_0$. Theorem~\ref{thm: uniform weak} compares the law of $Z_n$ with the law of $Y_0(nh)$, uniformly in $n$.

\begin{theorem}
\label{thm: uniform weak}
Under Assumptions~\ref{ass: U}--\ref{ass: g}, there are $h_0 \in (0,1]$, $C$ and $\lambda > 0$, depending only on $m$, $M$, $R$ and $d$, such that for every $h \in (0,h_0]$, every batch size $P \Ge 2$, every $n \Ge 0$ and every $Y_0 \in \mathbb R^d$, the samples of \eqref{eq: nc sglm} and the solution $(Y_0(t))_{t \Ge 0}$ of \eqref{eq: overdamped langevin} from $Y_0$ satisfy
\begin{equation}
    \bigl| \mathbb E[f(Z_n)] - \mathbb E[f(Y_0(nh))] \bigr| \Le C L \Bigl[ \bigl( 1 + |Y_0| \bigr)^6 e^{-\lambda nh}\, h + h^2 \Bigr] .
    \label{eq: uniform weak}
\end{equation}
\emph{(Proof in Appendix~\ref{app: uniform}.)}
\end{theorem}

The term of first order in \eqref{eq: uniform weak} decays exponentially in the time $nh$, and it is at most $h^2$ once $nh \Ge \lambda^{-1} \log((1 + |Y_0|)^6/h)$. For LM with the full gradient, the weak error has an expansion of the same form, in which the coefficient of $h$ decays exponentially in time \citep[Theorems~3.1 and~3.2]{leimkuhler2014long}.

\subsection{Numerical bias}
\label{subsec: bias}

Theorem~\ref{thm: bias} identifies the leading term of the numerical bias $\pi_h(f) - \pi(f)$.

\begin{theorem}
\label{thm: bias}
Under Assumptions~\ref{ass: U}--\ref{ass: g}, there are $h_0 \in (0,1]$ and $C$, depending only on $m$, $M$, $R$ and $d$, such that for every $h \in (0,h_0]$ and every batch size $P \Ge 2$, the chain $(Y_k)_{k \Ge 0}$ of \eqref{eq: nc sglm} has a unique invariant distribution $\mu_h$, and $\pi_h$ in \eqref{eq: numerical invariant} satisfies
\begin{equation}
    \biggl| \pi_h(f) - \pi(f) - \frac{h^2}{24}\, \pi\bigl( \nabla^3 \phi_0 : \nabla^3 U \bigr) \biggr| \Le C L \Bigl( \frac{h^2}{P} + h^3 \Bigr) ,
    \label{eq: bias}
\end{equation}
where $\phi_0$ is the solution \eqref{eq: poisson solution} of the Poisson equation \eqref{eq: poisson}. \emph{(Proof in Appendix~\ref{app: bias}.)}
\end{theorem}

The bound \eqref{eq: bias} also implies
\begin{equation}
    \varlimsup_{h \to 0}\, \biggl| \frac{\pi_h(f) - \pi(f)}{h^2} - \frac1{24}\, \pi\bigl( \nabla^3 \phi_0 : \nabla^3 U \bigr) \biggr| \Le \frac{C L}{P} .
    \label{eq: bias limit}
\end{equation}
The full gradient $g = \nabla U$ satisfies Assumption~\ref{ass: g}, and with it $\hat{\mathcal C}_P = 0$ and $\mathcal S_h(0) = 1$ by the polynomial bound \eqref{eq: corrector conditions}, so that NC-SGLM is LM for every batch size $P \Ge 2$. Letting $P \to \infty$ in \eqref{eq: bias} gives, for the numerical invariant distribution $\pi_h^{\mathrm{LM}}$ of LM,
\begin{equation}
    \biggl| \pi_h^{\mathrm{LM}}(f) - \pi(f) - \frac{h^2}{24}\, \pi\bigl( \nabla^3 \phi_0 : \nabla^3 U \bigr) \biggr| \Le C L h^3 ,
    \label{eq: lm bias}
\end{equation}
while \citep[Theorem~4]{ye2026sglm} bounds $|\pi_h^{\mathrm{LM}}(f) - \pi(f)|$ by $C \norm{\nabla f}_\infty h^2 \log\frac1h$ for a Lipschitz test function. Hence, the leading term $\frac{h^2}{24}\, \pi(\nabla^3 \phi_0 : \nabla^3 U)$ in \eqref{eq: bias} comes exactly from the discretization of LM, while the remaining term of order $h^2$ is bounded with the coefficient $C L/P$.

Theorems~\ref{thm: mse}, \ref{thm: uniform weak} and~\ref{thm: bias} do not cover CC-SGLM, since $\mathcal S_h^{\mathrm{CC}}$ in \eqref{eq: cc corrector} does not satisfy the polynomial bound \eqref{eq: corrector conditions}. When the gradient noise satisfies, for every $x \in \mathbb R^d$,
\begin{equation}
    \mathbb E_\xi\bigl[ |g(x;\xi) - \nabla U(x)|^{24} \bigr] \Le M^{24} ,
    \label{eq: bounded noise}
\end{equation}
these three theorems also hold for CC-SGLM. We omit the proof for convenience.

Applying the noise correction to SGLD gives the noise-corrected SGLD (NC-SGLD) integrator
\begin{equation}
    Z_{k+1} = Z_k - h\, \hat g_P(Z_k;\bm\xi_k) + \sqrt{2h}\, \mathcal S_h\bigl( \hat{\mathcal C}_P(Z_k;\bm\xi_k) \bigr) \chi_k ,
    \label{eq: nc sgld}
    \tag{NC-SGLD}
\end{equation}
in which the noise factor and the batch gradient are evaluated at the same point $Z_k$. Under Assumptions~\ref{ass: U}--\ref{ass: g}, we can also prove that the numerical invariant distribution $\pi_h^{\text{NC-SGLD}}$ of \eqref{eq: nc sgld} satisfies
\begin{equation}
    \lim_{h \to 0} \frac{\pi_h^{\text{NC-SGLD}}(f) - \pi(f)}{h} = \frac12\, \pi\bigl( \nabla^2 \phi_0 : \nabla^2 U \bigr) .
    \label{eq: nc sgld bias}
\end{equation}
The right side is the term of the Euler--Maruyama discretization in \eqref{eq: sgld bias}: the noise correction removes the term of the gradient noise, and NC-SGLD remains of first order. We omit the proof, which is similar to those for NC-SGLM, due to the page limit.

Among earlier analysis results, those for NOGIN \citep{matthews2018langevin} and CC-SGLD \citep{das2023utilising} are the closest to ours. NOGIN is implemented with an estimate of the covariance from the batch gradients, while its bias of second order is derived formally, with the exact covariance. In contrast, Assumptions~\ref{ass: U} and~\ref{ass: f} specify the orders of the derivatives of $U$ and $f$ that our analysis requires, and Theorem~\ref{thm: bias} separates the error of the discretization from that of the batch noise. For CC-SGLD, \citep[Theorem~10]{das2023utilising} bounds the Kullback--Leibler divergence between the joint laws of the first $N$ samples of CC-SGLD and of the Euler--Maruyama discretization with the full gradient. Since CC-SGLD uses the Euler--Maruyama step, its bias remains of first order.

\subsection{Comparison to the results of SGLM and capping probability}
\label{subsec: comparison}

The numerical bias of NC-SGLM has an error structure different from that of SGLM, which leads to a different choice of the step size $h$ and the batch size $P$. When the variance of the gradient noise is bounded uniformly in $x$, \citep[Theorem~4]{ye2026sglm} applied to $\hat g_P$ in \eqref{eq: batch gradient}, whose variance is $1/P$ times that of $g$, gives
\begin{equation}
    \bigl| \pi_h^{\mathrm{SGLM}}(f) - \pi(f) \bigr| \Le C L \Bigl( \frac hP + h^2 \log\frac1h \Bigr) ,
    \label{eq: sglm bound}
\end{equation}
where $h/P$ comes from the variance of the stochastic gradient. In comparison, $\pi_h^{\mathrm{SGLD}}$ satisfies \citep[Theorem~5]{ye2026sglm}
\begin{equation}
    \bigl| \pi_h^{\mathrm{SGLD}}(f) - \pi(f) \bigr| \Le C L h ,
    \label{eq: sgld bound}
\end{equation}
where the term with $\nabla^2 U$ in \eqref{eq: sgld bias} remains at every batch size. Hence the advantage of SGLM over SGLD lies mainly at large batch sizes. Moreover, each unit of time costs $P/h$ evaluations of the stochastic gradient in SGLM, so halving $h$ and doubling $P$ have the same cost and both halve the term $h/P$ in \eqref{eq: sglm bound}.

For NC-SGLM, each unit of time costs $2P/h$ evaluations of the stochastic gradient. Halving $h$ divides the leading term and the bound in \eqref{eq: bias} by at least $4$, while doubling $P$ only halves the term $C L h^2/P$ of the bound and leaves the leading term unchanged. Hence, to achieve a sufficiently high accuracy, NC-SGLM favors a small step size $h$ rather than a large batch size $P$. Like the second order accuracy at every batch size $P \Ge 2$ in Theorems~\ref{thm: mse} and~\ref{thm: bias}, this comparison describes a limit behavior as $h \to 0$.

At a finite step size, NC-SGLM is not always more accurate than SGLM. When $h$ is moderately large, the remainder in \eqref{eq: bias} can be non-negligible.
Intuitively, NC-SGLM should be more accurate than SGLM at a given step size when its noise correction restores the fluctuation--dissipation relation. For RC, \eqref{eq: rc identity} holds in the step $k$ exactly when $\mathcal S_h^{\mathrm{RC}}\bigl( \hat{\mathcal C}_P(Y_k;\bm\xi_k) \bigr)$ is not capped. With $\lambda_{\max}$ the largest eigenvalue of a symmetric matrix, $\mathcal S_h^{\mathrm{RC}}\bigl( \hat{\mathcal C}_P(Y_k;\bm\xi_k) \bigr)$ is capped exactly when
\begin{equation}
    \lambda_{\max}\bigl( \hat{\mathcal C}_P(Y_k;\bm\xi_k) \bigr) > \frac2h ,
    \label{eq: capping condition}
\end{equation}
and the estimate $h^2\, \hat{\mathcal C}_P(Y_k;\bm\xi_k)$ of the covariance of the batch noise then exceeds the covariance $2h I_d$ of the injected noise along the eigenvectors of $\hat{\mathcal C}_P(Y_k;\bm\xi_k)$ with eigenvalues above $2/h$. The condition \eqref{eq: capping condition} applies to every noise corrector satisfying the polynomial bound, through the remainder in \eqref{eq: corrector conditions}: $\mathcal S_h(\lambda) - 1$ differs from its first order term $-\frac{h\lambda}4$ by at most $\frac{(h\lambda)^2}8$, which is smaller than $\frac{h\lambda}4$ exactly when $h\lambda < 2$. Under \eqref{eq: capping condition}, this bound no longer separates the first order term from the remainder along the eigenvectors with eigenvalues above $2/h$, and the cancellation described after \eqref{eq: injected covariance} can fail.

To predict whether NC-SGLM is more accurate than SGLM at a given step size, one can therefore estimate the probability of \eqref{eq: capping condition}: the smaller this probability, the more often the fluctuation--dissipation relation holds. Theorem~\ref{thm: capping} bounds this probability with $Y_k$ replaced by a sample of $\pi$.

\begin{theorem}
\label{thm: capping}
Under Assumptions~\ref{ass: U} and \ref{ass: g}, let $\mathbb P_{\bm\xi}$ be the probability over the batch $\bm\xi$ at fixed $x$. There is $C$, depending only on $m$, $M$, $R$ and $d$, such that for every $h \in (0,1]$ and every batch size $P \Ge 2$, the largest eigenvalue $\lambda_{\max}$ of the batch approximation $\hat{\mathcal C}_P$ in \eqref{eq: covariance approximation} satisfies
\begin{equation}
    \int_{\mathbb R^d} \mathbb P_{\bm\xi}\biggl( \lambda_{\max}\bigl( \hat{\mathcal C}_P(x;\bm\xi) \bigr) > \frac2h \biggr)\, \pi(x)\, \D x \Le C \biggl( \frac{h}{\sqrt P\, (P-1)} \biggr)^{12} .
    \label{eq: capping probability}
\end{equation}
\emph{(Proof in Appendix~\ref{app: capping}.)}
\end{theorem}

The bound \eqref{eq: capping probability} decreases as $h^{12}$ in $h$, but as $P^{-18}$ in $P$. At a fixed cost of $2P/h$ evaluations of the stochastic gradient per unit of time, $h/(\sqrt P\, (P-1))$ is proportional to $\sqrt P/(P-1)$, so the bound decreases as $P$ increases. Hence, at a finite step size, $h$ is not the only parameter to reduce: the batch size $P$ also needs to be large enough for \eqref{eq: capping condition} to be rare. The relation between the probability of \eqref{eq: capping condition} and the accuracy of NC-SGLM is only formal, and a rigorous comparison between NC-SGLM and SGLM at a finite step size is beyond the scope of this paper.

\subsection{Explicit coefficients under Gaussian noise}
\label{subsec: gaussian noise}

The bound \eqref{eq: bias limit} determines the coefficient of $h^2$ in the numerical bias of NC-SGLM only up to a term bounded by $C L/P$. When the gradient noise is Gaussian, this coefficient can be computed explicitly. Define the LM coefficient, the coefficient of $h^2$ in \eqref{eq: lm bias}, by
\begin{equation}
    \mathsf K^{\mathrm{LM}}(f) := \frac1{24}\, \pi\bigl( \nabla^3 \phi_0 : \nabla^3 U \bigr) ,
    \label{eq: lm coefficient}
\end{equation}
where $\phi_0$ depends on $f$ through \eqref{eq: poisson solution}. When $U$ is a quadratic potential, the coefficient is immediately $0$. In terms of $\nabla^2\phi_0$, the coefficient can be equivalently expressed as
\begin{equation}
    \mathsf K^{\mathrm{LM}}(f) = \frac1{24}\, \pi\Big(\nabla^2\phi_0:\big( (\nabla U\cdot\nabla)\nabla^2U - \nabla^2\Delta U \big) \Big),
    \label{eq: lm coefficient hessian}
\end{equation}
where $((\nabla U\cdot\nabla)\nabla^2U)_{ij} = \nabla U \cdot \nabla \partial_i \partial_j U$ and $(\nabla^2\Delta U)_{ij} = \partial_i \partial_j \Delta U$.

The explicit coefficient requires the square of the noise corrector to match the reduction of the injected covariance up to terms of order $(h\lambda)^3$. In this subsection, we also require the noise corrector to satisfy the following \emph{additional polynomial bound}.

\medskip
\noindent\colorbox{gray!10}{\begin{minipage}{\dimexpr\linewidth-2\fboxsep\relax}
For every $h > 0$ and $\lambda \Ge 0$, the noise corrector $\mathcal S_h$ additionally satisfies
\begin{equation}
    \Bigl| \mathcal S_h(\lambda)^2 - 1 + \frac{h\lambda}2 \Bigr| \Le \frac{(h\lambda)^3}8 .
    \label{eq: corrector square}
\end{equation}
\end{minipage}}
\medskip

Among the four noise correctors of \eqref{eq: cc corrector} and \eqref{eq: correctors}, only RC satisfies the additional polynomial bound \eqref{eq: corrector square}.
Furthermore, we assume the stochastic gradient $g(x;\xi)$ has the Gaussian form in Assumption~\ref{ass: gaussian}.

\begin{assumption}
\label{ass: gaussian}
The stochastic gradient is
\begin{equation}
    g(x;\xi) = \nabla U(x) + \eta(x)\, \xi,
    \label{eq: gaussian noise}
\end{equation}
with $\xi \sim \mathcal N(0,I_d)$ and $\eta \in C^4(\mathbb R^d; \mathbb R^{d\times d})$ satisfying, with the constant $M$ of Assumption~\ref{ass: U},
\begin{equation}
    \max_{0 \Le i \Le 4}\, \norm{\nabla^i \eta(x)} \Le M , \qquad \forall x \in \mathbb R^d .
    \label{eq: eta bounds}
\end{equation}
\end{assumption}

Under Assumption~\ref{ass: gaussian}, the covariance \eqref{eq: covariance} is $\mathcal C(x) = \eta(x)\, \eta(x)^\top$, and Assumption~\ref{ass: g} holds with $M$ replaced by a constant depending only on $M$ and $d$, so that Theorem~\ref{thm: bias} applies.

\begin{theorem}
\label{thm: gaussian bias}
Under Assumptions~\ref{ass: U}, \ref{ass: f} and \ref{ass: gaussian}, let the noise corrector $\mathcal S_h$ satisfy the additional polynomial bound \eqref{eq: corrector square}. There are $h_0 \in (0,1]$ and $C$, depending only on $m$, $M$, $R$ and $d$, such that for every $h \in (0,h_0]$ and every batch size $P \Ge 2$, the distribution $\pi_h$ in \eqref{eq: numerical invariant} satisfies
\begin{equation}
    \biggl| \pi_h(f) - \pi(f) - h^2 \Bigl( \mathsf K^{\mathrm{LM}}(f) + \frac1P\mathsf K^{\mathrm{SG}}(f) \Bigr) \biggr| \Le C L \Bigl( \frac{h^{\frac52}}P + h^3 \Bigr) ,
    \label{eq: gaussian bias bound}
\end{equation}
where $\mathsf K^{\mathrm{LM}}(f)$ is the LM coefficient \eqref{eq: lm coefficient}, and the additional coefficient from noise correction is
\begin{equation}
    \mathsf K^{\mathrm{SG}}(f) := \frac1{8}\, \pi\Bigl( \nabla^2\phi_0 : \bigl( 4\, (\nabla U\cdot\nabla)\mathcal C - 3\, \Delta\mathcal C + 2\, \mathcal C\, \nabla^2 U \bigr) \Bigr),
    \label{eq: sg coefficient}
\end{equation}
with $((\nabla U\cdot\nabla)\mathcal C)_{ij} = \nabla U \cdot \nabla \mathcal C_{ij}$. \emph{(Proof in Appendix~\ref{app: gaussian}.)}
\end{theorem}

The bound \eqref{eq: gaussian bias bound} also implies
\begin{equation}
    \lim_{h\to 0} \frac{\pi_h(f) - \pi(f)}{h^2} = \mathsf K^{\mathrm{LM}}(f) + \frac1P\mathsf K^{\mathrm{SG}}(f).
    \label{eq: gaussian bias}
\end{equation}
In particular, when $\mathcal C(x) = \sigma^2 I_d$ with a constant $\sigma > 0$ (uniform Gaussian noise), \eqref{eq: sg coefficient} gives $\mathsf K^{\mathrm{SG}}(f) = \frac{\sigma^2}4\, \pi(\nabla^2\phi_0 : \nabla^2 U)$, and the coefficient of $h^2$ in the numerical bias of NC-SGLM has the explicit expression
\begin{equation}
    \lim_{h\to 0} \frac{\pi_h(f) - \pi(f)}{h^2} = \frac1{24}\, \pi\bigl( \nabla^3 \phi_0 : \nabla^3 U \bigr) + \frac{\sigma^2}{4P}\, \pi\bigl( \nabla^2\phi_0 : \nabla^2 U \bigr).
    \label{eq: uniform noise bias}
\end{equation}
By \citep[Theorem~1]{ye2026sglm}, $\norm{\nabla^2\phi_0}_{\infty} \Le C\norm{\nabla f}_\infty$. Under Assumption~\ref{ass: gaussian}, \eqref{eq: lm coefficient hessian} and \eqref{eq: sg coefficient} then give $|\mathsf K^{\mathrm{LM}}(f)| + |\mathsf K^{\mathrm{SG}}(f)| \Le C\norm{\nabla f}_\infty$, although the definition \eqref{eq: lm coefficient} involves the third order derivative of $\phi_0$.

\section{Numerical experiments}
\label{sec: experiments}

We test the noise correction in both SGLM and SGLD, and name each NC-SGLD integrator \eqref{eq: nc sgld} by its noise corrector, like the NC-SGLM integrators. From here on, CC-SGLD is \eqref{eq: nc sgld} with $\mathcal S_h^{\mathrm{CC}}$ of \eqref{eq: cc corrector}, which estimates the covariance from the same batch and uses no safeguard, unlike CC-SGLD of \citep{das2023utilising}.
In low-dimensional examples, we mainly test RC-SGLM and RC-SGLD, together with other noise-corrected integrators. In high dimensions, we test only CC-SGLM and CC-SGLD, since their noise corrector $\mathcal S_h^{\mathrm{CC}}$ in \eqref{eq: cc corrector} is the most affordable choice there.
Section~\ref{subsec: coefficients} verifies the explicit coefficient of Theorem~\ref{thm: gaussian bias} in one dimension, Section~\ref{subsec: mixture} compares the numerical biases in four dimensions, Section~\ref{subsec: logistic} compares the four noise correctors in a Bayesian logistic regression, and Section~\ref{subsec: deblurring} compares CC-SGLM and CC-SGLD with SGLM and SGLD in Bayesian image deblurring in dimension $4096$.

\subsection{Verifying the coefficients in a 1D double-well distribution}
\label{subsec: coefficients}

We verify the coefficient of $h^2$ in Theorem~\ref{thm: gaussian bias} with $d = 1$, the double-well potential and the test function
\begin{equation*}
    U(x) = \frac{x^2}2 + 3 e^{-\frac{x^2}2} , \qquad f(x) = \cos(2x).
\end{equation*}
For the gradient noise in \eqref{eq: gaussian noise}, we take the uniform Gaussian noise with $\eta(x) = 1$ and the nonuniform Gaussian noise with $\eta(x) = 1 + \frac12 \cos(2x)$. Since $d = 1$, the value $\pi(f)$ and the exact coefficients $\mathsf K^{\mathrm{LM}}(f)$ in \eqref{eq: lm coefficient} and $\mathsf K^{\mathrm{SG}}(f)$ in \eqref{eq: sg coefficient} are computed by numerical quadrature.

\begin{figure}[htb]
\centering
\includegraphics[width=0.4\textwidth]{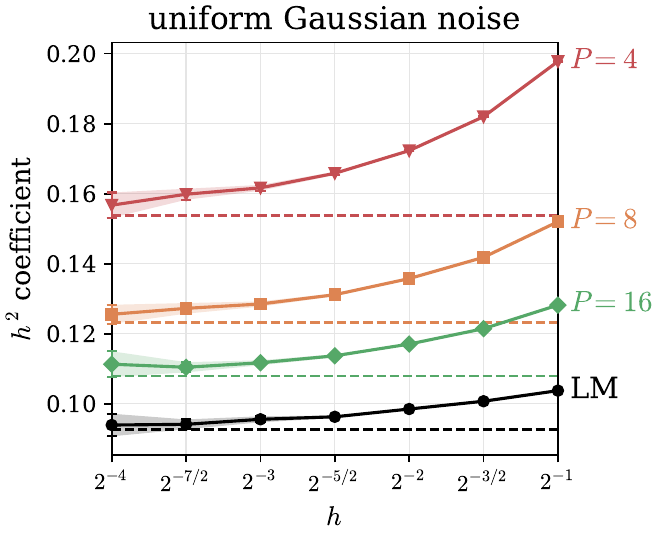}
\includegraphics[width=0.4\textwidth]{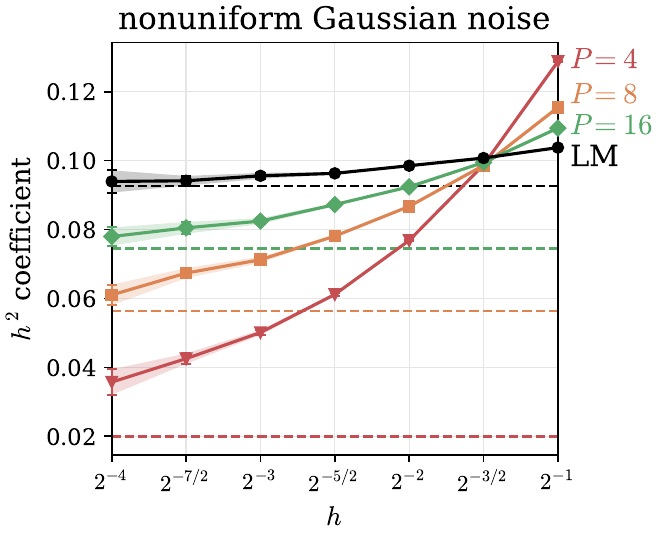}
\caption{The evaluated coefficients $(\pi_h(f) - \pi(f))/h^2$ of RC-SGLM with $P = 4, 8, 16$ and $(\pi_h^{\mathrm{LM}}(f) - \pi(f))/h^2$ of LM against the step size $h$, with error bars and shaded bands of $2$ standard errors, under the uniform Gaussian noise with $\eta(x) = 1$ (left) and the nonuniform Gaussian noise with $\eta(x) = 1 + \frac12 \cos(2x)$ (right). The curve of LM is the same in both panels. The dashed lines are the exact coefficients $\mathsf K^{\mathrm{LM}}(f) + \mathsf K^{\mathrm{SG}}(f)/P$ of RC-SGLM and $\mathsf K^{\mathrm{LM}}(f)$ of LM, in the colors of the corresponding curves.}
\label{fig: coefficients}
\end{figure}

We run RC-SGLM with the batch sizes $P = 4, 8, 16$ and the full gradient LM, each on $32$ chains over the time duration $Nh = 2 \times 10^8$, at the step sizes $h = 2^{-1}, 2^{-\frac32}, \dots, 2^{-4}$. The values $\pi_h(f)$ of RC-SGLM and $\pi_h^{\mathrm{LM}}(f)$ of LM are estimated by the mean over the chains of the time averages of $f(Z_k)$. Figure~\ref{fig: coefficients} shows the evaluated coefficients $(\pi_h(f) - \pi(f))/h^2$ and $(\pi_h^{\mathrm{LM}}(f) - \pi(f))/h^2$, together with the exact coefficients $\mathsf K^{\mathrm{LM}}(f) + \mathsf K^{\mathrm{SG}}(f)/P$ of RC-SGLM in \eqref{eq: gaussian bias}, and $\mathsf K^{\mathrm{LM}}(f)$ of the full gradient LM.

The evaluated coefficient differs from the exact coefficient by the remainder of \eqref{eq: gaussian bias bound} divided by $h^2$, and in Figure~\ref{fig: coefficients} this difference tends to $0$ roughly linearly in $h$, with a visible curvature at the large step sizes. We therefore fit a polynomial of degree $2$ in $h$ to the evaluated coefficients of each curve by least squares, weighted by the inverse squared standard errors, and take its value at $h = 0$ as the fitted coefficient. In Table~\ref{tab: coefficients}, the fitted coefficients are close to the exact coefficients. Their $2$ standard errors account for the fluctuation of the time averages but not for the error of the polynomial fit, and the largest difference occurs for RC-SGLM at $P = 4$ under the nonuniform noise, the curve that depends most strongly on $h$.

\begin{table}[htb]
\centering
\small
\begin{tabular}{llcccc}
\toprule
 & & $P = 4$ & $P = 8$ & $P = 16$ & LM \\
\midrule
\multirow{2}{*}{uniform} & fitted & $0.1532 \pm 0.0010$ & $0.1230 \pm 0.0009$ & $0.1070 \pm 0.0009$ & $0.0917 \pm 0.0008$ \\
 & exact & $0.1539$ & $0.1232$ & $0.1079$ & $0.0926$ \\
\midrule
\multirow{2}{*}{nonuniform} & fitted & $0.0223 \pm 0.0009$ & $0.0569 \pm 0.0009$ & $0.0742 \pm 0.0009$ & $0.0917 \pm 0.0008$ \\
 & exact & $0.0200$ & $0.0563$ & $0.0745$ & $0.0926$ \\
\bottomrule
\end{tabular}
\caption{The fitted coefficients, with $2$ standard errors, and the exact coefficients $\mathsf K^{\mathrm{LM}}(f) + \mathsf K^{\mathrm{SG}}(f)/P$ of RC-SGLM and $\mathsf K^{\mathrm{LM}}(f)$ of LM, under the uniform and the nonuniform Gaussian noise. The fitted coefficient is the value at $h = 0$ of the polynomial of degree $2$ in $h$ fitted by weighted least squares to the evaluated coefficients in Figure~\ref{fig: coefficients}.}
\label{tab: coefficients}
\end{table}

Under the uniform noise, $\mathsf K^{\mathrm{SG}}(f) > 0$, and the evaluated coefficients of RC-SGLM lie above the evaluated coefficient of LM and approach it as $P$ increases, as the term $\mathsf K^{\mathrm{SG}}(f)/P$ in \eqref{eq: gaussian bias} indicates.

Under the nonuniform noise, the terms $4\, (\nabla U \cdot \nabla) \mathcal C - 3\, \Delta \mathcal C$ in \eqref{eq: sg coefficient}, which involve the derivatives of $\mathcal C = \eta^2$, give a negative part of $\mathsf K^{\mathrm{SG}}(f)$, larger in absolute value than the positive part from the term $2\, \mathcal C\, \nabla^2 U$, so $\mathsf K^{\mathrm{SG}}(f) < 0$. At $h = 2^{-1}$, where the remainder of \eqref{eq: gaussian bias bound} is still large, the evaluated coefficients of RC-SGLM lie above the evaluated coefficient of LM and decrease as $P$ increases. For $h \Le 2^{-2}$, they lie below the evaluated coefficient of LM, the smallest at $P = 4$: RC-SGLM with batches of $4$ stochastic gradients has a smaller numerical bias than LM with the full gradient. The analysis of Section~\ref{subsec: gaussian noise} is essential to understand this observation, since it separates the error: the coefficient of $h^2$ in \eqref{eq: gaussian bias} is the sum of $\mathsf K^{\mathrm{LM}}(f)$ from the discretization of LM and $\mathsf K^{\mathrm{SG}}(f)/P$ from the noise correction, and the sign of $\mathsf K^{\mathrm{SG}}(f)$ depends on $\mathcal C$ through \eqref{eq: sg coefficient}. The upper bound \eqref{eq: bias limit} controls $\mathsf K^{\mathrm{SG}}(f)/P$ only in size, and with such upper bounds alone, it is difficult to explain why RC-SGLM with $P = 4$ has an even smaller error than LM with the full gradient.

\subsection{Comparing the bias in a 4D Gaussian mixture distribution}
\label{subsec: mixture}

The target $\pi$ is a mixture of the Gaussian distributions $\mathcal N(\vartheta_j, \Sigma_j)$ on $\mathbb R^4$, $j = 1, \dots, 10$, with weights proportional to $(3/4)^{j-1}$, means $\vartheta_j$ drawn at random in the ball of radius $4.5$ centered at the origin, and covariance matrices $\Sigma_j$ drawn at random. With the coordinates $x_1, \dots, x_4$ of $x$, the stochastic gradient is
\begin{equation*}
    g(x;\xi) = \nabla U(x) + \xi\, \bigl( x_1 \sin x_1, \dots, x_4 \sin x_4 \bigr) , \qquad \xi \sim \mathcal N(0, 1) ,
\end{equation*}
and the test function is
\begin{equation*}
    f(x) = e^{-\frac12 |x - \frac12 (\vartheta_1 + \vartheta_5)|^2} .
\end{equation*}
This stochastic gradient satisfies the moment bound in \eqref{eq: g bounds} and the bound \eqref{eq: covariance laplacian}, but not the bound on $\nabla g$ in \eqref{eq: g bounds}, and its variance is not bounded uniformly in $x$. The example therefore lies outside Assumption~\ref{ass: g}, and the results of Section~\ref{sec: results} are compared with it formally.

The integrators are compared at $4$, $8$ and $16$ evaluations of the stochastic gradient per step, with $P = 4, 8, 16$ for SGLD, RC-SGLD and SGLM and $P = 2, 4, 8$ for RC-SGLM. At each step size $h = 2^{-1}, 2^{-\frac32}, \dots, 2^{-4}$, every integrator runs $32$ chains over the time duration $Nh = 4 \times 10^8$, and its numerical bias for $f$ is estimated using the mean over the chains of the time averages of $f(Z_k)$.

\begin{figure}[htb]
\centering
\includegraphics[width=0.83\textwidth]{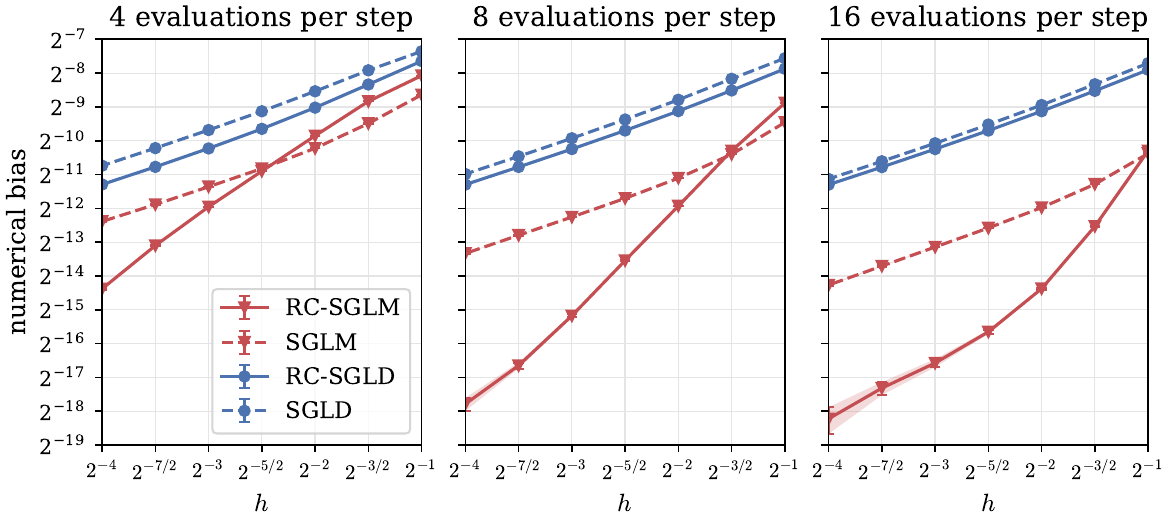}
\caption{The absolute value of the numerical bias for $f$ of SGLD, RC-SGLD, SGLM and RC-SGLM against the step size $h$, with error bars and shaded bands of $2$ standard errors, at $4$ (left), $8$ (middle) and $16$ (right) evaluations of the stochastic gradient per step.}
\label{fig: mixture bias}
\end{figure}

\begin{table}[htb]
\centering
\begin{tabular}{ccccc}
\toprule
 & RC-SGLM & SGLM & RC-SGLD & SGLD \\
\midrule
$4$ evals & $\mathbf{2.11}$ & $1.23$ & $1.22$ & $1.14$ \\
$8$ evals & $\mathbf{3.05}$ & $1.25$ & $1.14$ & $1.14$ \\
$16$ evals & $\mathbf{2.54}$ & $1.26$ & $1.13$ & $1.14$ \\
\bottomrule
\end{tabular}
\caption{The fitted orders of the numerical bias of RC-SGLM, SGLM, RC-SGLD and SGLD at $4$, $8$ and $16$ evaluations of the stochastic gradient per step. The fitted orders above $2$ are in bold.}
\label{tab: mixture order}
\end{table}

In every panel of Figure~\ref{fig: mixture bias}, the numerical bias of SGLM is below those of SGLD and RC-SGLD and decreases at about first order, as \eqref{eq: sglm bias} suggests, while SGLD and RC-SGLD keep the discretization error of first order of the Euler--Maruyama step. The numerical bias of RC-SGLM is the smallest at the small step sizes in every panel. Table~\ref{tab: mixture order} lists the fitted order of each curve, the slope of the least squares line of the logarithm of the absolute value of the numerical bias against the logarithm of $h$ over all step sizes: the fitted order is above $2$ for RC-SGLM in every row, and between $1$ and $1.3$ for the other integrators.

Table~\ref{tab: mixture capping} relates the smaller bias of RC-SGLM to the capping condition \eqref{eq: capping condition}. The table lists the capping probability, the probability of \eqref{eq: capping condition} with $Y_k$ replaced by an exact sample of $\pi$, and the bias ratio, the numerical bias of SGLM divided by that of RC-SGLM at the same number of evaluations per step. Given $Y_k = y$, the probability of \eqref{eq: capping condition} is explicit for this stochastic gradient, and the capping probability is its mean over $10^8$ samples $y$ of $\pi$. The $2$ standard errors of the bias ratio are below $10\%$ of its value, except at $h = 2^{-4}$ with $8$ evaluations per step and at $h \Le 2^{-\frac72}$ with $16$ evaluations per step, where they are at most $27\%$. The capping probability decreases as $h$ decreases, and at each step size it is smaller at a larger batch size, by orders of magnitude at the small step sizes, in line with the bound \eqref{eq: capping probability}. Doubling $P$ and halving $h$ both double the cost per unit of time, and wherever both are possible in the table, doubling $P$ reduces the capping probability at least as much as halving $h$, and much more at the small step sizes, for example by a factor of about $3 \times 10^3$ against $37$ at $h = 2^{-3}$ with $8$ evaluations per step. In every row, the bias ratio exceeds $1$ from some step size on and keeps increasing as $h$ decreases, and this step size is larger where the capping probability is smaller. At $h \Le 2^{-\frac72}$ with $8$ and $16$ evaluations per step, the numerical bias of RC-SGLM is more than an order of magnitude smaller than that of SGLM. At $h = 2^{-1}$, where the remainder in \eqref{eq: bias} is non-negligible, the bias ratio is below $1$ in every row, even at $16$ evaluations per step, where the capping probability is a few percent.

\begin{table}[htb]
\centering
\setlength{\tabcolsep}{4pt}
\begin{tabular}{ccccccccc}
\toprule
 & & $h=2^{-1}$ & $h=2^{-\frac32}$ & $h=2^{-2}$ & $h=2^{-\frac52}$ & $h=2^{-3}$ & $h=2^{-\frac72}$ & $h=2^{-4}$ \\
\midrule
\multirow{2}{*}{\begin{tabular}{@{}l@{}}$4$ evals \end{tabular}} & capping & $3.0 \times 10^{-1}$ & $2.3 \times 10^{-1}$ & $1.6 \times 10^{-1}$ & $1.1 \times 10^{-1}$ & $6.7 \times 10^{-2}$ & $3.8 \times 10^{-2}$ & $1.9 \times 10^{-2}$ \\
 & ratio & $0.675$ & $0.635$ & $0.773$ & $\mathbf{1.06}$ & $\mathbf{1.51}$ & $\mathbf{2.32}$ & $\mathbf{3.97}$ \\
\midrule
\multirow{2}{*}{\begin{tabular}{@{}l@{}}$8$ evals \end{tabular}} & capping & $1.6 \times 10^{-1}$ & $9.2 \times 10^{-2}$ & $4.7 \times 10^{-2}$ & $2.0 \times 10^{-2}$ & $6.7 \times 10^{-3}$ & $1.5 \times 10^{-3}$ & $1.8 \times 10^{-4}$ \\
 & ratio & $0.670$ & $0.932$ & $\mathbf{1.77}$ & $\mathbf{3.58}$ & $\mathbf{7.57}$ & $\mathbf{14.5}$ & $\mathbf{21.9}$ \\
\midrule
\multirow{2}{*}{\begin{tabular}{@{}l@{}}$16$ evals\end{tabular}} & capping & $3.4 \times 10^{-2}$ & $9.6 \times 10^{-3}$ & $1.4 \times 10^{-3}$ & $9.0 \times 10^{-5}$ & $2.1 \times 10^{-6}$ & $3.2 \times 10^{-8}$ & $5.1 \times 10^{-10}$ \\
 & ratio & $0.948$ & $\mathbf{2.37}$ & $\mathbf{5.27}$ & $\mathbf{8.41}$ & $\mathbf{10.8}$ & $\mathbf{12.2}$ & $\mathbf{15.5}$ \\
\bottomrule
\end{tabular}
\caption{The capping probability of RC-SGLM with $P = 2, 4, 8$, the probability of \eqref{eq: capping condition} with $Y_k$ replaced by an exact sample of $\pi$, and the bias ratio of SGLM to RC-SGLM at $4$, $8$ and $16$ evaluations of the stochastic gradient per step. The ratios greater than $1$ are in bold.}
\label{tab: mixture capping}
\end{table}

\subsection{Comparing the noise correctors in a 5D Bayesian logistic regression}
\label{subsec: logistic}

The banknote authentication data set \citep{lohweg2012banknote} contains $n = 1372$ genuine and forged banknotes, each with a label $y_i \in \{0, 1\}$ and $4$ features extracted from its image. The target $\pi$ is the posterior of the Bayesian logistic regression with the prior $\mathcal N(0, I_5)$ and the inputs $a_i \in \mathbb R^5$, formed by the features, centered and scaled to unit variance, and a constant $1$. Its potential is
\begin{equation*}
    U(x) = \frac{|x|^2}2 + \sum_{i=1}^n \ell_i(x) , \qquad \ell_i(x) = \log\bigl( 1 + e^{a_i \cdot x} \bigr) - y_i\, a_i \cdot x ,
\end{equation*}
and the stochastic gradient is $g(x;\xi) = x + n \nabla \ell_\xi(x)$ with $\xi$ uniform on $\{1, \dots, n\}$.

All integrators use the step size $h = 2^{-9}$ and $384$ evaluations of the stochastic gradient per step: $P = 192$ for RC-SGLM, SC-SGLM, IC-SGLM and CC-SGLM, and $P = 384$ for SGLM, SGLD, RC-SGLD, SC-SGLD, IC-SGLD and CC-SGLD. Every integrator runs $32$ chains over the time duration $Nh = 10^5$. The posterior means and variances of the $5$ coordinates of $x$ are estimated from the time averages of $Z_k$ and of the squares of its coordinates over all chains, and compared with the means and variances of $6.4 \times 10^7$ draws of the No-U-Turn sampler (NUTS) \citep{hoffman2014no}. The maximal bias is the largest absolute error of the posterior means, and the variance error is the largest absolute relative error of the posterior variances.

\begin{figure}[htb]
\centering
\includegraphics[width=0.8\textwidth]{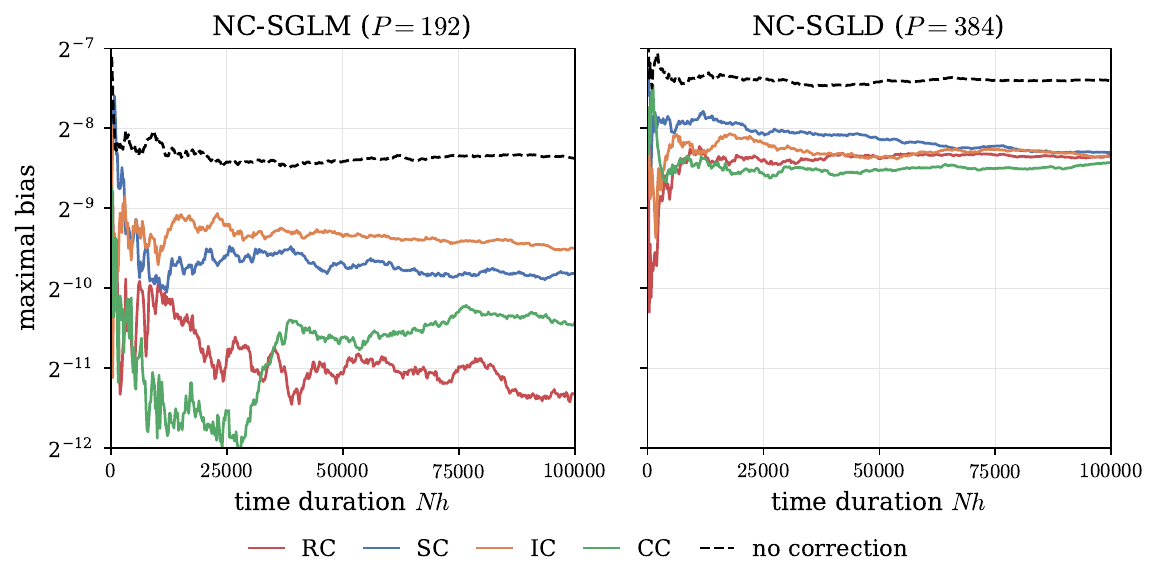}
\caption{The maximal bias of RC-SGLM, SC-SGLM, IC-SGLM and CC-SGLM with $P = 192$ and SGLM with $P = 384$ (left), and of RC-SGLD, SC-SGLD, IC-SGLD, CC-SGLD and SGLD with $P = 384$ (right), against the time duration $Nh$, at $h = 2^{-9}$ with $384$ evaluations of the stochastic gradient per step. The colors indicate the noise correctors, and the dashed lines are SGLM (left) and SGLD (right).}
\label{fig: logistic bias}
\end{figure}

\begin{table}[htb]
\centering
\small
\begin{tabular}{cccccc}
\toprule
$P = 192$ (SGLM: $P = 384$) & RC-SGLM & SC-SGLM & IC-SGLM & CC-SGLM & SGLM \\
\midrule
maximal bias ($\times 10^{-3}$) & $\mathbf{0.39 \pm 0.32}$ & $1.11 \pm 0.30$ & $1.38 \pm 0.26$ & $0.72 \pm 0.29$ & $3.01 \pm 0.25$ \\
variance error ($\times 10^{-2}$) & $\mathbf{0.27 \pm 0.06}$ & $0.57 \pm 0.06$ & $0.91 \pm 0.04$ & $0.53 \pm 0.05$ & $3.12 \pm 0.06$ \\
running time (min) & $11.1$ & $11.4$ & $11.2$ & $8.0$ & $6.8$ \\
\midrule
$P = 384$ & RC-SGLD & SC-SGLD & IC-SGLD & CC-SGLD & SGLD \\
\midrule
maximal bias ($\times 10^{-3}$) & $3.09 \pm 0.32$ & $3.18 \pm 0.26$ & $3.04 \pm 0.34$ & $2.91 \pm 0.29$ & $5.90 \pm 0.25$ \\
variance error ($\times 10^{-2}$) & $2.49 \pm 0.05$ & $2.49 \pm 0.04$ & $2.54 \pm 0.03$ & $2.51 \pm 0.04$ & $5.27 \pm 0.05$ \\
running time (min) & $14.8$ & $14.8$ & $14.7$ & $9.6$ & $6.8$ \\
\bottomrule
\end{tabular}
\caption{The maximal bias and the variance error at $Nh = 10^5$, with $2$ standard errors over the $32$ chains, and the running time of the integrators of Figure~\ref{fig: logistic bias}, NC-SGLM and SGLM (top) and NC-SGLD and SGLD (bottom). The running time is measured on an AMD Ryzen 9 9950X3D with the $32$ chains run in parallel on $32$ threads. The smallest maximal bias and variance error are in bold.}
\label{tab: logistic}
\end{table}

In the right panel of Figure~\ref{fig: logistic bias} and in Table~\ref{tab: logistic}, RC-SGLD, SC-SGLD, IC-SGLD and CC-SGLD reach a common plateau, at about half the maximal bias and variance error of SGLD. As \eqref{eq: nc sgld bias} predicts for RC, SC and IC, which satisfy the polynomial bound \eqref{eq: corrector conditions}, the noise correction leaves the term of the Euler--Maruyama discretization, which depends neither on the noise corrector nor on the batch size; CC-SGLD, which \eqref{eq: nc sgld bias} does not cover, reaches the same plateau. This term is about as large as the term with $\mathcal C$ in \eqref{eq: sgld bias}: the maximal bias of SGLD is about the sum of those of SGLM and of the NC-SGLD integrators.

In the left panel and in Table~\ref{tab: logistic}, every NC-SGLM integrator has a smaller maximal bias and variance error than SGLM and than every NC-SGLD integrator, and RC-SGLM has the smallest, by a clear margin in the variance error. The capping probability of RC-SGLM, estimated from $10^5$ draws of NUTS, is about $10^{-3}$, so \eqref{eq: rc identity} fails only in a fraction of about $10^{-3}$ of the steps, while CC, SC and IC, which do not satisfy \eqref{eq: corrector square}, leave a term of order $h^3$ in $2h\, \mathcal S_h\bigl( \hat{\mathcal C}_P \bigr)^2$ in every step.

In Table~\ref{tab: logistic}, every noise-corrected integrator runs slower than SGLM and SGLD at the same number of evaluations of the stochastic gradient per step, even with $d = 5$, since it also computes the noise factor. The linear noise factor of CC adds the least time, and the noise factors of RC, SC and IC, computed by the eigendecomposition of $\hat{\mathcal C}_P$, add the most.

\subsection{Comparing CC-SGLM and CC-SGLD in Bayesian image deblurring}
\label{subsec: deblurring}

We compare CC-SGLM, SGLM, CC-SGLD and SGLD by their errors in posterior
expectations and marginal variances, at the same step size and the same
number of evaluations of the stochastic gradient per step.

\begin{figure}[htb]
\centering
\includegraphics[width=0.95\textwidth]{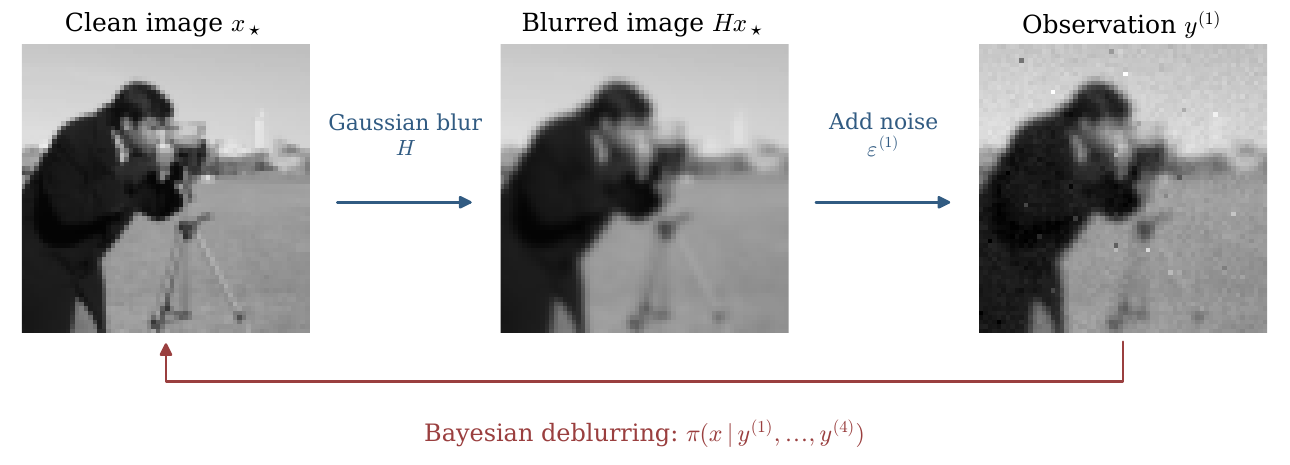}
\caption{The clean image $x_\star$ (left), the blurred image $Hx_\star$
(middle) and one observation $y^{(1)}$ (right).  The upper arrows show
blurring and noise addition.  The lower arrow denotes the inverse task:
inferring the clean image from the four observations.}
\label{fig: deblurring task}
\end{figure}

The clean image $x_\star$ is the grayscale \texttt{camera} photograph
from scikit-image \citep{vanderwalt2014scikit}, resized from
$512\times512$ to $64\times64$ pixels by antialiased bilinear
interpolation.  Its intensities are scaled to $[0,1]$ and centered by
subtracting $0.5$, giving $d=4096$ unknowns.  We index pixels by row and
column $(a,b)\in\{0,\ldots,63\}^2$ and generate four observations
\begin{equation*}
    y^{(i)}=Hx_\star+\varepsilon^{(i)},\qquad i=1,\ldots,4.
\end{equation*}
The blur $H$ is a separable $5\times5$ Gaussian convolution with standard
deviation $0.8$ pixels:
\begin{equation*}
    (Hx)_{a,b}=\sum_{r,s=-2}^{2}w_rw_s\,x_{\mathcal R(a+r),\mathcal R(b+s)},
    \qquad
    w_r=\frac{\exp[-r^2/(2(0.8)^2)]}
    {\sum_{\ell=-2}^{2}\exp[-\ell^2/(2(0.8)^2)]}.
\end{equation*}
The reflection map
\begin{equation*}
    \mathcal R(q)=
    \begin{cases}
        -q-1, & q<0,\\
        q, & 0\Le q\Le63,\\
        127-q, & q>63
    \end{cases}
\end{equation*}
implements reflective boundary conditions for the indices used above.
Each noise entry is the sum of an independent $\mathcal N(0,0.015^2)$
variable and, with probability $0.01$, an independent
$\mathcal N(0,0.15^2)$ variable.  The entries are independent across pixels
and observations, with distribution
$0.99\,\mathcal N(0,0.015^2)+0.01\,\mathcal N(0,0.015^2+0.15^2)$.
Figure~\ref{fig: deblurring task} illustrates the Bayesian deblurring task
of inferring the clean image from the four blurred, noisy observations.

The posterior $\pi$ has a Gaussian smoothness prior and
a pseudo-Huber likelihood.  Its potential is
\begin{equation*}
    U(x)=\frac12 x^\top Qx+
    \sum_{i=1}^4\sum_{p=1}^d
    \rho_\delta\!\left(\frac{(Hx-y^{(i)})_p}{\sigma}\right),
    \qquad
    \rho_\delta(r)=\delta^2\!\left(\sqrt{1+(r/\delta)^2}-1\right),
\end{equation*}
with $\sigma=0.015$, $\delta=2$ and $Q=0.25I_d+128D^\top D$, where $D$
takes first differences between neighboring pixels without periodic
wraparound.  The prior favors smooth images, and the pseudo-Huber
likelihood limits the influence of outliers.  We sample the $4d=16384$
likelihood terms independently with replacement and compute the prior
gradient exactly.  The potential is smooth and strongly convex, and the
bounded derivative of $\rho_\delta$ gives gradient-noise moments bounded
uniformly in $x$.  Thus the gradient noise satisfies the condition
\eqref{eq: bounded noise} for CC-SGLM.

To reduce posterior anisotropy, all integrators use the same fixed
preconditioner, constructed at the
maximum a posteriori (MAP) estimate
$x_{\rm MAP}=\operatorname*{arg\,min}_x U(x)$.  Replacing the likelihood
curvatures by their average gives the approximate inverse Hessian
\begin{equation*}
    \mathsf A=\left(Q+\frac{4\overline w}{\sigma^2}H^\top H\right)^{-1},
    \qquad
    \overline w=\frac1{4d}\sum_{i=1}^4\sum_{p=1}^d
    \left[1+\left(\frac{(Hx_{\rm MAP}-y^{(i)})_p}{\sigma\delta}\right)^2\right]^{-3/2}.
\end{equation*}
We apply each integrator to the transformed potential
\begin{equation*}
    T=\mathsf A^{1/2},\qquad x=x_{\rm MAP}+Tz,\qquad
    \widetilde U(z)=U(x_{\rm MAP}+Tz).
\end{equation*}
The transformation is implemented in discrete cosine coordinates, where
$H$ and $Q$ are diagonal.  We write $s_p=\sqrt{\mathsf A_{pp}}$ for its
scale at pixel $p$.

All integrators use the step size $h=0.05$ and $4096$ evaluations of the
stochastic gradient per step: $P=2048$ for CC-SGLM, which evaluates the batch
twice, and $P=4096$ for SGLM, CC-SGLD and SGLD, which evaluate it once.
Each integrator runs $20$ paired chains, with $1000$ burn-in steps and
$N=4\times10^6$ retained steps per chain over the time duration
$Nh=2\times10^5$.  Reference expectations and variances are estimated
from four full-gradient NUTS chains \citep{hoffman2014no}, each with
$2\times10^5$ retained draws.

The expectation MSE uses $16$ pixels at the intersections of rows
$8$, $24$, $40$ and $56$ with columns $8$, $24$, $40$ and $56$, counting
from zero.  At each selected pixel $p$, set
$u_p(x)=(x_p-x_{{\rm MAP},p})/s_p$ and take the two bounded test functions
\begin{equation*}
    f_{p,1}(x)=\cos u_p(x),\qquad
    f_{p,2}(x)=\exp[-u_p(x)^2/2].
\end{equation*}
These give $K=32$ test functions
$f_1,\ldots,f_K$ with bounded derivatives.  For chain $r$, let
$\widehat\pi_r(f_j)$ be the time average of $f_j$ and $\widehat v_{r,p}$
the estimated marginal variance at pixel $p$, both computed after burn-in.
With the NUTS reference values $\pi_{\rm ref}(f_j)$ and $v_p^{\rm ref}$,
we report the expectation MSE and the root mean square (RMS) error of
the variances,
\begin{align*}
    \text{expectation MSE}
    &=\frac1{20K}\sum_{r=1}^{20}\sum_{j=1}^K
    \bigl(\widehat\pi_r(f_j)-\pi_{\rm ref}(f_j)\bigr)^2,\\
    \text{variance RMS error (\%)}
    &=100\left[\frac1{20d}\sum_{r=1}^{20}\sum_{p=1}^d
    \left(\frac{\widehat v_{r,p}}{v_p^{\rm ref}}-1\right)^2\right]^{1/2}.
\end{align*}
Both metrics use the original pixel coordinates.

\begin{figure}[htb]
\centering
\includegraphics[width=0.8\textwidth]{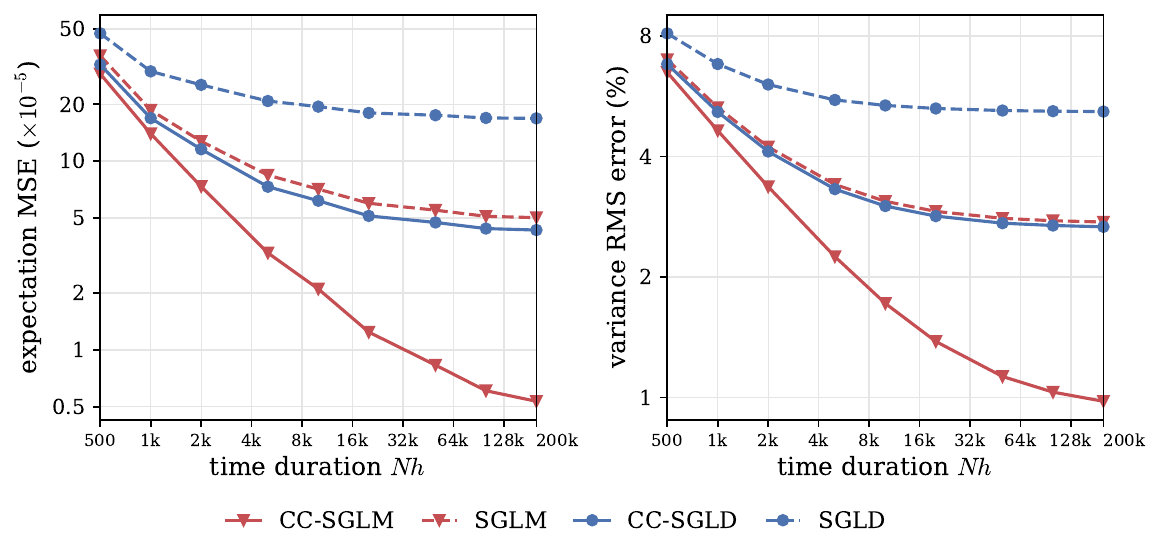}
\caption{The expectation MSE (left) and the variance RMS error
(right) of CC-SGLM, SGLM, CC-SGLD and SGLD against the time duration $Nh$
after burn-in, over $20$ paired chains and against the NUTS reference.
The solid curves are CC-SGLM and CC-SGLD, and the dashed curves are SGLM
and SGLD.}
\label{fig: deblurring accuracy}
\end{figure}

\begin{table}[htb]
\centering
\small
\begin{tabular}{lrrrr}
\toprule
 & CC-SGLM & SGLM & CC-SGLD & SGLD \\
\midrule
expectation MSE ($\times10^{-5}$) & $\mathbf{0.535}$ & $5.015$ & $4.311$ & $16.817$ \\
variance RMS error (\%) & $\mathbf{0.978}$ & $2.743$ & $2.669$ & $5.178$ \\
running time per chain (min) & $96.5$ & $84.9$ & $94.7$ & $77.5$ \\
\bottomrule
\end{tabular}
\caption{Errors at $Nh=2\times10^5$ and running time per chain for the
integrators of Figure~\ref{fig: deblurring accuracy}.  The integrators run
on an Intel Xeon Gold 5220R with the $20$ chains run in parallel in $10$
worker processes.  The smallest errors are in bold.}
\label{tab: deblurring}
\end{table}

In Figure~\ref{fig: deblurring accuracy}, both error metrics initially
decrease for all four integrators.  The errors of SGLD, CC-SGLD and SGLM then
approach plateaus, while those of CC-SGLM continue to decrease over most of
the displayed range.  At the final time duration
(Table~\ref{tab: deblurring}), CC-SGLM reduces the expectation MSE by factors
of $9.38$, $8.06$ and $31.45$ relative to SGLM, CC-SGLD and SGLD,
respectively.  The corresponding reductions in the variance RMS error are
factors of $2.80$, $2.73$ and $5.29$.  Unlike in
Section~\ref{subsec: logistic}, SGLM is slower than SGLD here because the
Gaussian shift $Z_k - Y_k$ of SGLM requires an additional inverse cosine
transform.  CC
already requires this transform in CC-SGLD, so CC-SGLM adds
little overhead.

The expectation-error curve of CC-SGLM is consistent with the two terms in
the MSE bound \eqref{eq: mse bound}, which holds for CC-SGLM under
\eqref{eq: bounded noise}: a sampling error that decreases with
$Nh$ and a step-size contribution that remains at long time durations.
Here $h^4=6.25\times10^{-6}$ is on the same scale as the final value
$5.35\times10^{-6}$ for the expectation MSE, although a comparison at a single step size does
not establish the order of accuracy.  SGLM retains the gradient-noise
contribution that is first order in $h$ in \eqref{eq: sglm bound}.  CC
removes this contribution from CC-SGLM and CC-SGLD, but CC-SGLD
keeps the Euler--Maruyama step, whose term of first order is the right
side of \eqref{eq: nc sgld bias} for the noise correctors satisfying the
polynomial bound \eqref{eq: corrector conditions}.
The lower errors of CC-SGLM in both panels are therefore consistent with
the bias of second order of CC-SGLM and the bias of first order of CC-SGLD.

\section{Conclusion}
\label{sec: conclusion}

To the best of our knowledge, our results are the first to establish second order accuracy with a batch covariance correction. The construction of NC-SGLM is explicit: each step multiplies the injected noise of SGLM by the noise factor, which applies a noise corrector satisfying the polynomial bound \eqref{eq: corrector conditions} to the batch approximation \eqref{eq: covariance approximation}. For every such noise corrector and every batch size $P \Ge 2$, Theorems~\ref{thm: mse}, \ref{thm: uniform weak} and~\ref{thm: bias} bound the MSE by a constant times $(Nh)^{-1} + h^4$, the weak error uniformly in time, and the numerical bias by a constant times $h^2$. Under Gaussian gradient noise and the additional polynomial bound \eqref{eq: corrector square}, Theorem~\ref{thm: gaussian bias} separates the coefficient of $h^2$ in the numerical bias into the LM coefficient $\mathsf K^{\mathrm{LM}}(f)$ of the discretization and the coefficient $\mathsf K^{\mathrm{SG}}(f)/P$ of the noise correction.

NC-SGLM evaluates each batch at both $Y_k$ and $Z_k$, and thus uses twice as many stochastic gradients per step as SGLM with the same batch size. In high dimensions, both the cost and the accuracy of NC-SGLM depend on the noise factor: its computation requires in general an eigendecomposition, which is expensive, and CC, with its linear noise factor, does not satisfy the polynomial bound. Theorems~\ref{thm: mse}, \ref{thm: uniform weak} and~\ref{thm: bias} extend to CC-SGLM when the moments of the gradient noise are bounded uniformly in $x$, and in the image deblurring problem of Section~\ref{subsec: deblurring}, with $d = 4096$, CC-SGLM has smaller errors than SGLM, CC-SGLD and SGLD. At a finite step size, NC-SGLM can be less accurate than SGLM, and its comparison with SGLM rests on the capping probability, whose relation to the accuracy is only formal. The underlying obstacle is a large gradient noise: under \eqref{eq: capping condition}, the estimated covariance of the batch noise exceeds the covariance of the injected noise along the eigenvectors of $\hat{\mathcal C}_P(Y_k;\bm\xi_k)$ with eigenvalues above $2/h$, and no reduction of the injected noise, capped or not, restores the fluctuation--dissipation relation along them.

Future work follows two lines. On the application side, it includes efficient implementations of the noise factor, the combination with variance reduction approaches, and realistic applications in high-dimensional Bayesian inference. On the theoretical side, it includes a rigorous analysis of the noise correction for the underdamped Langevin dynamics, whose damping rate is a free parameter. A large damping rate raises the diffusion required by the fluctuation--dissipation relation above a large gradient noise, as in SGHMC \citep{chen2014stochastic} and NOGIN \citep{matthews2018langevin}, so that reducing the injected noise can still restore this relation.

\subsection*{Data availability}
The code of the numerical experiments is available at \url{https://github.com/xuda-ye-math/NC-SGLM}, with the commands that regenerate the numerical results.

\subsection*{Declaration of AI use}
The authors used Claude (Opus 5.5 \& Fable 5.2) in deriving part of the results, in checking the correctness of the proofs, and in writing the code of the numerical experiments. The authors hold full responsibility for the content of this paper.

\bibliographystyle{plainnat}
\bibliography{references}

\appendix

\section{Setting and tools}
\label{app: tools}

This appendix collects the setting and the tools shared by the proofs of Theorems~\ref{thm: mse}, \ref{thm: uniform weak}, \ref{thm: bias} and \ref{thm: gaussian bias}. Appendix~\ref{app: setting} sets up the probability space, the splitting of a step of NC-SGLM and the bounds on the stochastic gradient and the noise factor used below. Appendix~\ref{app: modified} recalls the modified class of \citep[Section~4]{ye2026sglm}, and Lemma~\ref{lem: regular} bounds the modified class and the Poisson solution $\phi_0$ under Assumption~\ref{ass: f}. Lemma~\ref{lem: invariant} in Appendix~\ref{app: invariant} bounds the moments of the chain and gives its invariant distribution $\mu_h$, and Lemma~\ref{lem: local} in Appendix~\ref{app: local} shows that the local weak error of NC-SGLM against the modified dynamics is of order $h^3$. Throughout this appendix, the noise corrector $\mathcal S_h$ satisfies the polynomial bound \eqref{eq: corrector conditions}, and the noise corrector enters the proofs only through the bounds \eqref{eq: factor bounds} on the noise factor. The thresholds on the step size in the results of \citep{ye2026sglm} used below are included in $h_0$. Table~\ref{tab: symbols} lists the key symbols used in the proofs.

\begin{table}[!htb]
\centering
\begin{tabular}{@{}lp{140mm}@{}}
\toprule
\textbf{symbol} & \textbf{definition} \\
\midrule
\multicolumn{2}{@{}l}{$\blacktriangleright$ \textit{one step of NC-SGLM}} \\
$Y_k$, $Z_k$ & state of the Markov chain and sample of \eqref{eq: nc sglm} \\
$\chi_k$, $\bm\xi_k$ & Gaussian vector and batch of the step $k$ \\
$\mathcal F_k$, $\mathbb E_k$ & filtration and conditional expectation, defined in \eqref{eq: filtration} \\
$\hat g_P$ & batch gradient, defined in \eqref{eq: batch gradient} \\
$\mathcal C$, $\hat{\mathcal C}_P$ & covariance matrix of the stochastic gradient and batch approximation of $\mathcal C/P$, defined in \eqref{eq: covariance} and \eqref{eq: covariance approximation} \\
$\mathcal S_h\bigl( \hat{\mathcal C}_P \bigr)$ & noise factor of the noise corrector $\mathcal S_h$, defined after \eqref{eq: corrector conditions} and bounded in \eqref{eq: factor bounds} \\
$\bar\Lambda$ & supremum of the norm of the Jacobian of the batch gradient over the unit ball, defined in \eqref{eq: jacobian sup} \\
$D_k$, $\zeta_k$ & SGLM displacement and noise correction, defined in \eqref{eq: step split} \\
$\widebar D_k$ & LM step, defined in \eqref{eq: lm step} \\
$\hat\zeta_0$ & difference between the states after one step of NC-SGLM and LM, defined in \eqref{eq: comparison difference} \\
\midrule
\multicolumn{2}{@{}l}{$\blacktriangleright$ \textit{modified class}} \\
$\tilde f_h$ & modified test function, defined in \eqref{eq: modified test function} \\
$\tilde U_h$ & modified potential, defined in \eqref{eq: modified potential} \\
$\tilde\pi_h$, $\tilde{\mathcal L}_h$ & modified target and generator of the modified dynamics, defined in \eqref{eq: modified target} \\
$\tilde Y_k(s)$ & solution of the modified dynamics from $Y_k$, defined in \eqref{eq: modified step} \\
$\tilde\phi_h$ & modified discrete Poisson solution, defined in \eqref{eq: modified poisson} \\
$\phi_0$ & solution of the Poisson equation \eqref{eq: poisson}, defined in \eqref{eq: poisson solution} \\
$\Upsilon_k$, $\Psi_k$ & discretization term and martingale difference, defined in \eqref{eq: Upsilon Psi} \\
\midrule
\multicolumn{2}{@{}l}{$\blacktriangleright$ \textit{invariant distributions and one-step operators}} \\
$\mu_h$ & invariant distribution of the chain $(Y_k)_{k \Ge 0}$ of NC-SGLM, given by Lemma~\ref{lem: invariant} \\
$\pi_h$ & numerical invariant distribution of NC-SGLM, defined in \eqref{eq: numerical invariant} \\
$\widebar\mu_h$, $\widebar\pi_h$ & invariant distribution of the chain of \eqref{eq: lm} and numerical invariant distribution $\pi_h^{\mathrm{LM}}$ of LM, defined in Appendix~\ref{app: lm density} \\
$\mathcal P_h$, $\widebar{\mathcal P}_h$ & one-step operators of NC-SGLM and of LM, defined in \eqref{eq: one step operators} \\
$\widebar{\mathcal P}_h^*(y, y')$ & transition density of LM, given in \eqref{eq: lm density} \\
$\norm{\cdot}_{\mathrm w}$ & weighted norm, defined in \eqref{eq: weighted norm} \\
\midrule
\multicolumn{2}{@{}l}{$\blacktriangleright$ \textit{numerical bias of LM}} \\
$w_h$, $V_h$ & midpoint map and midpoint potential, defined in \eqref{eq: Vh} \\
$\Lambda_h$ & factor of the transition density of LM, defined in \eqref{eq: lm density factor} \\
$\Theta_h$ & midpoint correction potential, defined in \eqref{eq: second target correction} \\
$\nu_h$ & midpoint distribution, defined in \eqref{eq: second target} \\
$\tilde F^\star$ & minus the local weak error of one step of LM against the modified dynamics on $\tilde\phi_h$, defined in \eqref{eq: tilde F star} \\
$F^\star$ & right side of \eqref{eq: difference defect} \\
$\tilde\Phi_h^\star$, $\Phi_h^\star$ & solutions of the discrete Poisson equation \eqref{eq: lm discrete poisson} of LM, defined in \eqref{eq: Phi} and \eqref{eq: Phi0} \\
\midrule
\multicolumn{2}{@{}l}{$\blacktriangleright$ \textit{Gaussian noise}} \\
$\hat\xi$, $\hat\Sigma$ & mean of the batch and matrix of the batch approximation \eqref{eq: gaussian batch}, defined in \eqref{eq: batch statistics} \\
$\mathcal A$ & operator of the term of order $h^3/P$ in $\mathcal P_h G - \widebar{\mathcal P}_h G$, defined in \eqref{eq: operator A} \\
\bottomrule
\end{tabular}
\caption{Key symbols used in the proofs.}
\label{tab: symbols}
\end{table}

\subsection{Setting}
\label{app: setting}

The proofs of Lemmas~\ref{lem: invariant} and \ref{lem: local} control one step of NC-SGLM through moment bounds on the batch gradient, the batch approximation $\hat{\mathcal C}_P$ and the noise correction, uniform in the batch size $P$.

The Gaussian vectors are the increments $\chi_k = h^{-1/2} (B_{(k+1)h} - B_{kh})$ of the Brownian motion $(B_t)_{t \Ge 0}$, independent of the batches $(\bm\xi_k)_{k \Ge 0}$, and the initial value $Y_0$ is independent of both. With the filtration
\begin{equation}
    \mathcal F_k := \sigma\bigl( Y_0 ,\ B_s ,\ \bm\xi_j : 0 \Le s \Le kh ,\ 0 \Le j \Le k-1 \bigr) , \qquad
    \mathbb E_k[\,\cdot\,] := \mathbb E\bigl[\,\cdot\, \big| \mathcal F_k \bigr] ,
    \label{eq: filtration}
\end{equation}
the state $Y_k$ is $\mathcal F_k$-measurable, and $\mathcal F_k$, $(B_{kh+s} - B_{kh})_{s \Ge 0}$ and $\bm\xi_k$ are independent.

The moment bound in \eqref{eq: g bounds}, Jensen's inequality over the batch and $|\nabla U(x)| \Le M(1 + |x|)$ by \eqref{eq: U bounds} give, for $x \in \mathbb R^d$ and $1 \Le q \Le 24$,
\begin{equation}
    \mathbb E_{\bm\xi}\bigl[ |\hat g_P(x;\bm\xi)|^q \bigr] \Le M^q (1 + |x|)^q , \qquad
    \mathbb E_{\bm\xi}\bigl[ |\hat g_P(x;\bm\xi) - \nabla U(x)|^q \bigr] \Le C (1 + |x|)^q .
    \label{eq: batch moments}
\end{equation}
Since the variance of $g(x;\xi)$ is at most its moment of order $2$, \eqref{eq: g bounds} bounds the trace of the covariance matrix,
\begin{equation}
    \mathrm{Tr}\bigl[ \mathcal C(x) \bigr] = \mathbb E_\xi \bigl[ |g(x;\xi) - \nabla U(x)|^2 \bigr] \Le M^2 (1 + |x|)^2 , \qquad x \in \mathbb R^d ,
    \label{eq: covariance trace}
\end{equation}
and the trace of \eqref{eq: batch covariance} gives, for $x \in \mathbb R^d$,
\begin{equation}
    \mathbb E_{\bm\xi}\bigl[ |\hat g_P(x;\bm\xi) - \nabla U(x)|^2 \bigr] \Le \frac{M^2 (1 + |x|)^2}{P} .
    \label{eq: batch variance}
\end{equation}
The supremum of the norm of the Jacobian of the batch gradient over the unit ball around $x$,
\begin{equation}
    \bar\Lambda(x;\bm\xi) := \sup_{|x'-x| \Le 1} \norm{\nabla \hat g_P(x';\bm\xi)} ,
    \label{eq: jacobian sup}
\end{equation}
satisfies, by Minkowski's inequality over the batch and \eqref{eq: g bounds},
\begin{equation}
    \mathbb E_{\bm\xi}\bigl[ \bar\Lambda(x;\bm\xi)^2 \bigr] \Le M^2 .
    \label{eq: jacobian moment}
\end{equation}
By the definition of $\bar\Lambda$ for $|x - x'| \Le 1$ and by $|\nabla U(x) - \nabla U(x')| \Le M |x - x'|$ for $|x - x'| > 1$, the batch gradient satisfies
\begin{equation}
    |\hat g_P(x;\bm\xi) - \hat g_P(x';\bm\xi)| \Le \Bigl( \bar\Lambda(x';\bm\xi) + M + |\hat g_P(x;\bm\xi) - \nabla U(x)| + |\hat g_P(x';\bm\xi) - \nabla U(x')| \Bigr) |x - x'| , \quad x, x' \in \mathbb R^d .
    \label{eq: batch lipschitz}
\end{equation}

For $|x - x'| \Le 1$, the bound on $\nabla g$ in \eqref{eq: g bounds} and $\norm{\nabla^2 U} \Le M$ give
\begin{equation*}
    \mathbb E_\xi \bigl[ |g(x;\xi) - \nabla U(x) - g(x';\xi) + \nabla U(x')|^2 \bigr] \Le 4M^2 |x - x'|^2 .
\end{equation*}
Since $\mathcal C(x)$ is positive semidefinite, this bound, \eqref{eq: covariance trace} and the Cauchy--Schwarz inequality give, for $A \in \mathbb R^{d \times d}$,
\begin{equation}
    |A : \mathcal C(x)| \Le M^2 (1 + |x|)^2\, \norm{A} , \quad
    \norm{\mathcal C(x) - \mathcal C(x')} \Le 4M^2 (1 + |x| + |x'|)^2\, |x - x'| , \quad x, x' \in \mathbb R^d.
    \label{eq: covariance growth}
\end{equation}

For a batch size $P \Ge 2$, the batch approximation $\hat{\mathcal C}_P(x;\bm\xi)$ in \eqref{eq: covariance approximation} is positive semidefinite, so that $\norm{\hat{\mathcal C}_P(x;\bm\xi)} \Le \mathrm{Tr}\bigl[ \hat{\mathcal C}_P(x;\bm\xi) \bigr]$, and $\sum_{p=1}^P |g(x;\xi^{(p)}) - \hat g_P(x;\bm\xi)|^2 \Le \sum_{p=1}^P |g(x;\xi^{(p)})|^2$. Hence
\begin{equation*}
    \norm{\hat{\mathcal C}_P(x;\bm\xi)} \Le \frac1{P(P-1)} \sum_{p=1}^P |g(x;\xi^{(p)})|^2 ,
\end{equation*}
and Jensen's inequality with the moment bound in \eqref{eq: g bounds} gives
\begin{equation}
    \mathbb E_{\bm\xi}\bigl[ \norm{\hat{\mathcal C}_P(x;\bm\xi)}^r \bigr] \Le \frac{M^{2r} (1 + |x|)^{2r}}{(P-1)^r} , \qquad \frac12 \Le r \Le 12 , \qquad x \in \mathbb R^d .
    \label{eq: covariance approximation bound}
\end{equation}
Since the noise factor has the eigenvectors of $\hat{\mathcal C}_P(x;\bm\xi)$, whose eigenvalues lie in $[0, \norm{\hat{\mathcal C}_P(x;\bm\xi)}]$, the polynomial bound \eqref{eq: corrector conditions} gives the bounds on the noise factor
\begin{equation}
\begin{gathered}
    \Bigl\| \mathcal S_h\bigl( \hat{\mathcal C}_P(x;\bm\xi) \bigr) - I_d \Bigr\| \Le \min\Bigl\{ 1, \frac h2\, \norm{\hat{\mathcal C}_P(x;\bm\xi)} \Bigr\} , \\
    \Bigl\| \mathcal S_h\bigl( \hat{\mathcal C}_P(x;\bm\xi) \bigr) - I_d + \frac h4\, \hat{\mathcal C}_P(x;\bm\xi) \Bigr\| \Le \frac{h^2}{8}\, \norm{\hat{\mathcal C}_P(x;\bm\xi)}^2 .
\end{gathered}
    \label{eq: factor bounds}
\end{equation}

The step of \eqref{eq: nc sglm} from $Y_k$ to $Y_{k+1}$ splits as
\begin{equation}
    Y_{k+1} = Y_k + D_k + \zeta_k , \qquad
    D_k := \sqrt{2h}\, \chi_k - h\, \hat g_P(Z_k;\bm\xi_k) , \qquad
    \zeta_k := \sqrt{2h}\, \Bigl( \mathcal S_h\bigl( \hat{\mathcal C}_P(Y_k;\bm\xi_k) \bigr) - I_d \Bigr) \chi_k ,
    \label{eq: step split}
\end{equation}
where $D_k$ is the SGLM displacement, the displacement of one step of \eqref{eq: sglm} from $Y_k$, and $\zeta_k$ is the noise correction. With the full gradient in place of the batch gradient, $D_k$ becomes the LM step
\begin{equation}
    \widebar D_k := \sqrt{2h}\, \chi_k - h\, \nabla U(Z_k) , \qquad
    D_k = \widebar D_k - h\, \bigl( \hat g_P(Z_k;\bm\xi_k) - \nabla U(Z_k) \bigr) .
    \label{eq: lm step}
\end{equation}
By \eqref{eq: factor bounds}, the noise correction is bounded by
\begin{equation}
    |\zeta_k| \Le \sqrt{2h}\, |\chi_k| \min\Bigl\{ 1, \frac h2\, \norm{\hat{\mathcal C}_P(Y_k;\bm\xi_k)} \Bigr\} \Le \min\Bigl\{ h\, \norm{\hat{\mathcal C}_P(Y_k;\bm\xi_k)}^{\frac12} ,\ \frac h2 \sqrt{2h}\, \norm{\hat{\mathcal C}_P(Y_k;\bm\xi_k)} \Bigr\} |\chi_k| .
    \label{eq: correction size}
\end{equation}
Since $\hat{\mathcal C}_P(Y_k;\bm\xi_k)$ is independent of $\chi_k$ given $\mathcal F_k$, \eqref{eq: correction size} and \eqref{eq: covariance approximation bound} bound the moments of $\zeta_k$. Given $\mathcal F_k$ and $\chi_k$, \eqref{eq: batch moments} at $Z_k = Y_k + \sqrt{h/2}\, \chi_k$ bounds the moments of $\hat g_P(Z_k;\bm\xi_k)$ and of $D_k$. Therefore, for $1 \Le q \Le 12$,
\begin{equation}
\begin{gathered}
    \mathbb E_k |D_k|^q \Le C h^{\frac q2} + C h^q \bigl( 1 + |Y_k| \bigr)^q , \\
    \mathbb E_k |\zeta_k|^q \Le C \min\Bigl\{ h^q \bigl( 1 + |Y_k| \bigr)^q ,\ h^{\frac{3q}2} \bigl( 1 + |Y_k| \bigr)^{2q} \Bigr\} .
\end{gathered}
    \label{eq: step size}
\end{equation}

\subsection{Modified discrete Poisson equation}
\label{app: modified}

The analysis runs on the chain $(Y_k)_{k \Ge 0}$, and the modified class absorbs the Gaussian shift $Z_k - Y_k = \sqrt{h/2}\, \chi_k$ of \eqref{eq: nc sglm} through a modified test function, potential, generator and discrete Poisson solution. The modified test function is the heat flow of $f$,
\begin{equation}
    \tilde f_h(y) := \mathbb E\Bigl[ f\Bigl( y + \sqrt{\frac h2}\, \chi \Bigr) \Bigr] , \qquad \chi \sim \mathcal N(0, I_d) ,
    \label{eq: modified test function}
\end{equation}
so that, since $\chi_k$ is independent of $\mathcal F_k$,
\begin{equation}
    \mathbb E_k\bigl[ f(Z_k) \bigr] = \tilde f_h(Y_k) .
    \label{eq: test function shift}
\end{equation}
The modified potential of \citep[Section~4.2]{ye2026sglm} is
\begin{equation}
    \tilde U_h(x) := U(x) + \frac h4 \bigl( |\nabla U(x)|^2 - \Delta U(x) \bigr)\, \theta\Bigl( \frac{h x}{\delta} \Bigr) , \qquad x \in \mathbb R^d ,
    \label{eq: modified potential}
\end{equation}
with a smooth cutoff $\theta$, $0 \Le \theta \Le 1$, equal to $1$ on $\{|x| \Le 1\}$ and to $0$ on $\{|x| \Ge 2\}$, and the constant $\delta \in (0,1]$ of \citep[Lemma~3]{ye2026sglm}. The modified target and the generator of the modified dynamics, the overdamped Langevin dynamics \eqref{eq: overdamped langevin} with the potential $\tilde U_h$, are
\begin{equation}
    \tilde\pi_h(x) \propto e^{-\tilde U_h(x)} , \qquad \tilde{\mathcal L}_h := \Delta - \nabla \tilde U_h \cdot \nabla .
    \label{eq: modified target}
\end{equation}
For each $k$, the solution $(\tilde Y_k(s))_{s \Ge 0}$ of the modified dynamics from $Y_k$, driven by $(B_{kh+s} - B_{kh})_{s \Ge 0}$, satisfies
\begin{equation}
    \D \tilde Y_k(s) = -\nabla \tilde U_h\bigl( \tilde Y_k(s) \bigr)\, \D s + \sqrt2\, \D B_{kh+s} , \qquad \tilde Y_k(0) = Y_k .
    \label{eq: modified step}
\end{equation}
With $(e^{t\tilde{\mathcal L}_h} \psi)(y)$ the mean of $\psi$ at the time $t \Ge 0$ of the modified dynamics from $y$, every measurable $\psi$ of polynomial growth satisfies
\begin{equation}
    \mathbb E_k\bigl[ \psi(\tilde Y_k(h)) \bigr] = \bigl( e^{h \tilde{\mathcal L}_h} \psi \bigr)(Y_k) .
    \label{eq: modified semigroup}
\end{equation}
The modified discrete Poisson solution $\tilde\phi_h$ and the modified discrete Poisson equation it solves are
\begin{equation}
    \tilde\phi_h := h \sum_{j=0}^\infty e^{jh \tilde{\mathcal L}_h} \bigl( \tilde f_h - \tilde\pi_h(\tilde f_h) \bigr) , \qquad
    \tilde\phi_h - e^{h \tilde{\mathcal L}_h} \tilde\phi_h = h \bigl( \tilde f_h - \tilde\pi_h(\tilde f_h) \bigr) .
    \label{eq: modified poisson}
\end{equation}
The modified class involves $U$ and $f$ only, not the stochastic gradient. Lemma~\ref{lem: regular} collects the bounds on the modified class and on the Poisson solution $\phi_0$ under Assumption~\ref{ass: f}.

\begin{lemma}
\label{lem: regular}
Under Assumptions~\ref{ass: U} and \ref{ass: f}, there is $\lambda_0 > 0$, depending only on $m$, $M$, $R$ and $d$, with $\lambda_0 h_0 \Le 1$, such that for every $h \in (0,h_0]$, $s \Ge 0$ and $x \in \mathbb R^d$,
\begin{equation}
    \max_{1 \Le j \Le 4}\, \bigl\| \nabla^j (e^{s\tilde{\mathcal L}_h} \tilde f_h)(x) \bigr\| \Le C L e^{-\lambda_0 s} ,
    \label{eq: modified decay}
\end{equation}
and
\begin{equation}
    \bigl| (e^{s\tilde{\mathcal L}_h} \tilde f_h)(x) - \tilde\pi_h(\tilde f_h) \bigr| + \bigl| (e^{s\mathcal L} f)(x) - \pi(f) \bigr| \Le C L (1 + |x|)\, e^{-\lambda_0 s} .
    \label{eq: modified convergence}
\end{equation}
The series in \eqref{eq: modified poisson} converges, $\tilde\phi_h \in C^4(\mathbb R^d)$, and the modified bias $\tilde\pi_h(\tilde f_h) - \pi(f)$ and $\tilde\phi_h$ satisfy
\begin{equation}
    \bigl| \tilde\pi_h(\tilde f_h) - \pi(f) \bigr| \Le C L h^2 , \qquad
    \max_{1 \Le j \Le 4}\, \norm{\nabla^j \tilde\phi_h}_\infty \Le C L .
    \label{eq: modified class bounds}
\end{equation}
Moreover, the solution $\phi_0$ in \eqref{eq: poisson solution} of the Poisson equation \eqref{eq: poisson} satisfies $\phi_0 \in C^4(\mathbb R^d)$ and
\begin{equation}
    \max_{1 \Le j \Le 4}\, \norm{\nabla^j \phi_0}_\infty \Le C L .
    \label{eq: phi0 bounds}
\end{equation}
\end{lemma}

\begin{proof}[Proof of Lemma~\ref{lem: regular}]
Let $\lambda_0$ be the smallest of $1$ and the rates of \citep[Lemma~18 and Theorem~1]{ye2026sglm}, so that $\lambda_0 h_0 \Le 1$. Since $\nabla^j \tilde f_h(y) = \mathbb E\bigl[ \nabla^j f\bigl( y + \sqrt{h/2}\, \chi \bigr) \bigr]$ by \eqref{eq: modified test function}, $\tilde f_h$ satisfies Assumption~\ref{ass: f} with the same $L$, and the bound (A.22) of \citep[Lemma~18]{ye2026sglm} for $e^{s\tilde{\mathcal L}_h}$, applied to $\tilde f_h$, gives \eqref{eq: modified decay}. Since $\tilde\pi_h$ is invariant under $e^{s\tilde{\mathcal L}_h}$, \eqref{eq: modified decay} with $j = 1$ and the moment bound $\tilde\pi_h(1 + |x|) \Le C$ in (B.19) of \citep{ye2026sglm} give
\begin{equation*}
    \bigl| (e^{s\tilde{\mathcal L}_h} \tilde f_h)(x) - \tilde\pi_h(\tilde f_h) \bigr| \Le \int_{\mathbb R^d} \bigl| (e^{s\tilde{\mathcal L}_h} \tilde f_h)(x) - (e^{s\tilde{\mathcal L}_h} \tilde f_h)(y) \bigr|\, \tilde\pi_h(\D y) \Le C L (1 + |x|)\, e^{-\lambda_0 s} ,
\end{equation*}
and the bound on $(e^{s\mathcal L} f)(x) - \pi(f)$ in \eqref{eq: modified convergence} is (3.8) of \citep[Theorem~1]{ye2026sglm}.

By \eqref{eq: modified convergence}, the series in \eqref{eq: modified poisson} converges and solves the modified discrete Poisson equation, and \citep[Corollary~1]{ye2026sglm} gives $\tilde\phi_h \in C^4(\mathbb R^d)$. Differentiating the series term by term, \eqref{eq: modified decay} at the times $s = ih$ and $\lambda_0 h \Le 1$ give, for $j = 1, \dots, 4$,
\begin{equation*}
    \norm{\nabla^j \tilde\phi_h}_\infty \Le C L\, h \sum_{i=0}^\infty e^{-\lambda_0 i h} \Le C L .
\end{equation*}
The bound on the modified bias in \eqref{eq: modified class bounds} is \citep[Lemma~4]{ye2026sglm}. Finally, the bound (A.22) of \citep[Lemma~18]{ye2026sglm} for $e^{t\mathcal L}$, integrated over $t \Ge 0$ in \eqref{eq: poisson solution}, gives $\phi_0 \in C^4(\mathbb R^d)$ and \eqref{eq: phi0 bounds}.
\end{proof}

\subsection{Moments and invariant distribution}
\label{app: invariant}

The proofs of the theorems use moments of the chain that are uniform in time. Lemma~\ref{lem: invariant} bounds these moments by a Lyapunov estimate on the step $Y_{k+1} - Y_k = D_k + \zeta_k$, and gives the invariant distribution $\mu_h$ in Theorem~\ref{thm: bias} by Harris's ergodic theorem \citep[Theorem~1.2]{hairer2008yet}.

\begin{lemma}
\label{lem: invariant}
Under Assumptions~\ref{ass: U} and \ref{ass: g}, for every $h \in (0,h_0]$ and $P \Ge 2$, the chain $(Y_k)_{k \Ge 0}$ of \eqref{eq: nc sglm} satisfies, with $\mathbb E_k$ of \eqref{eq: filtration}, for $n = 1, \dots, 6$ and every $k \Ge 0$,
\begin{equation}
    \mathbb E_k |Y_{k+1}|^{2n} \Le \Bigl( 1 - \frac{nm}{16}\, h \Bigr) |Y_k|^{2n} + C h ,
    \label{eq: lyapunov}
\end{equation}
and has a unique invariant distribution $\mu_h$, with $\mu_h(|y|^{12}) \Le C$.
\end{lemma}

\begin{proof}[Proof of Lemma~\ref{lem: invariant}]
First, we verify the Lyapunov estimate \eqref{eq: lyapunov} from the conditional mean and the conditional moments of the step $Y_{k+1} - Y_k = D_k + \zeta_k$ of \eqref{eq: step split}. Since the noise factor $\mathcal S_h\bigl( \hat{\mathcal C}_P(Y_k;\bm\xi_k) \bigr)$ is independent of $\chi_k$ given $\mathcal F_k$, $\mathbb E_k[\zeta_k] = 0$. Since $\chi_k$ has mean $0$ given $\mathcal F_k$ and, by the unbiasedness condition, $\hat g_P(Z_k;\bm\xi_k)$ has mean $\nabla U(Z_k)$ given $\mathcal F_k$ and $\chi_k$,
\begin{equation*}
    \mathbb E_k[Y_{k+1} - Y_k] = \mathbb E_k[D_k] = -h\, \mathbb E_k[\nabla U(Z_k)] .
\end{equation*}
The bound $x \cdot \nabla U(x) \Ge \frac m4 |x|^2 - C$ of \citep[Lemma~11]{ye2026sglm} at $x = Z_k$, the bound $|\nabla U(Z_k)| \Le M(1 + |Z_k|)$, $\mathbb E_k |Z_k|^2 = |Y_k|^2 + \frac{dh}{2}$ and Young's inequality give
\begin{equation*}
    Y_k \cdot \mathbb E_k[\nabla U(Z_k)] \Ge \frac m8 |Y_k|^2 - C .
\end{equation*}
By \eqref{eq: step size}, the conditional moments of the step satisfy
\begin{equation*}
    \mathbb E_k |Y_{k+1} - Y_k|^q \Le C h^{\frac q2} + C h^q \bigl( 1 + |Y_k| \bigr)^q , \qquad 1 \Le q \Le 12 .
\end{equation*}
For $n = 1, \dots, 6$, Taylor's formula for $y \mapsto |y|^{2n}$ about $Y_k$ gives
\begin{equation*}
    |Y_{k+1}|^{2n} \Le |Y_k|^{2n} + 2n\, |Y_k|^{2n-2}\, Y_k \cdot (Y_{k+1} - Y_k) + C \bigl( |Y_k|^{2n-2}\, |Y_{k+1} - Y_k|^2 + |Y_{k+1} - Y_k|^{2n} \bigr) .
\end{equation*}
Taking $\mathbb E_k$ with the conditional mean, the lower bound on $Y_k \cdot \mathbb E_k[\nabla U(Z_k)]$ and the conditional moments of orders $2$ and $2n$ of the step gives
\begin{equation*}
    \mathbb E_k |Y_{k+1}|^{2n} \Le \Bigl( 1 - \frac{nm}{4}\, h \Bigr) |Y_k|^{2n} + C h\, |Y_k|^{2n-2} + C h^2 \bigl( 1 + |Y_k| \bigr)^{2n} + C h^n ,
\end{equation*}
and Young's inequality with $h \Le h_0$ gives \eqref{eq: lyapunov}.

Next, we verify the minorization required by Harris's ergodic theorem. With the constant $C$ of \eqref{eq: lyapunov} for $n = 1$, the level $R_W := 64C/m$ depends only on $m$, $M$, $R$ and $d$ and satisfies the condition $R_W > 2Ch/(\frac m{16} h)$ of the theorem on the level set. The minorization states that, for every $y$ in the level set $\{|y|^2 \Le R_W\}$, the law of $Y_1$ from $Y_0 = y$ is at least a constant times a fixed probability measure. Fix $y$ with $|y|^2 \Le R_W$. From $Y_0 = y$, since $\sqrt{2h}\, \chi_0 = 2v - y$ at $v = \frac y2 + \sqrt{h/2}\, \chi_0$, the step \eqref{eq: nc sglm} reads
\begin{equation}
    Y_1 = \mathcal T_{\bm\xi_0}\Bigl( \frac y2 + \sqrt{\frac h2}\, \chi_0 \Bigr) , \quad \mathcal T_{\bm\xi}(v) := 2 v + \Bigl( \mathcal S_h\bigl( \hat{\mathcal C}_P(y;\bm\xi) \bigr) - I_d \Bigr) (2v - y) - h\, \hat g_P\Bigl( \frac y2 + v;\bm\xi \Bigr) , \quad v \in \mathbb R^d ,
    \label{eq: nc map}
\end{equation}
where $\mathcal S_h\bigl( \hat{\mathcal C}_P(y;\bm\xi) \bigr)$ does not depend on $v$. The minorization holds if, for $\bm\xi_0$ in an event of probability at least $\frac12$, $\mathcal T_{\bm\xi_0}$ is Lipschitz with constant $3$ on the closed unit ball $\mathbb B$ and $\mathbb B \subset \mathcal T_{\bm\xi_0}(\mathbb B)$. Let $h_0$ also satisfy
\begin{equation}
    72 M h_0 \bigl( 1 + R_W^{\frac12} \bigr) \Le 1 , \qquad 16 h_0 M^2 \bigl( 1 + R_W^{\frac12} \bigr)^2 \bigl( 2 + R_W^{\frac12} \bigr) \Le 1 .
    \label{eq: h0 minorization}
\end{equation}
With $\bar\Lambda$ of \eqref{eq: jacobian sup}, we define the event
\begin{equation*}
    \Omega_0 := \biggl\{
    \bar\Lambda\Bigl( \frac y2;\bm\xi_0 \Bigr) \Le 4M , \quad
    \Bigl| \hat g_P\Bigl( \frac y2;\bm\xi_0 \Bigr) - \nabla U\Bigl( \frac y2 \Bigr) \Bigr| \Le 4M \bigl( 1 + R_W^{\frac12} \bigr) , \quad
    \norm{\hat{\mathcal C}_P(y;\bm\xi_0)} \Le \frac{4M^2 (1 + R_W^{\frac12})^2}{P-1} \biggr\} .
\end{equation*}
Since $|y| \Le R_W^{1/2}$, the bounds \eqref{eq: jacobian moment}, \eqref{eq: batch variance} at $x = \frac y2$ and \eqref{eq: covariance approximation bound} with $r = 1$ give
\begin{equation*}
\begin{aligned}
    \mathbb P(\Omega_0^c)
    & \Le \frac{\mathbb E_{\bm\xi_0}\bigl[ \bar\Lambda(\frac y2;\bm\xi_0)^2 \bigr]}{16M^2}
    + \frac{\mathbb E_{\bm\xi_0}\bigl[ |\hat g_P(\frac y2;\bm\xi_0) - \nabla U(\frac y2)|^2 \bigr]}{16M^2 (1 + R_W^{\frac12})^2}
    + \frac{(P-1)\, \mathbb E_{\bm\xi_0}\bigl[ \norm{\hat{\mathcal C}_P(y;\bm\xi_0)} \bigr]}{4M^2 (1 + R_W^{\frac12})^2} \\
    & \Le \frac1{16} + \frac1{16P} + \frac14 < \frac12 .
\end{aligned}
\end{equation*}
On $\Omega_0$, for $v, v' \in \mathbb B$, the definition of $\bar\Lambda$, $|\nabla U(\frac y2)| \Le M(1 + R_W^{1/2})$, \eqref{eq: factor bounds} and \eqref{eq: h0 minorization} give
\begin{equation*}
\begin{gathered}
    h \Bigl| \hat g_P\Bigl( \frac y2 + v;\bm\xi_0 \Bigr) - \hat g_P\Bigl( \frac y2 + v';\bm\xi_0 \Bigr) \Bigr| \Le 4M h\, |v - v'| \Le \frac18\, |v - v'| , \\
    h \Bigl| \hat g_P\Bigl( \frac y2 + v;\bm\xi_0 \Bigr) \Bigr| \Le 9Mh \bigl( 1 + R_W^{\frac12} \bigr) \Le \frac18 , \\
    \Bigl\| \mathcal S_h\bigl( \hat{\mathcal C}_P(y;\bm\xi_0) \bigr) - I_d \Bigr\|\, |2v - y| \Le 2 h M^2 \bigl( 1 + R_W^{\frac12} \bigr)^2 \bigl( 2 + R_W^{\frac12} \bigr) \Le \frac18 , \\
    \Bigl\| \mathcal S_h\bigl( \hat{\mathcal C}_P(y;\bm\xi_0) \bigr) - I_d \Bigr\| \Le 2 h M^2 \bigl( 1 + R_W^{\frac12} \bigr)^2 \Le \frac1{16} .
\end{gathered}
\end{equation*}
Hence $\mathcal T_{\bm\xi_0}$ is Lipschitz with constant $2 + \frac18 + \frac18 \Le 3$ on $\mathbb B$, and for $w \in \mathbb B$ the map
\begin{equation*}
    v \mapsto \frac12 \Bigl( w - \Bigl( \mathcal S_h\bigl( \hat{\mathcal C}_P(y;\bm\xi_0) \bigr) - I_d \Bigr) (2v - y) + h\, \hat g_P\Bigl( \frac y2 + v;\bm\xi_0 \Bigr) \Bigr)
\end{equation*}
sends $\mathbb B$ into the ball of radius $\frac12 (1 + \frac18 + \frac18) = \frac58$ and is Lipschitz with constant $\frac12 (\frac18 + \frac18) = \frac18$ on $\mathbb B$; its fixed point $v \in \mathbb B$ solves $\mathcal T_{\bm\xi_0}(v) = w$, so $\mathbb B \subset \mathcal T_{\bm\xi_0}(\mathbb B)$. For a Borel set $\Gamma \subset \mathbb R^d$, the inclusion $\Gamma \cap \mathbb B \subset \mathcal T_{\bm\xi_0}(\mathcal T_{\bm\xi_0}^{-1}(\Gamma) \cap \mathbb B)$ and the Lipschitz bound give, on $\Omega_0$, with $\mathrm{Leb}$ the Lebesgue measure,
\begin{equation*}
    \mathrm{Leb}(\Gamma \cap \mathbb B) \Le 3^d\, \mathrm{Leb}\bigl( \mathcal T_{\bm\xi_0}^{-1}(\Gamma) \cap \mathbb B \bigr) .
\end{equation*}
Since $\frac y2 + \sqrt{h/2}\, \chi_0 \sim \mathcal N(\frac y2, \frac h2 I_d)$ is independent of $\bm\xi_0$ and its density on $\mathbb B$ is at least a constant $\beta_h > 0$ depending only on $h$, $d$ and $R_W$, \eqref{eq: nc map} gives, for $Y_0 = y$,
\begin{equation*}
    \mathbb P\bigl( Y_1 \in \Gamma \bigr) \Ge \mathbb P(\Omega_0)\, \frac{\beta_h}{3^d}\, \mathrm{Leb}(\Gamma \cap \mathbb B) \Ge \frac{\beta_h}{2 \cdot 3^d}\, \mathrm{Leb}(\Gamma \cap \mathbb B) ,
\end{equation*}
the minorization with the uniform distribution on $\mathbb B$.

Finally, Harris's ergodic theorem gives the unique invariant distribution $\mu_h$, and the law of $Y_k$ from $Y_0 = 0$ converges to $\mu_h$ in total variation. Since $\mathbb E|Y_k|^{12} \Le C$ by \eqref{eq: lyapunov} for $n = 6$, Fatou's lemma gives $\mu_h(|y|^{12}) \Le \liminf_{k \to \infty} \mathbb E|Y_k|^{12} \Le C$.
\end{proof}

\subsection{Local weak error}
\label{app: local}

The batch noise $\hat g_P(Z_k;\bm\xi_k) - \nabla U(Z_k)$ in $D_k$ of \eqref{eq: step split} contributes to the local weak error a term of order $h^2$ linear in $\mathcal C/P$, the noise correction cancels this term up to $\mathcal C(Z_k) - \mathcal C(Y_k)$, and Lemma~\ref{lem: local} bounds the remaining local weak error by $C h^3$. For a tensor $T$ of order $j$ and vectors $v_1, \dots, v_i$ with $i \Le j$, $T[v_1, \dots, v_i]$ is the tensor of order $j - i$ obtained by contracting $T$ with $v_1, \dots, v_i$.

\begin{lemma}
\label{lem: local}
Under Assumptions~\ref{ass: U} and \ref{ass: g}, let $h \in (0,h_0]$ and $P \Ge 2$, and let $G \in C^4(\mathbb R^d)$ have bounded derivatives of orders $1$ to $4$. Then the chain $(Y_k)_{k \Ge 0}$ of \eqref{eq: nc sglm} and $\tilde Y_k$ of \eqref{eq: modified step} satisfy, with $\mathbb E_k$ of \eqref{eq: filtration}, for every $k \Ge 0$,
\begin{equation}
    \Bigl| \mathbb E_k\bigl[ G(Y_{k+1}) - G(\tilde Y_k(h)) \bigr] \Bigr| \Le C h^3 \sum_{j=1}^4 \norm{\nabla^j G}_\infty \bigl( 1 + |Y_k| \bigr)^6 .
    \label{eq: local}
\end{equation}
\end{lemma}

\begin{proof}[Proof of Lemma~\ref{lem: local}]
By \eqref{eq: step split}, the step reads $Y_{k+1} = Y_k + D_k + \zeta_k$, so that
\begin{equation}
    \mathbb E_k\bigl[ G(Y_{k+1}) - G(\tilde Y_k(h)) \bigr]
    = \mathbb E_k\bigl[ G(Y_k + D_k) - G(\tilde Y_k(h)) \bigr] + \mathbb E_k\bigl[ G(Y_k + D_k + \zeta_k) - G(Y_k + D_k) \bigr] ,
    \label{eq: local split}
\end{equation}
where the two terms are the effects of the SGLM displacement $D_k$ and of the noise correction $\zeta_k$, respectively.

We show that the step of \eqref{eq: sglm} satisfies
\begin{equation}
    \Bigl| \mathbb E_k\bigl[ G(Y_k + D_k) - G(\tilde Y_k(h)) \bigr] - \frac{h^2}{2P}\, \nabla^2 G(Y_k) : \mathbb E_k\bigl[ \mathcal C(Z_k) \bigr] \Bigr| \Le C h^3 \sum_{j=1}^4 \norm{\nabla^j G}_\infty \bigl( 1 + |Y_k| \bigr)^6 ,
    \label{eq: sglm step}
\end{equation}
that the contribution of the noise correction satisfies
\begin{equation}
    \Bigl| \mathbb E_k\bigl[ G(Y_k + D_k + \zeta_k) - G(Y_k + D_k) \bigr] + \frac{h^2}{2P}\, \nabla^2 G(Y_k) : \mathcal C(Y_k) \Bigr| \Le C h^3 \sum_{j=2}^4 \norm{\nabla^j G}_\infty \bigl( 1 + |Y_k| \bigr)^5 ,
    \label{eq: correction expansion}
\end{equation}
and that the sum of the terms of order $h^2$ in \eqref{eq: sglm step} and \eqref{eq: correction expansion} satisfies
\begin{equation}
    \frac{h^2}{2P}\, \Bigl| \nabla^2 G(Y_k) : \bigl( \mathbb E_k[\mathcal C(Z_k)] - \mathcal C(Y_k) \bigr) \Bigr| \Le C h^3 \norm{\nabla^2 G}_\infty \bigl( 1 + |Y_k| \bigr)^2 .
    \label{eq: covariance shift}
\end{equation}
Inserting \eqref{eq: sglm step}--\eqref{eq: covariance shift} into \eqref{eq: local split} gives \eqref{eq: local}.

For \eqref{eq: sglm step}, we compare the state $Y_k + D_k$ with the state $Y_k + \widebar D_k$ after the LM step of \eqref{eq: lm step}. The full gradient satisfies \citep[Assumption~2]{ye2026sglm} with the variance bound $0$, and \citep[Lemma~8]{ye2026sglm} for one step of LM from $Y_k$, in which the covariance of the gradient noise vanishes, gives
\begin{equation}
    \Bigl| \mathbb E_k\bigl[ G(Y_k + \widebar D_k) - G(\tilde Y_k(h)) \bigr] \Bigr| \Le C h^3 \sum_{j=1}^4 \norm{\nabla^j G}_\infty \bigl( 1 + |Y_k| \bigr)^6 .
    \label{eq: lm step local}
\end{equation}
By \eqref{eq: lm step}, $D_k - \widebar D_k$ is $-h$ times the batch noise $\hat g_P(Z_k;\bm\xi_k) - \nabla U(Z_k)$. Given $\mathcal F_k$ and $\chi_k$, which determine $Z_k$ and $\widebar D_k$ and are independent of $\bm\xi_k$, the batch noise has mean $0$ and covariance $\mathcal C(Z_k)/P$ by \eqref{eq: batch covariance}, and a moment of order $3$ at most $C (1 + |Z_k|)^3$ by \eqref{eq: batch moments}. Taylor's formula for $G$ about $Y_k + \widebar D_k$ to the order $2$ gives
\begin{equation}
    \Bigl| \mathbb E_k\bigl[ G(Y_k + D_k) - G(Y_k + \widebar D_k) \bigr] - \frac{h^2}{2P}\, \mathbb E_k\bigl[ \nabla^2 G(Y_k + \widebar D_k) : \mathcal C(Z_k) \bigr] \Bigr| \Le C h^3 \norm{\nabla^3 G}_\infty \bigl( 1 + |Y_k| \bigr)^3 .
    \label{eq: batch noise expansion}
\end{equation}
In \eqref{eq: batch noise expansion}, Taylor's formula for $\nabla^2 G$ about $Y_k$ to the order $1$ gives
\begin{equation*}
    \bigl\| \nabla^2 G(Y_k + \widebar D_k) - \nabla^2 G(Y_k) - \nabla^3 G(Y_k)[\widebar D_k] \bigr\| \Le \frac12\, \norm{\nabla^4 G}_\infty\, |\widebar D_k|^2 .
\end{equation*}
Since $\chi_k$ has mean $0$ given $\mathcal F_k$, the part $\sqrt{2h}\, \chi_k$ of $\widebar D_k$ satisfies $\mathbb E_k\bigl[ \nabla^3 G(Y_k)[\chi_k] : \mathcal C(Z_k) \bigr] = \mathbb E_k\bigl[ \nabla^3 G(Y_k)[\chi_k] : \bigl( \mathcal C(Z_k) - \mathcal C(Y_k) \bigr) \bigr]$. Hence \eqref{eq: covariance growth}, $Z_k - Y_k = \sqrt{h/2}\, \chi_k$ and $|\nabla U(Z_k)| \Le M (1 + |Z_k|)$ give
\begin{equation}
    \Bigl| \mathbb E_k\bigl[ \nabla^2 G(Y_k + \widebar D_k) : \mathcal C(Z_k) \bigr] - \nabla^2 G(Y_k) : \mathbb E_k\bigl[ \mathcal C(Z_k) \bigr] \Bigr| \Le C h \bigl( \norm{\nabla^3 G}_\infty + \norm{\nabla^4 G}_\infty \bigr) \bigl( 1 + |Y_k| \bigr)^4 .
    \label{eq: hessian shift}
\end{equation}
Adding \eqref{eq: lm step local} and \eqref{eq: batch noise expansion} and inserting \eqref{eq: hessian shift} gives \eqref{eq: sglm step}.

For \eqref{eq: correction expansion}, Taylor's formula for $G$ about $Y_k + D_k$ and for $\nabla G$ about $Y_k$ gives
\begin{equation}
\begin{gathered}
    G(Y_k + D_k + \zeta_k) - G(Y_k + D_k) = \nabla G(Y_k + D_k) \cdot \zeta_k + \varrho_2^{\zeta_k} , \\
    \nabla G(Y_k + D_k) = \nabla G(Y_k) + \nabla^2 G(Y_k)[D_k] + \frac12\, \nabla^3 G(Y_k)[D_k, D_k] + \varrho_3^{D_k} ,
\end{gathered}
    \label{eq: correction taylor}
\end{equation}
with $|\varrho_2^{\zeta_k}| \Le \frac12 \norm{\nabla^2 G}_\infty |\zeta_k|^2$ and $|\varrho_3^{D_k}| \Le \frac16 \norm{\nabla^4 G}_\infty |D_k|^3$. Inserting the expansion of $\nabla G(Y_k + D_k)$ into the first identity of \eqref{eq: correction taylor} gives
\begin{equation}
    G(Y_k + D_k + \zeta_k) - G(Y_k + D_k) = \nabla G(Y_k) \cdot \zeta_k + \nabla^2 G(Y_k)[D_k, \zeta_k] + \frac12\, \nabla^3 G(Y_k)[D_k, D_k, \zeta_k] + \varrho_3^{D_k} \cdot \zeta_k + \varrho_2^{\zeta_k} .
    \label{eq: correction terms}
\end{equation}

The moments \eqref{eq: step size} of $\zeta_k$, with the bound $C h^3 (1 + |Y_k|)^4$ for $q = 2$, and of $D_k$, with $q = 6$, and the Cauchy--Schwarz inequality give
\begin{equation}
    \mathbb E_k |\varrho_2^{\zeta_k}| + \mathbb E_k \bigl| \varrho_3^{D_k} \cdot \zeta_k \bigr| \Le C h^3 \bigl( \norm{\nabla^2 G}_\infty + \norm{\nabla^4 G}_\infty \bigr) \bigl( 1 + |Y_k| \bigr)^5 .
    \label{eq: correction remainders}
\end{equation}
The noise correction $\zeta_k$ is linear in $\chi_k$, and its coefficient $\sqrt{2h}\, \bigl( \mathcal S_h( \hat{\mathcal C}_P(Y_k;\bm\xi_k) ) - I_d \bigr)$ and $\hat g_P(Y_k;\bm\xi_k)$ are independent of $\chi_k$ given $\mathcal F_k$. Hence
\begin{equation}
    \mathbb E_k\bigl[ \nabla G(Y_k) \cdot \zeta_k \bigr] = 0 , \qquad \mathbb E_k\bigl[ \nabla^2 G(Y_k)[\hat g_P(Y_k;\bm\xi_k), \zeta_k] \bigr] = 0 .
    \label{eq: correction mean zero}
\end{equation}

In the term $\nabla^2 G(Y_k)[D_k, \zeta_k]$ of \eqref{eq: correction terms}, \eqref{eq: step split} gives
\begin{equation}
    D_k = \sqrt{2h}\, \chi_k - h\, \hat g_P(Y_k;\bm\xi_k) - h\, \bigl( \hat g_P(Z_k;\bm\xi_k) - \hat g_P(Y_k;\bm\xi_k) \bigr) .
    \label{eq: displacement split}
\end{equation}
The part $\sqrt{2h}\, \chi_k$ of \eqref{eq: displacement split} gives, by $\mathbb E[\chi_k^{\otimes 2}] = I_d$,
\begin{equation}
    \sqrt{2h}\, \mathbb E_k\bigl[ \nabla^2 G(Y_k)[\chi_k, \zeta_k] \bigr] = 2h\, \nabla^2 G(Y_k) : \mathbb E_k\Bigl[ \mathcal S_h\bigl( \hat{\mathcal C}_P(Y_k;\bm\xi_k) \bigr) - I_d \Bigr] ,
    \label{eq: correction chi part}
\end{equation}
and \eqref{eq: factor bounds}, the mean in \eqref{eq: covariance approximation} and \eqref{eq: covariance approximation bound} with $r = 2$ give
\begin{equation}
    \biggl| 2h\, \nabla^2 G(Y_k) : \mathbb E_k\Bigl[ \mathcal S_h\bigl( \hat{\mathcal C}_P(Y_k;\bm\xi_k) \bigr) - I_d \Bigr] + \frac{h^2}{2P}\, \nabla^2 G(Y_k) : \mathcal C(Y_k) \biggr| \Le C h^3 \norm{\nabla^2 G}_\infty \bigl( 1 + |Y_k| \bigr)^4 ,
    \label{eq: correction second order}
\end{equation}
which gives the term of order $h^2$ in \eqref{eq: correction expansion}. The part $-h\, \hat g_P(Y_k;\bm\xi_k)$ gives a term of mean $0$ by \eqref{eq: correction mean zero}. For the part $-h\, (\hat g_P(Z_k;\bm\xi_k) - \hat g_P(Y_k;\bm\xi_k))$, \eqref{eq: batch lipschitz} with $Z_k - Y_k = \sqrt{h/2}\, \chi_k$, \eqref{eq: correction size} and H\"older's inequality with \eqref{eq: jacobian moment}, \eqref{eq: batch moments} and \eqref{eq: covariance approximation bound} give
\begin{equation}
\begin{aligned}
    & h \Bigl| \mathbb E_k\bigl[ \nabla^2 G(Y_k)\bigl[ \hat g_P(Z_k;\bm\xi_k) - \hat g_P(Y_k;\bm\xi_k), \zeta_k \bigr] \bigr] \Bigr| \\
    & \Le \frac{h^3}{2}\, \norm{\nabla^2 G}_\infty\, \mathbb E_k\Bigl[ \bigl( \bar\Lambda(Y_k;\bm\xi_k) + M + |\hat g_P(Z_k;\bm\xi_k) - \nabla U(Z_k)| + |\hat g_P(Y_k;\bm\xi_k) - \nabla U(Y_k)| \bigr) \\
    & \quad \times \norm{\hat{\mathcal C}_P(Y_k;\bm\xi_k)}\, |\chi_k|^2 \Bigr] \Le C h^3 \norm{\nabla^2 G}_\infty \bigl( 1 + |Y_k| \bigr)^3 .
\end{aligned}
    \label{eq: correction lipschitz part}
\end{equation}

In the term $\frac12 \nabla^3 G(Y_k)[D_k, D_k, \zeta_k]$ of \eqref{eq: correction terms}, the part with $\sqrt{2h}\, \chi_k$ in both factors $D_k$ is a cubic form in $\chi_k$ with coefficients independent of $\chi_k$ given $\mathcal F_k$, whose conditional expectation vanishes. The other parts contain the factor $h\, \hat g_P(Z_k;\bm\xi_k)$, whose moments given $\mathcal F_k$ and $\chi_k$ are bounded by \eqref{eq: batch moments} at $x = Z_k$, and H\"older's inequality with the bound $\mathbb E_k |\zeta_k|^3 \Le C h^{\frac92} (1 + |Y_k|)^6$ of \eqref{eq: step size} gives
\begin{equation}
    \frac12\, \Bigl| \mathbb E_k\bigl[ \nabla^3 G(Y_k)[D_k, D_k, \zeta_k] \bigr] \Bigr| \Le C h^3 \norm{\nabla^3 G}_\infty \bigl( 1 + |Y_k| \bigr)^4 .
    \label{eq: correction cubic}
\end{equation}
Inserting \eqref{eq: correction remainders}--\eqref{eq: correction cubic} into \eqref{eq: correction terms} gives \eqref{eq: correction expansion}.

For \eqref{eq: covariance shift}, $Z_k - Y_k = \sqrt{h/2}\, \chi_k$ with $\chi_k$ independent of $\mathcal F_k$, so $\mathbb E_k[\mathcal C(Z_k)] = (e^{\frac h4 \Delta} \mathcal C)(Y_k)$, with the heat semigroup $e^{t\Delta}$ acting entrywise. By \eqref{eq: covariance growth}, $e^{t\Delta} \mathcal C \to \mathcal C$ as $t \to 0$, and by \eqref{eq: covariance laplacian}, $\partial_t\, e^{t\Delta} \mathcal C = e^{t\Delta} \Delta \mathcal C$ for $t > 0$, so that, with $\chi \sim \mathcal N(0, I_d)$ and $h \Le 1$,
\begin{equation}
    \bigl\| \mathbb E_k[\mathcal C(Z_k)] - \mathcal C(Y_k) \bigr\| \Le \int_0^{h/4} \bigl\| (e^{t\Delta} \Delta \mathcal C)(Y_k) \bigr\| \,\D t \Le M \int_0^{h/4} \mathbb E\bigl( 1 + |Y_k| + \sqrt{2t}\, |\chi| \bigr)^2 \,\D t \Le C h \bigl( 1 + |Y_k| \bigr)^2 ,
    \label{eq: covariance shift bound}
\end{equation}
which gives \eqref{eq: covariance shift}.
\end{proof}

\section{Proof of Theorem~\ref{thm: mse}: MSE estimate}
\label{app: mse}

The proof follows the proof of the MSE bound of SGLM in \citep[Theorem~3]{ye2026sglm}, with Lemmas~\ref{lem: regular}, \ref{lem: invariant} and \ref{lem: local} in place of their counterparts for SGLM.

By \eqref{eq: test function shift}, the differences $f(Z_k) - \tilde f_h(Y_k)$ are martingale differences, and, since $f$ is $L$-Lipschitz,
\begin{equation*}
    \mathbb E_k\bigl[ \bigl( f(Z_k) - \tilde f_h(Y_k) \bigr)^2 \bigr] \Le \mathbb E_k\bigl[ \bigl( f(Z_k) - f(Y_k) \bigr)^2 \bigr] \Le L^2\, \mathbb E_k |Z_k - Y_k|^2 = \frac{dh}{2}\, L^2 .
\end{equation*}
With $f(Z_k) = \tilde f_h(Y_k) + (f(Z_k) - \tilde f_h(Y_k))$ in \eqref{eq: mse}, the Cauchy--Schwarz inequality, the orthogonality of these martingale differences and the bound on the modified bias in \eqref{eq: modified class bounds} give, with the time average error $\frac1N \sum_{k=0}^{N-1} (\tilde f_h(Y_k) - \tilde\pi_h(\tilde f_h))$,
\begin{equation}
    \mathrm{MSE}(N, h) \Le 3\, \mathbb E \Biggl[ \biggl| \frac1N \sum_{k=0}^{N-1} \bigl( \tilde f_h(Y_k) - \tilde\pi_h(\tilde f_h) \bigr) \biggr|^2 \Biggr] + C L^2 \Bigl( \frac{1}{Nh} + h^4 \Bigr) .
    \label{eq: mse split}
\end{equation}
Telescoping $\tilde\phi_h(Y_{k+1}) - \tilde\phi_h(Y_k)$ along the chain gives the time-averaged error formula
\begin{equation}
    \frac1N \sum_{k=0}^{N-1} \bigl( \tilde f_h(Y_k) - \tilde\pi_h(\tilde f_h) \bigr)
    = \frac{\tilde\phi_h(Y_0) - \tilde\phi_h(Y_N)}{Nh} + \frac1N \sum_{k=0}^{N-1} \Upsilon_k + \frac1N \sum_{k=0}^{N-1} \Psi_k ,
    \label{eq: time average formula}
\end{equation}
with the discretization term and the martingale difference
\begin{equation}
    \Upsilon_k := \frac{\tilde\phi_h(Y_{k+1}) - \tilde\phi_h(\tilde Y_k(h))}{h} , \qquad
    \Psi_k := \frac{\tilde\phi_h(\tilde Y_k(h)) - \tilde\phi_h(Y_k)}{h} + \tilde f_h(Y_k) - \tilde\pi_h(\tilde f_h) ,
    \label{eq: Upsilon Psi}
\end{equation}
where $\Upsilon_k$ and $\Psi_k$ are $\mathcal F_{k+1}$-measurable and $\mathbb E_k \Psi_k = 0$ by \eqref{eq: modified semigroup} and \eqref{eq: modified poisson}. The conditional mean $\mathbb E_k \Upsilon_k$ is the local weak error on $\tilde\phi_h$ of one step of NC-SGLM against the modified dynamics \eqref{eq: modified step}, divided by $h$.

\begin{proof}[Proof of Theorem~\ref{thm: mse}]
Let $h \in (0,h_0]$, $P \Ge 2$ and $N \Ge 1$. Taking expectations in \eqref{eq: lyapunov} with $n = 6$ and iterating over $k$ gives
\begin{equation}
    \mathbb E|Y_k|^{12} \Le C \bigl( 1 + |Y_0| \bigr)^{12} , \qquad k \Ge 0 ,
    \label{eq: nc moments}
\end{equation}
and \eqref{eq: nc moments}, \eqref{eq: step size} and the bound $\mathbb E_k |\tilde Y_k(h) - Y_k|^2 \Le C h (1 + |Y_k|)^2$, which follows from \citep[Lemma~6]{ye2026sglm}, give
\begin{equation}
    \mathbb E |Y_{k+1} - Y_k|^2 + \mathbb E |\tilde Y_k(h) - Y_k|^2 \Le C h \bigl( 1 + |Y_0| \bigr)^2 .
    \label{eq: nc second moments}
\end{equation}

For $Nh \Ge 1$, \eqref{eq: time average formula} and the Cauchy--Schwarz inequality bound the mean square time average error by
\begin{equation}
    \frac{3}{N^2 h^2}\, \mathbb E\bigl| \tilde\phi_h(Y_0) - \tilde\phi_h(Y_N) \bigr|^2
    + \frac{3}{N^2}\, \mathbb E \biggl| \sum_{k=0}^{N-1} \Upsilon_k \biggr|^2
    + \frac{3}{N^2}\, \mathbb E \biggl| \sum_{k=0}^{N-1} \Psi_k \biggr|^2 ,
    \label{eq: three terms}
\end{equation}
the sum of the boundary term, the discretization term and the martingale term. By the Lipschitz bound on $\tilde\phi_h$ in \eqref{eq: modified class bounds} and \eqref{eq: nc moments}, the boundary term satisfies
\begin{equation*}
    \frac{3}{N^2 h^2}\, \mathbb E\bigl| \tilde\phi_h(Y_0) - \tilde\phi_h(Y_N) \bigr|^2 \Le \frac{C L^2}{(Nh)^2} \bigl( 1 + |Y_0| \bigr)^2 \Le \frac{C L^2}{Nh} \bigl( 1 + |Y_0| \bigr)^2 .
\end{equation*}
In the discretization term, $\Upsilon_k$ is split into its conditional mean $\mathbb E_k \Upsilon_k$ and the fluctuation $\Upsilon_k - \mathbb E_k \Upsilon_k$. By \eqref{eq: Upsilon Psi}, Lemma~\ref{lem: local} with $G = \tilde\phi_h$ and \eqref{eq: modified class bounds} give
\begin{equation*}
    |\mathbb E_k \Upsilon_k| \Le C L h^2 \bigl( 1 + |Y_k| \bigr)^6 ,
\end{equation*}
and Jensen's inequality and \eqref{eq: nc moments} give
\begin{equation*}
    \frac{1}{N^2}\, \mathbb E \biggl| \sum_{k=0}^{N-1} \mathbb E_k \Upsilon_k \biggr|^2 \Le C L^2 \bigl( 1 + |Y_0| \bigr)^{12} h^4 .
\end{equation*}
Since $\mathbb E_k \Psi_k = 0$ and $\Psi_k - h^{-1} \bigl( \tilde\phi_h(\tilde Y_k(h)) - \tilde\phi_h(Y_k) \bigr)$ is $\mathcal F_k$-measurable, the Lipschitz bound on $\tilde\phi_h$ and \eqref{eq: nc second moments} give, for the martingale differences $\Psi_k$ and $\Upsilon_k - \mathbb E_k \Upsilon_k$,
\begin{equation*}
    \mathbb E|\Psi_k|^2 + \mathbb E\bigl| \Upsilon_k - \mathbb E_k \Upsilon_k \bigr|^2 \Le \frac{1}{h^2}\, \mathbb E\bigl| \tilde\phi_h(\tilde Y_k(h)) - \tilde\phi_h(Y_k) \bigr|^2 + \mathbb E|\Upsilon_k|^2 \Le \frac{C L^2}{h} \bigl( 1 + |Y_0| \bigr)^2 ,
\end{equation*}
and their orthogonality bounds the martingale term and the sum of the fluctuations by
\begin{equation*}
    \frac{3}{N^2}\, \mathbb E \biggl| \sum_{k=0}^{N-1} \Psi_k \biggr|^2 + \frac{1}{N^2}\, \mathbb E \biggl| \sum_{k=0}^{N-1} \bigl( \Upsilon_k - \mathbb E_k \Upsilon_k \bigr) \biggr|^2 \Le \frac{C L^2}{Nh} \bigl( 1 + |Y_0| \bigr)^2 .
\end{equation*}
Inserting the bounds on the boundary term, on the conditional means $\mathbb E_k \Upsilon_k$, and on the martingale term and the fluctuations into \eqref{eq: three terms} and \eqref{eq: mse split} proves \eqref{eq: mse bound} for $Nh \Ge 1$. For $Nh < 1$, $|f(x) - \pi(f)| \Le C L (1 + |x|)$ by Assumption~\ref{ass: f} and the moments of $\pi$ \citep[Lemma~11]{ye2026sglm}, and $\mathbb E |Z_k|^2 \Le C (1 + |Y_0|)^2$ by \eqref{eq: nc moments}, so that
\begin{equation*}
    \mathrm{MSE}(N,h) \Le C L^2 \bigl( 1 + |Y_0| \bigr)^2 \Le \frac{C L^2}{Nh} \bigl( 1 + |Y_0| \bigr)^2 .
\end{equation*}
\end{proof}

\section{Proof of Theorem~\ref{thm: uniform weak}: uniform-in-time weak error}
\label{app: uniform}

Recall that $(Y_0(t))_{t \Ge 0}$ is the solution of the overdamped Langevin dynamics \eqref{eq: overdamped langevin} with $Y_0(0) = Y_0$. For $t \Ge 0$ and a measurable function $F$ of polynomial growth, the semigroup $e^{t\mathcal L}$ satisfies
\begin{equation}
    (e^{t\mathcal L} F)(y) = \mathbb E\bigl[ F(Y_0(t)) \bigr] , \qquad Y_0 = y .
    \label{eq: langevin semigroup}
\end{equation}
The proof of Theorem~\ref{thm: uniform weak} splits the weak error $\mathbb E[f(Z_n)] - \mathbb E[f(Y_0(nh))]$ into two differences.
\begin{itemize}
    \item The first difference is $\mathbb E[\tilde f_h(Y_n)] - (e^{nh\tilde{\mathcal L}_h} \tilde f_h)(Y_0)$ between NC-SGLM and the modified dynamics \eqref{eq: modified step}. It sums the local weak errors of Lemma~\ref{lem: local} and is of order $h^2$ uniformly in time.
    \item The second difference is $(e^{nh\tilde{\mathcal L}_h} \tilde f_h)(Y_0) - (e^{nh\mathcal L} f)(Y_0)$ between the modified dynamics and the overdamped Langevin dynamics. By Lemma~\ref{lem: langevin ergodicity}, it is the modified bias of order $h^2$ plus a term of order $h$ that decays exponentially in $nh$.
\end{itemize}
Appendix~\ref{app: langevin ergodicity} proves the ergodicity estimate of Lemma~\ref{lem: langevin ergodicity}, Appendix~\ref{app: uniform proof} proves Theorem~\ref{thm: uniform weak}, and Appendix~\ref{app: first order} shows by an example that the term of first order in \eqref{eq: uniform weak} cannot be removed.

\subsection{Ergodicity estimate for functions of quadratic growth}
\label{app: langevin ergodicity}

Lemma~\ref{lem: langevin ergodicity} bounds $(e^{t\mathcal L} F)(y) - \pi(F)$ by a term decaying exponentially in $t$.

\begin{lemma}
\label{lem: langevin ergodicity}
Under Assumption~\ref{ass: U}, there are $C$ and $\lambda_1 > 0$, depending only on $m$, $M$, $R$ and $d$, such that for every $K \Ge 0$ and every $F : \mathbb R^d \to \mathbb R$ with $|F(x) - F(x')| \Le K (1 + |x| + |x'|)\, |x - x'|$ for $x, x' \in \mathbb R^d$,
\begin{equation}
    \bigl| (e^{t\mathcal L} F)(y) - \pi(F) \bigr| \Le C K e^{-\lambda_1 t} \bigl( 1 + |y|^2 \bigr), \qquad t \Ge 0, \quad y \in \mathbb R^d .
    \label{eq: langevin ergodicity}
\end{equation}
\end{lemma}

\begin{proof}[Proof of Lemma~\ref{lem: langevin ergodicity}]
Let $(Y_0(t))_{t \Ge 0}$ be the solution of the overdamped Langevin dynamics \eqref{eq: overdamped langevin} with $Y_0(0) = y$, and let $2\lambda_1$ be the rate of \citep[Theorem~1]{ye2026sglm}. It\^o's formula for $|Y_0(t)|^4$ and the bound $x \cdot \nabla U(x) \Ge \frac m4 |x|^2 - C$ of \citep[Lemma~11]{ye2026sglm} give
\begin{equation}
    \mathbb E |Y_0(t)|^4 \Le |y|^4 + C , \qquad t \Ge 0 ,
    \label{eq: langevin fourth moment}
\end{equation}
and $\pi(|x|^4) \Le C$ by \citep[Lemma~11]{ye2026sglm}. By the Kantorovich--Rubinstein duality, the bound (3.8) of \citep[Theorem~1]{ye2026sglm} gives, for every $t \Ge 0$, a random vector $X$ with the law $\pi$ such that
\begin{equation}
    \mathbb E |Y_0(t) - X| = \sup_{\norm{\nabla \psi}_\infty \Le 1} \bigl| (e^{t\mathcal L} \psi)(y) - \pi(\psi) \bigr| \Le C (1 + |y|)\, e^{-2\lambda_1 t} .
    \label{eq: langevin coupling}
\end{equation}
Since $(e^{t\mathcal L} F)(y) - \pi(F) = \mathbb E\bigl[ F(Y_0(t)) - F(X) \bigr]$ and $|Y_0(t) - X| \Le 1 + |Y_0(t)| + |X|$, the condition on $F$ and the Cauchy--Schwarz inequality give
\begin{equation*}
    \bigl| (e^{t\mathcal L} F)(y) - \pi(F) \bigr| \Le K\, \mathbb E\bigl[ \bigl( 1 + |Y_0(t)| + |X| \bigr) |Y_0(t) - X| \bigr] \Le K \Bigl( \mathbb E\bigl( 1 + |Y_0(t)| + |X| \bigr)^3 \Bigr)^{\frac12} \bigl( \mathbb E |Y_0(t) - X| \bigr)^{\frac12} ,
\end{equation*}
and \eqref{eq: langevin fourth moment}, $\pi(|x|^4) \Le C$ and \eqref{eq: langevin coupling} give \eqref{eq: langevin ergodicity}.
\end{proof}

% human check ends here
\subsection{Proof of Theorem~\ref{thm: uniform weak}}
\label{app: uniform proof}

\begin{proof}[Proof of Theorem~\ref{thm: uniform weak}]
Let $h \in (0,h_0]$, $P \Ge 2$, $n \Ge 0$ and $Y_0 \in \mathbb R^d$, and let $\lambda_0$ be the rate of Lemma~\ref{lem: regular}. By \eqref{eq: test function shift} and \eqref{eq: langevin semigroup}, the weak error splits as
\begin{equation}
    \mathbb E[f(Z_n)] - \mathbb E[f(Y_0(nh))] = \underbrace{\mathbb E[\tilde f_h(Y_n)] - (e^{nh\tilde{\mathcal L}_h} \tilde f_h)(Y_0)}_{\mathcal D_{n,h}^{(1)}} + \underbrace{(e^{nh\tilde{\mathcal L}_h} \tilde f_h)(Y_0) - (e^{nh\mathcal L} f)(Y_0)}_{\mathcal D_{n,h}^{(2)}} . \vspace{-10pt}
    \label{eq: uniform split}
\end{equation}

For $\mathcal D_{n,h}^{(1)}$, telescoping over the steps and \eqref{eq: modified semigroup} give, with $\mathbb E_k$ of \eqref{eq: filtration} and $\tilde Y_k$ of \eqref{eq: modified step},
\begin{equation}
\begin{aligned}
    \mathcal D_{n,h}^{(1)} & = \sum_{k=0}^{n-1} \mathbb E\Bigl[ (e^{(n-k-1)h\tilde{\mathcal L}_h} \tilde f_h)(Y_{k+1}) - (e^{(n-k)h\tilde{\mathcal L}_h} \tilde f_h)(Y_k) \Bigr] \\
    & = \sum_{k=0}^{n-1} \mathbb E\Bigl[ \mathbb E_k\bigl[ (e^{(n-k-1)h\tilde{\mathcal L}_h} \tilde f_h)(Y_{k+1}) - (e^{(n-k-1)h\tilde{\mathcal L}_h} \tilde f_h)(\tilde Y_k(h)) \bigr] \Bigr] .
\end{aligned}
    \label{eq: uniform telescoping}
\end{equation}
Taking expectations in \eqref{eq: lyapunov} for the moment of order $6$ and iterating over $k$ gives
\begin{equation}
    \mathbb E\bigl( 1 + |Y_k| \bigr)^6 \Le C \bigl( 1 + e^{-\frac{3m}{16} kh} |Y_0|^6 \bigr) , \qquad k \Ge 0 .
    \label{eq: sixth moment}
\end{equation}
With $\lambda_1$ of Lemma~\ref{lem: langevin ergodicity}, we take in \eqref{eq: uniform weak}
\begin{equation}
    \lambda = \frac12 \min\Bigl\{ \lambda_0, \lambda_1, \frac{3m}{16} \Bigr\} .
    \label{eq: uniform rate}
\end{equation} Since $\lambda_0 h_0 \Le 1$ by Lemma~\ref{lem: regular} and $\min\{ \lambda_0, \frac{3m}{16} \} \Ge 2\lambda$ by \eqref{eq: uniform rate},
\begin{equation}
    \sum_{k=0}^{n-1} e^{-\lambda_0 (n-k-1) h} \Le \frac{2}{\lambda_0 h} , \qquad
    \sum_{k=0}^{n-1} e^{-\lambda_0 (n-k-1) h - \frac{3m}{16} kh} \Le n\, e^{-2\lambda (n-1) h} \Le C n\, e^{-2\lambda nh} .
    \label{eq: uniform sums}
\end{equation}
Lemma~\ref{lem: local} with $G = e^{(n-k-1)h\tilde{\mathcal L}_h} \tilde f_h$, \eqref{eq: modified decay} and \eqref{eq: sixth moment} bound the terms of \eqref{eq: uniform telescoping}, and \eqref{eq: uniform sums} bounds their sum:
\begin{equation}
    \bigl| \mathcal D_{n,h}^{(1)} \bigr| \Le C L h^3 \sum_{k=0}^{n-1} e^{-\lambda_0 (n-k-1) h} \Bigl( 1 + e^{-\frac{3m}{16} kh} |Y_0|^6 \Bigr) \Le C L h^2 + C L h^2\, nh\, e^{-2\lambda nh}\, |Y_0|^6 .
    \label{eq: uniform first}
\end{equation}

For $\mathcal D_{n,h}^{(2)}$, let $F_s$ be the difference of the generators $\tilde{\mathcal L}_h$ and $\mathcal L$ applied to $e^{s\tilde{\mathcal L}_h} \tilde f_h$,
\begin{equation}
    F_s := \bigl( \nabla U - \nabla \tilde U_h \bigr) \cdot \nabla e^{s\tilde{\mathcal L}_h} \tilde f_h = \bigl( \tilde{\mathcal L}_h - \mathcal L \bigr) e^{s\tilde{\mathcal L}_h} \tilde f_h , \qquad s \Ge 0 .
    \label{eq: drift difference}
\end{equation}
The bounds $\max_{i = 1, 2} \norm{\nabla^i \tilde U_h(x) - \nabla^i U(x)} \Le C h (1 + |x|)$ of \citep[Lemma~3]{ye2026sglm}, \eqref{eq: modified decay} and the bound $\pi(|x|) \Le C$ of \citep[Lemma~11]{ye2026sglm} give
\begin{equation}
    |F_s(x)| + |\nabla F_s(x)| \Le C L h\, e^{-\lambda_0 s} (1 + |x|) , \qquad |\pi(F_s)| \Le C L h\, e^{-\lambda_0 s} , \qquad s \Ge 0 , \quad x \in \mathbb R^d .
    \label{eq: drift difference bound}
\end{equation}
For $t \Ge 0$ and $s \in [0,t]$, the semigroup of the modified dynamics satisfies
\begin{equation*}
    \partial_s e^{(t-s)\tilde{\mathcal L}_h} \tilde f_h = -\tilde{\mathcal L}_h e^{(t-s)\tilde{\mathcal L}_h} \tilde f_h ,
\end{equation*}
so that It\^o's formula and \eqref{eq: drift difference} give
\begin{equation*}
    \D\, \bigl( e^{(t-s)\tilde{\mathcal L}_h} \tilde f_h \bigr)\bigl( Y_0(s) \bigr) = -F_{t-s}\bigl( Y_0(s) \bigr)\, \D s + \sqrt2\, \nabla \bigl( e^{(t-s)\tilde{\mathcal L}_h} \tilde f_h \bigr)\bigl( Y_0(s) \bigr) \cdot \D B_s .
\end{equation*}
The stochastic integral has mean $0$, since $\nabla e^{(t-s)\tilde{\mathcal L}_h} \tilde f_h$ is bounded by \eqref{eq: modified decay}. We integrate over $s \in [0,t]$, take expectations with \eqref{eq: langevin semigroup}, substitute $s \mapsto t - s$ and add $\bigl( e^{t\mathcal L} (\tilde f_h - f) \bigr)(Y_0)$ to both sides:
\begin{equation}
    (e^{t\tilde{\mathcal L}_h} \tilde f_h)(Y_0) - (e^{t\mathcal L} f)(Y_0) = \bigl( e^{t\mathcal L} (\tilde f_h - f) \bigr)(Y_0) + \int_0^t (e^{(t-s)\mathcal L} F_s)(Y_0)\, \D s .
    \label{eq: modified duhamel}
\end{equation}
Taylor's formula for $\nabla f$ to the order $1$ in \eqref{eq: modified test function}, the bound $\norm{\nabla^3 f}_\infty \Le L$ of \eqref{eq: f bounds} and $\mathbb E\chi = 0$ give $\norm{\nabla (\tilde f_h - f)}_\infty \Le \frac{dLh}4$. Lemma~\ref{lem: langevin ergodicity}, applied in \eqref{eq: modified duhamel} to $\tilde f_h - f$ with $K = \frac{dLh}4$ and to $F_s$ with $K = C L h\, e^{-\lambda_0 s}$ by \eqref{eq: drift difference bound}, gives, with $\lambda$ of \eqref{eq: uniform rate},
\begin{equation}
    \biggl| (e^{t\tilde{\mathcal L}_h} \tilde f_h)(Y_0) - (e^{t\mathcal L} f)(Y_0) - \pi\bigl( \tilde f_h - f \bigr) - \int_0^t \pi(F_s)\, \D s \biggr| \Le C L h\, (1 + t)\, e^{-2\lambda t} \bigl( 1 + |Y_0|^2 \bigr) .
    \label{eq: modified comparison}
\end{equation}
As $t \to \infty$, \eqref{eq: modified convergence} turns \eqref{eq: modified comparison} into
\begin{equation}
    \pi\bigl( \tilde f_h - f \bigr) + \int_0^\infty \pi(F_s)\, \D s = \tilde\pi_h(\tilde f_h) - \pi(f) .
    \label{eq: modified bias identity}
\end{equation}
At $t = nh$, \eqref{eq: modified bias identity} turns \eqref{eq: modified comparison} into
\begin{equation*}
    \biggl| \mathcal D_{n,h}^{(2)} - \bigl( \tilde\pi_h(\tilde f_h) - \pi(f) \bigr) + \int_{nh}^\infty \pi(F_s)\, \D s \biggr| \Le C L h\, (1 + nh)\, e^{-2\lambda nh} \bigl( 1 + |Y_0|^2 \bigr) .
\end{equation*}
The bound on the modified bias in \eqref{eq: modified class bounds} and the bound on $\pi(F_s)$ in \eqref{eq: drift difference bound} then give
\begin{equation}
    \bigl| \mathcal D_{n,h}^{(2)} \bigr| \Le C L h^2 + C L h\, (1 + nh)\, e^{-2\lambda nh} \bigl( 1 + |Y_0|^2 \bigr) .
    \label{eq: uniform second}
\end{equation}
Inserting \eqref{eq: uniform first} and \eqref{eq: uniform second} into \eqref{eq: uniform split}, with $(1 + nh)\, e^{-2\lambda nh} \Le C e^{-\lambda nh}$, gives \eqref{eq: uniform weak}.
\end{proof}

\subsection{Necessity of the term of first order}
\label{app: first order}

The following example shows that the term of first order in $h$ in \eqref{eq: uniform weak} is necessary. Let $d = 1$, $U(x) = x^2/2$, $g = \nabla U$ and $f(x) = x$, which satisfy the assumptions of Theorem~\ref{thm: uniform weak} with $m = M = L = 1$ and $R = 0$. Then \eqref{eq: nc sglm} is LM, that is, \eqref{eq: sglm} with the full gradient, for every noise corrector satisfying the polynomial bound, as noted after \eqref{eq: bias limit}. The samples of LM satisfy $\mathbb E[Z_n] = \mathbb E[Y_n] = (1 - h)^n Y_0$, while $\mathbb E[Y_0(nh)] = e^{-nh} Y_0$. Since, uniformly in $n$,
\begin{equation*}
    (1 - h)^n - e^{-nh} = -\frac h2\, nh\, e^{-nh} + \mathcal O(h^2) ,
\end{equation*}
the weak error at the time $nh = 1$, that is, for $h = 1/n$, is
\begin{equation*}
    \mathbb E[Z_n] - \mathbb E[Y_0(nh)] = -\frac{h}{2e}\, Y_0 + \mathcal O\bigl( h^2 |Y_0| \bigr) .
\end{equation*}
Hence, for $Y_0 \neq 0$, the weak error at the time $nh = 1$ is of order $h$. Since \eqref{eq: uniform first} bounds $|\mathcal D_{n,h}^{(1)}|$ by $C h^2 (1 + |Y_0|)^6$ at $nh = 1$, this term of order $h$ comes from $\mathcal D_{n,h}^{(2)}$.

\section{Proof of Theorem~\ref{thm: bias}: numerical bias estimate}
\label{app: bias}

The proof of Theorem~\ref{thm: bias} compares NC-SGLM with the full gradient LM,
\begin{equation}
    Z_k = Y_k + \sqrt{\frac h2}\, \chi_k , \quad
    Y_{k+1} = Y_k - h\, \nabla U(Z_k) + \sqrt{2h}\, \chi_k .
    \label{eq: lm}
    \tag{LM}
\end{equation}
Since the full gradient satisfies Assumption~\ref{ass: g} and NC-SGLM with $g = \nabla U$ is \eqref{eq: lm}, Lemmas~\ref{lem: invariant} and \ref{lem: local} apply to \eqref{eq: lm}. The bias of NC-SGLM splits into the bias $\pi_h^{\mathrm{LM}}(f) - \pi(f)$ from LM and the difference $\pi_h(f) - \pi_h^{\mathrm{LM}}(f)$ from stochastic gradients. Appendices~\ref{app: lm density} and \ref{app: lm ergodicity} give the transition density, the exponential ergodicity and the semigroup estimates of LM, Appendix~\ref{app: one step comparison} compares a step of NC-SGLM with a step of LM, Appendix~\ref{app: second target} constructs the midpoint distribution $\nu_h$, and Appendix~\ref{app: bias proof} combines these results into Theorem~\ref{thm: bias}.
Throughout this appendix, the noise corrector $\mathcal S_h$ satisfies the polynomial bound \eqref{eq: corrector conditions}, and $h_0$ also satisfies $h_0 M \Le \frac14$, $h_0 M^2 \Le \frac m8$ and the conditions stated in the proofs below.

The midpoint distribution $\nu_h$ plays the role of the modified target $\tilde\pi_h$ in \citep[Section~4.2]{ye2026sglm}, but it is built on the midpoint potential $V_h$ of \eqref{eq: Vh} rather than on the modified potential, and it must meet two requirements. First, $\nu_h$ must satisfy
\begin{equation*}
    \nu_h(\tilde f_h) - \pi(f) = \mathcal O(L h^3)
\end{equation*}
for the modified test function $\tilde f_h = e^{\frac h4 \Delta} f$ of \eqref{eq: modified test function}. Then, for the invariant distribution $\widebar\mu_h$ of the chain $(Y_k)_{k \Ge 0}$ of \eqref{eq: lm}, \eqref{eq: numerical invariant} and this requirement reduce the bias of LM to $\widebar\mu_h(\tilde f_h) - \nu_h(\tilde f_h)$:
\begin{equation*}
    \pi_h^{\mathrm{LM}}(f) - \pi(f) = \widebar\mu_h(\tilde f_h) - \pi(f) = \widebar\mu_h(\tilde f_h) - \nu_h(\tilde f_h) + \mathcal O(L h^3) .
\end{equation*} Formally, this requirement amounts to the expansion
\begin{equation}
    \nu_h = \pi - \frac h4\, \Delta \pi + \frac{h^2}{32}\, \Delta^2 \pi + \mathcal O(h^3) .
    \label{eq: nu expansion}
\end{equation}
Second, the change of $\nu_h$ under one step of LM must have an explicit term of order $h^3$, which, divided by the step size $h$, gives the coefficient $\frac1{24}\, \pi(\nabla^3 \phi_0 : \nabla^3 U)$ of $h^2$ in \eqref{eq: bias}. The construction of $\nu_h$ in Appendix~\ref{app: second target} is therefore the core of the proof.

\subsection{Markov transition density of LM}
\label{app: lm density}

This subsection defines the one-step operators of NC-SGLM and LM, derives the transition density of LM by a change of variables in the Gaussian vector of one step, and bounds the midpoint potential in this density.

For the initial state $Y_0 = y \in \mathbb R^d$, with $Z_0 = Y_0 + \sqrt{h/2}\, \chi_0$ of \eqref{eq: lm} and the LM step $\widebar D_0$ of \eqref{eq: lm step}, and for a measurable function $G$ on $\mathbb R^d$ of polynomial growth, the one-step operators are
\begin{equation}
    (\mathcal P_h G)(y) := \mathbb E\bigl[ G(Y_1) \bigr] , \qquad
    (\widebar{\mathcal P}_h G)(y) := \mathbb E\bigl[ G(Y_0 + \widebar D_0) \bigr] , \qquad Y_0 = y ,
    \label{eq: one step operators}
\end{equation}
where $Y_1$ is the state after one step of \eqref{eq: nc sglm} from $Y_0$. For a probability measure $\mu$ on $\mathbb R^d$, $\widebar{\mathcal P}_h^* \mu$ denotes the law of $Y_0 + \widebar D_0$ for $Y_0 \sim \mu$ independent of $\chi_0$. For $n \Ge 0$, $\widebar{\mathcal P}_{nh}^*$ denotes the transition of LM on probability measures over the time $nh$: $\widebar{\mathcal P}_{nh}^* \mu$ is the law after $n$ steps of LM from $Y_0 \sim \mu$. The transition density $\widebar{\mathcal P}_h^*(y, \cdot)$ of LM is the density of the state $y + \widebar D_0$ after the LM step from the initial state $Y_0 = y$, and, for a probability density $\nu$ on $\mathbb R^d$,
\begin{equation}
    (\widebar{\mathcal P}_h^* \nu)(x) = \int_{\mathbb R^d} \nu(y)\, \widebar{\mathcal P}_h^*(y, x)\, \D y , \qquad x \in \mathbb R^d .
    \label{eq: density step}
\end{equation}
By Lemma~\ref{lem: invariant} with $g = \nabla U$, $\widebar\mu_h$ is the unique invariant distribution of $\widebar{\mathcal P}_h^*$ and satisfies $\widebar\mu_h(|y|^{12}) \Le C$. By \eqref{eq: numerical invariant}, the numerical invariant distribution $\widebar\pi_h := \pi_h^{\mathrm{LM}}$ of LM in \eqref{eq: lm bias} is $\widebar\pi_h = \widebar\mu_h * \mathcal N(0, \frac h2\, I_d)$.

In this appendix, $D_0$, $\mu_h$, $\pi_h$ and $\mathcal P_h$ without a bar are defined for \eqref{eq: nc sglm}, and $\widebar D_0$, $\widebar\mu_h$, $\widebar\pi_h$ and $\widebar{\mathcal P}_h$ with a bar are defined for \eqref{eq: lm}. In particular, we use $\widebar\pi_h$ instead of $\pi_h^{\mathrm{LM}}$ in the proofs for consistency of notation. Since $|\nabla U(Z_0)| \Le M (1 + |Y_0| + |\chi_0|)$ for $h \Le 1$, the LM step satisfies
\begin{equation}
    |\widebar D_0| \Le \sqrt{2h}\, |\chi_0| + h M \bigl( 1 + |Y_0| + |\chi_0| \bigr) .
    \label{eq: lm step bound}
\end{equation}

In terms of $Z_0$, the state after the LM step is
\begin{equation}
    Y_0 + \widebar D_0 = 2 \Bigl( Z_0 - \frac h2\, \nabla U(Z_0) \Bigr) - Y_0 .
    \label{eq: lm step map}
\end{equation}
Since $\frac h2 M \Le \frac18$, the map $w \mapsto x + \frac h2\, \nabla U(w)$ is a contraction of $\mathbb R^d$ for every $x \in \mathbb R^d$, with a unique fixed point. Next we define the midpoint map and the midpoint potential.

\medskip
\noindent\colorbox{gray!10}{\begin{minipage}{\dimexpr\linewidth-2\fboxsep\relax}
The \emph{midpoint map} $w_h$ and the \emph{midpoint potential} $V_h$ are
\begin{equation}
    w_h(x) - \frac h2\, \nabla U\bigl( w_h(x) \bigr) = x , \qquad V_h(x) := U\bigl( w_h(x) \bigr) - \frac h4\, \bigl| \nabla U\bigl( w_h(x) \bigr) \bigr|^2 , \qquad x \in \mathbb R^d .
    \label{eq: Vh}
\end{equation}
\end{minipage}}
\medskip

Hence $w_h$ is the inverse of the map $w \mapsto w - \frac h2\, \nabla U(w)$, a diffeomorphism of $\mathbb R^d$ whose Jacobian satisfies
\begin{equation}
    \frac98\, I_d \succeq I_d - \frac h2\, \nabla^2 U(w) \succeq \frac78\, I_d , \qquad w \in \mathbb R^d .
    \label{eq: preimage jacobian}
\end{equation}
Differentiating \eqref{eq: Vh} gives
\begin{equation}
\begin{gathered}
    \nabla w_h(x) = \Bigl( I_d - \frac h2\, \nabla^2 U\bigl( w_h(x) \bigr) \Bigr)^{-1} , \qquad
    \nabla V_h(x) = \nabla U\bigl( w_h(x) \bigr) , \\
    \nabla^2 V_h(x) = \nabla^2 U\bigl( w_h(x) \bigr) \Bigl( I_d - \frac h2\, \nabla^2 U\bigl( w_h(x) \bigr) \Bigr)^{-1} , \qquad
    I_d + \frac h2\, \nabla^2 V_h(x) = \Bigl( I_d - \frac h2\, \nabla^2 U\bigl( w_h(x) \bigr) \Bigr)^{-1} .
\end{gathered}
    \label{eq: Vh hessian}
\end{equation}
By \eqref{eq: Vh hessian} and \eqref{eq: preimage jacobian} at $w = w_h(x)$,
\begin{equation}
    \frac87\, I_d \succeq \nabla w_h(x) = I_d + \frac h2\, \nabla^2 V_h(x) \succeq \frac89\, I_d , \qquad x \in \mathbb R^d .
    \label{eq: Vh spectrum}
\end{equation}

The midpoint map $w_h$ and the midpoint potential $V_h$ allow an explicit expression for the transition density $\widebar{\mathcal P}_h^*(y, y')$ of LM. By \eqref{eq: Vh}, the map $w \mapsto 2 (w - \frac h2\, \nabla U(w)) - y$ in \eqref{eq: lm step map} with the initial state $Y_0 = y$ sends $w$ to $y'$ if and only if $w = w_h(\frac{y + y'}2)$, and its Jacobian determinant is $2^d \det(I_d - \frac h2\, \nabla^2 U(w))$. By \eqref{eq: Vh} and $\nabla V_h = \nabla U \circ w_h$ of \eqref{eq: Vh hessian},
\begin{equation}
    w_h\Bigl( \frac{y + y'}2 \Bigr) - y = \frac12\, (y' - y) + \frac h2\, \nabla V_h\Bigl( \frac{y + y'}2 \Bigr) , \qquad y, y' \in \mathbb R^d .
    \label{eq: preimage midpoint}
\end{equation}
For the initial state $Y_0 = y$ and the state $y' = y + \widebar D_0$ after the LM step, the map in \eqref{eq: lm step map} sends $Z_0 = y + \sqrt{h/2}\, \chi_0$ to $y'$, so that $w_h(\frac{y + y'}2) = Z_0$ and \eqref{eq: preimage midpoint} gives
\begin{equation}
    y' = y - h\, \nabla V_h\Bigl( \frac{y + y'}2 \Bigr) + \sqrt{2h}\, \chi_0 ,
    \label{eq: lm midpoint step}
\end{equation}
that is, the LM step is a midpoint step with the midpoint potential $V_h$. The change of variables from $w$ to $y'$ in the law $\mathcal N(y, \frac h2\, I_d)$ of $Z_0$, together with \eqref{eq: Vh hessian} and \eqref{eq: preimage midpoint}, gives the transition density of LM:
\begin{equation}
    \widebar{\mathcal P}_h^*(y, y') = \Lambda_h\Bigl( \frac{y + y'}{2} \Bigr)\, (4\pi h)^{-\frac d2} \exp\Bigl( -\frac{|y' - y|^2}{4h} - \frac12\, (y' - y) \cdot \nabla V_h\Bigl( \frac{y + y'}{2} \Bigr) \Bigr) , \quad y, y' \in \mathbb R^d ,
    \label{eq: lm density}
\end{equation}
where $\Lambda_h(x)$ is defined as
\begin{equation}
    \Lambda_h(x) := \det\Bigl( I_d + \frac h2\, \nabla^2 V_h(x) \Bigr) \exp\Bigl( -\frac h4\, |\nabla V_h(x)|^2 \Bigr) , \qquad x \in \mathbb R^d .
    \label{eq: lm density factor}
\end{equation}

Lemma~\ref{lem: lm density} below gives the estimates of $V_h$ used in the rest of this appendix.

\begin{lemma}
\label{lem: lm density}
Under Assumption~\ref{ass: U}, for every $h \in (0,h_0]$, the midpoint potential $V_h$ of \eqref{eq: Vh} satisfies, for $x \in \mathbb R^d$,
\begin{equation}
\begin{gathered}
    \max_{2 \Le i \Le 8}\, \norm{\nabla^i V_h(x)} \Le C , \qquad
    |\nabla V_h(x)| \Le C (1 + |x|) , \qquad
    V_h(x) - U(0) \Ge \frac{m}{64}\, |x|^2 - C , \\
    \max_{1 \Le i \Le 7}\, \norm{\nabla^i V_h(x) - \nabla^i U(x)} \Le C h (1 + |x|) ,
\end{gathered}
    \label{eq: Vh bounds}
\end{equation}
the error of the midpoint rule for the line integral $V_h(y') - V_h(y)$ of $\nabla V_h$ satisfies, for $y, y' \in \mathbb R^d$,
\begin{equation}
    \Bigl| V_h(y') - V_h(y) - (y' - y) \cdot \nabla V_h\Bigl( \frac{y + y'}2 \Bigr) \Bigr| \Le C |y' - y|^3 ,
    \label{eq: midpoint}
\end{equation}
and $V_h$ satisfies, with all functions evaluated at $x \in \mathbb R^d$,
\begin{equation}
\begin{aligned}
    & \Bigl| V_h - U - \frac h4\, |\nabla U|^2 - \frac{h^2}{8}\, \nabla^2 U[\nabla U, \nabla U] \Bigr| + h\, \Bigl| \Delta V_h - \Delta U - \frac h4\, \Delta |\nabla U|^2 \Bigr| \\
    & \quad + h^2\, \Bigl| \nabla^2 V_h : \nabla^2 V_h + \frac12\, \Delta^2 V_h - \nabla^2 U : \nabla^2 U - \frac12\, \Delta^2 U \Bigr| \Le C h^3 (1 + |x|)^4 .
\end{aligned}
    \label{eq: Vh expansion}
\end{equation}
\end{lemma}

\begin{proof}[Proof of Lemma~\ref{lem: lm density}]
To prove \eqref{eq: Vh bounds}, we use $\nabla V_h = \nabla U \circ w_h$, $\norm{\nabla w_h(x)} \Le \frac87$ and $\norm{\nabla w_h(x) - I_d} \Le C h$, from \eqref{eq: Vh hessian} and \eqref{eq: Vh spectrum}. The formula for $\nabla w_h$, differentiated up to the order $6$ with the derivatives of $U$ of orders $3$ to $8$, bounds $\nabla^i w_h$ for $2 \Le i \Le 7$. The definition \eqref{eq: Vh} of $w_h$, with $|\nabla U(w)| \Le M (1 + |w|)$ and $h M \Le \frac14$, bounds $|w_h(x)|$, $|w_h(x) - x|$ and $|x|$:
\begin{equation}
\begin{gathered}
    \max_{2 \Le i \Le 7}\, \norm{\nabla^i w_h(x)} \Le C h , \qquad
    |w_h(x)| \Le 2|x| + 1 , \\
    |w_h(x) - x| \Le C h (1 + |x|) , \qquad
    |x| \Le \frac98\, |w_h(x)| + \frac18 .
\end{gathered}
    \label{eq: preimage bounds}
\end{equation}
Hence $\norm{\nabla^i V_h(x)} \Le C$ for $2 \Le i \Le 8$. By \eqref{eq: preimage bounds}, $|\nabla V_h(x)| \Le C (1 + |x|)$ and
\begin{equation}
    \norm{\nabla^i U(w_h(x)) - \nabla^i U(x)} \Le C h (1 + |x|) , \qquad 1 \Le i \Le 7 , \quad x \in \mathbb R^d ,
    \label{eq: preimage shift}
\end{equation}
which, with $\norm{\nabla w_h(x) - I_d} \Le C h$ and the bound on $\nabla^i w_h$, give the bound on $\nabla^i V_h - \nabla^i U$ in \eqref{eq: Vh bounds}. By \citep[Lemma~11]{ye2026sglm} and $h M^2 \Le \frac m8$,
\begin{equation*}
    U(w) - U(0) \Ge \frac m8\, |w|^2 - C , \qquad
    \frac h4\, |\nabla U(w)|^2 \Le \frac h2\, M^2 (1 + |w|^2) \Le \frac{m}{16}\, |w|^2 + C , \qquad w \in \mathbb R^d ,
\end{equation*}
which, at $w = w_h(x)$ and with the bound on $|x|$, give the lower bound on $V_h$ in \eqref{eq: Vh bounds}.

To prove \eqref{eq: midpoint}, we apply Taylor's formula for $V_h$ about $\frac{y + y'}2$ to the order $2$ at the points $\frac{y + y'}2 \pm \frac12 (y' - y)$, which gives \eqref{eq: midpoint} with the constant $\frac1{24} \sup_{x \in \mathbb R^d} \norm{\nabla^3 V_h(x)}$.

To prove \eqref{eq: Vh expansion}, we apply Taylor's formula for $U$ about $w_h(x)$ to the order $2$ at $x = w_h(x) - \frac h2\, \nabla V_h(x)$, with $|\nabla V_h(x)| \Le C (1 + |x|)$ by \eqref{eq: Vh bounds}, and insert the result into \eqref{eq: Vh}:
\begin{equation}
\begin{gathered}
    U(x) = U\bigl( w_h(x) \bigr) - \frac h2\, |\nabla V_h(x)|^2 + \frac{h^2}8\, \nabla^2 U\bigl( w_h(x) \bigr)\bigl[ \nabla V_h(x), \nabla V_h(x) \bigr] + \mathcal O\bigl( h^3 (1 + |x|)^3 \bigr) , \\
    V_h(x) = U(x) + \frac h4\, |\nabla V_h(x)|^2 - \frac{h^2}8\, \nabla^2 U\bigl( w_h(x) \bigr)\bigl[ \nabla V_h(x), \nabla V_h(x) \bigr] + \mathcal O\bigl( h^3 (1 + |x|)^3 \bigr) .
\end{gathered}
    \label{eq: Vh taylor}
\end{equation}
Taylor's formula for $\nabla U$ about $x$ to the order $1$ at $w_h(x) = x + \frac h2\, \nabla V_h(x)$, with \eqref{eq: Vh hessian} and the bound on $\nabla V_h - \nabla U$ in \eqref{eq: Vh bounds}, gives
\begin{equation*}
    \nabla V_h(x) = \nabla U(x) + \frac h2\, \nabla^2 U(x)\, \nabla U(x) + \mathcal O\bigl( h^2 (1 + |x|)^2 \bigr) ,
\end{equation*}
and inserting this expansion and \eqref{eq: preimage shift} with $i = 2$ into the expansion of $V_h(x)$ in \eqref{eq: Vh taylor} gives
\begin{equation}
    V_h(x) = U(x) + \frac h4\, |\nabla U(x)|^2 + \frac{h^2}{8}\, \nabla^2 U(x)\bigl[ \nabla U(x), \nabla U(x) \bigr] + \mathcal O\bigl( h^3 (1 + |x|)^4 \bigr) .
    \label{eq: Vh potential expansion}
\end{equation}
By \eqref{eq: Vh hessian} and Taylor's formula for $\Delta U$ about $x$ to the order $1$ at $w_h(x) = x + \frac h2\, \nabla V_h(x)$, with \eqref{eq: Vh bounds},
\begin{equation*}
\begin{gathered}
    \Delta V_h(x) = \Delta U\bigl( w_h(x) \bigr) + \frac h2\, \nabla^2 U\bigl( w_h(x) \bigr) : \nabla^2 U\bigl( w_h(x) \bigr) + \mathcal O(h^2) , \\
    \Delta U\bigl( w_h(x) \bigr) = \Delta U(x) + \frac h2\, \nabla \Delta U(x) \cdot \nabla U(x) + \mathcal O\bigl( h^2 (1 + |x|)^2 \bigr) ,
\end{gathered}
\end{equation*}
and, by \eqref{eq: preimage shift} with $i = 2$ and since $\Delta |\nabla U|^2 = 2\, \nabla^2 U : \nabla^2 U + 2\, \nabla U \cdot \nabla \Delta U$,
\begin{equation}
    \Delta V_h(x) = \Delta U(x) + \frac h4\, \Delta |\nabla U|^2(x) + \mathcal O\bigl( h^2 (1 + |x|)^2 \bigr) .
    \label{eq: Vh laplacian expansion}
\end{equation}
Finally, the bound on $\nabla^2 V_h$ and the bound on $\nabla^i V_h - \nabla^i U$ for $i = 2$ and $i = 4$ in \eqref{eq: Vh bounds} give
\begin{equation*}
    \Bigl| \nabla^2 V_h : \nabla^2 V_h + \frac12\, \Delta^2 V_h - \nabla^2 U : \nabla^2 U - \frac12\, \Delta^2 U \Bigr| \Le C h (1 + |x|) ,
\end{equation*}
which, with \eqref{eq: Vh potential expansion} and \eqref{eq: Vh laplacian expansion}, gives \eqref{eq: Vh expansion}.
\end{proof}

\subsection{Ergodicity and semigroup estimates of LM}
\label{app: lm ergodicity}

Lemma~\ref{lem: lm ergodicity} gives the exponential ergodicity of $\widebar{\mathcal P}_h$ at a rate per unit time independent of $h$ and, as a consequence, a solution $\Phi_h$ of the discrete Poisson equation
\begin{equation}
    \Phi_h - \widebar{\mathcal P}_h \Phi_h = F - \widebar\mu_h(F)
    \label{eq: lm discrete poisson}
\end{equation}
with a bound of order $h^{-1}$. The equation \eqref{eq: lm discrete poisson} differs from the discrete Poisson equations of \citep[Sections~3.3 and~4.4]{ye2026sglm} in its semigroup: it uses $\widebar{\mathcal P}_h$ of the discrete Markov chain in \eqref{eq: lm}. We write $F$ and $\Phi_h$, with capital letters, for the function on the right side and the solution of \eqref{eq: lm discrete poisson}, to distinguish them from the test function $f$ and the solutions $\phi_0$ of \eqref{eq: poisson} and $\tilde\phi_h$ of \eqref{eq: modified poisson}. For a measurable function $F$ on $\mathbb R^d$, let
\begin{equation}
    \norm{F}_{\mathrm w} := \sup_{y \in \mathbb R^d} \frac{|F(y)|}{1 + |y|^6} .
    \label{eq: weighted norm}
\end{equation}

\begin{lemma}
\label{lem: lm ergodicity}
Under Assumption~\ref{ass: U}, there is $\gamma > 0$, depending only on $m$, $M$, $R$ and $d$, such that for every $h \in (0,h_0]$, the one-step operator $\widebar{\mathcal P}_h$ of LM in \eqref{eq: one step operators}, its invariant distribution $\widebar\mu_h$ and every measurable $F$ with $\norm{F}_{\mathrm w} < \infty$ in the norm \eqref{eq: weighted norm} satisfy, for every $n \Ge 0$ and every $y \in \mathbb R^d$,
\begin{equation}
    \bigl| (\widebar{\mathcal P}_h^n F)(y) - \widebar\mu_h(F) \bigr| \Le C e^{-\gamma n h}\, \norm{F}_{\mathrm w} \bigl( 1 + |y|^6 \bigr) .
    \label{eq: lm ergodicity}
\end{equation}
Consequently, $\Phi_h := \sum_{n \Ge 0} (\widebar{\mathcal P}_h^n F - \widebar\mu_h(F))$ solves \eqref{eq: lm discrete poisson} and satisfies
\begin{equation}
    |\Phi_h(y)| \Le \frac Ch\, \norm{F}_{\mathrm w} \bigl( 1 + |y|^6 \bigr) , \qquad y \in \mathbb R^d .
    \label{eq: lm poisson}
\end{equation}
\end{lemma}

\begin{proof}[Proof of Lemma~\ref{lem: lm ergodicity}]
The proof applies Harris's ergodic theorem to the transition $\widebar{\mathcal P}_{Jh}^*$ with $J := \lceil 1/h \rceil$, so that $1 \Le Jh \Le 2$, and sums the resulting bound \eqref{eq: lm ergodicity} over $n$ for \eqref{eq: lm poisson}. By \eqref{eq: lyapunov} for the moment of order $6$, with $g = \nabla U$, iterating $J$ steps gives the drift condition \citep[Assumption~1]{hairer2008yet}
\begin{equation}
    \bigl( \widebar{\mathcal P}_h |\cdot|^6 \bigr)(y) \Le \Bigl( 1 - \frac{3m}{16}\, h \Bigr) |y|^6 + C h \quad \Longrightarrow \quad \bigl( \widebar{\mathcal P}_h^J |\cdot|^6 \bigr)(y) \Le e^{-\frac{3m}{16}}\, |y|^6 + C_0 ,
    \label{eq: lm skeleton drift}
\end{equation}
with $C_0 > 0$ depending only on $m$, $M$, $R$ and $d$, and, iterating the first inequality $i \Le J$ times, the bound
\begin{equation}
    \bigl( \widebar{\mathcal P}_h^i ( 1 + |\cdot|^6 ) \bigr)(y) \Le (1 + C_0) \bigl( 1 + |y|^6 \bigr) , \qquad 0 \Le i \Le J .
    \label{eq: lm moment bound}
\end{equation}

We verify the minorization \citep[Assumption~2]{hairer2008yet} for $\widebar{\mathcal P}_{Jh}^*$ on the level set $\{ |y| \Le R_0 \}$, where
\begin{equation}
    R_0^6 := \frac{4 C_0}{1 - e^{-3m/16}} .
    \label{eq: lm level}
\end{equation}
The minorization requires a lower bound on the transition density $\widebar{\mathcal P}_{Jh}^*(y_0, y_J)$ of $J$ steps of LM, the density at $y_J$ of the law after $J$ steps from the initial state $Y_0 = y_0$, uniformly for $|y_0|, |y_J| \Le R_0$. By the Markov property, this transition density is the integral of the product of the transition densities \eqref{eq: lm density} of the $J$ steps over the states $y_1, \dots, y_{J-1}$:
\begin{equation}
    \widebar{\mathcal P}_{Jh}^*(y_0, y_J) = \int_{(\mathbb R^d)^{J-1}} \prod_{k=0}^{J-1} \widebar{\mathcal P}_h^*(y_k, y_{k+1})\, \D y_1 \cdots \D y_{J-1} .
    \label{eq: lm skeleton density}
\end{equation}
Note that $I_d + \frac h2\, \nabla^2 V_h(x) \succeq (1 + \frac h2 M)^{-1} I_d \succeq e^{-hM/2}\, I_d$ by \eqref{eq: Vh hessian}. Then \eqref{eq: lm density factor}--\eqref{eq: midpoint} give
\begin{equation}
    \Lambda_h(x) \Ge e^{-C h (1 + |x|^2)} , \quad
    \biggl| \sum_{k=0}^{J-1} (y_{k+1} - y_k) \cdot \nabla V_h\Bigl( \frac{y_k + y_{k+1}}2 \Bigr) - V_h(y_J) + V_h(y_0) \biggr| \Le C \sum_{k=0}^{J-1} |y_{k+1} - y_k|^3 .
    \label{eq: lm product factors}
\end{equation}
With the Brownian motion $(B_t)_{t \Ge 0}$ of \eqref{eq: overdamped langevin}, fix $R_1 > 0$, depending only on $d$, such that
\begin{equation}
    \mathbb P\Bigl( 2\sqrt2 \sup_{0 \Le t \Le 2} |B_t| \Ge R_1 \Bigr) \Le \frac14 ,
    \label{eq: lm bridge radius}
\end{equation}
and define
\begin{equation*}
    \Omega_1 := \biggl\{ (y_1, \dots, y_{J-1}) \in (\mathbb R^d)^{J-1} : \max_{1 \Le k \Le J-1} |y_k| \Le R_0 + R_1 ,\ \sum_{k=0}^{J-1} |y_{k+1} - y_k|^3 \Le 1 \biggr\} .
\end{equation*}
On $\Omega_1$, \eqref{eq: lm density}, \eqref{eq: lm product factors}, $|V_h(y_J) - V_h(y_0)| \Le C (1 + R_0^2)$ by the bound on $\nabla V_h$ in \eqref{eq: Vh bounds}, and $Jh \Le 2$ give
\begin{equation}
    \prod_{k=0}^{J-1} \widebar{\mathcal P}_h^*(y_k, y_{k+1}) \Ge \alpha_1 \prod_{k=0}^{J-1} (4\pi h)^{-\frac d2} e^{-\frac{|y_{k+1} - y_k|^2}{4h}} ,
    \label{eq: lm product bound}
\end{equation}
with $\alpha_1 > 0$ depending only on $m$, $M$, $R$ and $d$.
As a function of $(y_1, \dots, y_{J-1})$, the product of Gaussian densities on the right side of \eqref{eq: lm product bound} is proportional to the joint density of $(y_0 + \sqrt2\, B_{kh})_{1 \Le k \Le J-1}$ conditioned on $y_0 + \sqrt2\, B_{Jh} = y_J$. Since $(B_t - \frac{t}{Jh}\, B_{Jh})_{0 \Le t \Le Jh}$ is independent of $B_{Jh}$, this conditional law is the law of
\begin{equation*}
    y_0 + \frac kJ\, (y_J - y_0) + \sqrt2\, \Bigl( B_{kh} - \frac kJ\, B_{Jh} \Bigr) , \qquad 1 \Le k \Le J-1 .
\end{equation*}
We write $\mathbb P_{y_0, y_J}$ and $\mathbb E_{y_0, y_J}$ for the probability and the expectation under this conditional law of $(y_1, \dots, y_{J-1})$. Since $|y_0|, |y_J| \Le R_0$ and $\sup_{t \Le Jh} |B_t - \frac{t}{Jh} B_{Jh}| \Le 2 \sup_{t \Le 2} |B_t|$, \eqref{eq: lm bridge radius} gives
\begin{equation}
    \mathbb P_{y_0, y_J}\Bigl( \max_{1 \Le k \Le J-1} |y_k| > R_0 + R_1 \Bigr) \Le \frac14 .
    \label{eq: lm bridge max}
\end{equation}
Under $\mathbb P_{y_0, y_J}$, the increment $y_{k+1} - y_k$, $0 \Le k \Le J-1$, has the law of $\frac1J (y_J - y_0) + \sqrt2\, (B_{(k+1)h} - B_{kh} - \frac1J\, B_{Jh})$, and $\mathbb E[(B_{(k+1)h} - B_{kh} - \frac1J\, B_{Jh})^{\otimes 2}] = (1 - \frac1J)\, h I_d$. Markov's inequality and this identity give
\begin{equation}
\begin{aligned}
    & \mathbb P_{y_0, y_J}\biggl( \sum_{k=0}^{J-1} |y_{k+1} - y_k|^3 > 1 \biggr) \Le \mathbb E_{y_0, y_J} \sum_{k=0}^{J-1} |y_{k+1} - y_k|^3 \\
    & \quad \Le 4 \sum_{k=0}^{J-1} \biggl( \frac{|y_J - y_0|^3}{J^3} + 2^{\frac32}\, \mathbb E \Bigl| B_{(k+1)h} - B_{kh} - \frac1J\, B_{Jh} \Bigr|^3 \biggr) \Le C \bigl( R_0^3 h^2 + h^{\frac12} \bigr) \Le \frac14
\end{aligned}
    \label{eq: lm bridge increments}
\end{equation}
for $h_0$ small enough. By \eqref{eq: lm bridge max} and \eqref{eq: lm bridge increments}, $\mathbb P_{y_0, y_J}(\Omega_1) \Ge \frac12$. The product of Gaussian densities in \eqref{eq: lm product bound} integrates over $\Omega_1$ to $(4\pi Jh)^{-\frac d2} e^{-|y_J - y_0|^2/(4Jh)}\, \mathbb P_{y_0, y_J}(\Omega_1)$, so that \eqref{eq: lm skeleton density} with the integral restricted to $\Omega_1$, $\mathbb P_{y_0, y_J}(\Omega_1) \Ge \frac12$, $1 \Le Jh \Le 2$ and $|y_J - y_0| \Le 2R_0$ give
\begin{equation}
    \widebar{\mathcal P}_{Jh}^*(y_0, y_J) \Ge \frac{\alpha_1}{2}\, (4\pi J h)^{-\frac d2} e^{-\frac{|y_J - y_0|^2}{4Jh}} \Ge \alpha_2 ,
    \label{eq: lm minorization}
\end{equation}
where $\alpha_2$ is defined as
\begin{equation*}
    \alpha_2 := \frac{\alpha_1}{2}\, (8\pi)^{-\frac d2} e^{-R_0^2} > 0 .
\end{equation*}
By \eqref{eq: lm minorization}, the minorization \citep[Assumption~2]{hairer2008yet} holds with the uniform distribution on $\{ |y| \Le R_0 \}$: for $|y_0| \Le R_0$ and $y_J \in \mathbb R^d$,
\begin{equation}
    \widebar{\mathcal P}_{Jh}^*(y_0, y_J) \Ge \frac{\alpha\, \mathbf 1_{\{|y_J| \Le R_0\}}}{\mathrm{Leb}(\{ |y| \Le R_0 \})} ,
    \label{eq: lm minorization uniform}
\end{equation}
where $\alpha$ is defined as
\begin{equation}
    \alpha := \min\Bigl\{ \frac12 ,\ \alpha_2\, \mathrm{Leb}\bigl( \{ |y| \Le R_0 \} \bigr) \Bigr\} .
    \label{eq: lm minorization constant}
\end{equation}

Harris's ergodic theorem in the form of \citep[Theorem~1.3]{hairer2008yet} applies to the transition $\widebar{\mathcal P}_{Jh}^*$ with the Lyapunov function $|x|^6$, the drift condition \eqref{eq: lm skeleton drift} and the minorization \eqref{eq: lm minorization uniform} on the level set $\{ |y| \Le R_0 \}$, with $\alpha$ of \eqref{eq: lm minorization constant}, since $R_0^6 > 2C_0/(1 - e^{-3m/16})$ by \eqref{eq: lm level}. The theorem gives $\bar\beta > 0$ and $\bar\alpha \in (0,1)$, depending only on $m$, $M$, $R$ and $d$ through $e^{-3m/16}$, $C_0$, $R_0$ and $\alpha$, such that
\begin{equation}
    \int_{\mathbb R^d} \bigl( 1 + \bar\beta |x|^6 \bigr)\, \bigl| \widebar{\mathcal P}_{Jh}^* \mu_1 - \widebar{\mathcal P}_{Jh}^* \mu_2 \bigr|(\D x) \Le \bar\alpha \int_{\mathbb R^d} \bigl( 1 + \bar\beta |x|^6 \bigr)\, |\mu_1 - \mu_2|(\D x)
    \label{eq: lm contraction}
\end{equation}
for distributions $\mu_1$ and $\mu_2$ on $\mathbb R^d$. Since $|F(x)| \Le \norm{F}_{\mathrm w} \max\{1, \bar\beta^{-1}\} (1 + \bar\beta |x|^6)$ for $x \in \mathbb R^d$, \eqref{eq: lm contraction} applied $n$ times to the point mass at $y$ and to the invariant distribution $\widebar\mu_h$, with $\widebar\mu_h(|x|^6) \Le C$, gives
\begin{equation}
    \bigl| (\widebar{\mathcal P}_h^{nJ} F)(y) - \widebar\mu_h(F) \bigr| \Le C \bar\alpha^{\,n}\, \norm{F}_{\mathrm w} \bigl( 1 + |y|^6 \bigr) , \qquad n \Ge 0 .
    \label{eq: lm skeleton bound}
\end{equation}

Every integer $n \Ge 0$ can be written as $n = qJ + k$ with $q \Ge 0$ and $0 \Le k < J$, and then $q \Ge \frac{nh}2 - 1$ since $Jh \Le 2$. By \eqref{eq: lm moment bound}, $\norm{\widebar{\mathcal P}_h^k F}_{\mathrm w} \Le (1 + C_0) \norm{F}_{\mathrm w}$, and $\widebar\mu_h(\widebar{\mathcal P}_h^k F) = \widebar\mu_h(F)$ by the invariance of $\widebar\mu_h$. Hence \eqref{eq: lm skeleton bound} with $q$ in place of $n$ and $\widebar{\mathcal P}_h^k F$ in place of $F$ gives \eqref{eq: lm ergodicity} with $\gamma := \frac12 |\log \bar\alpha|$.

To prove \eqref{eq: lm poisson} and that $\Phi_h$ solves \eqref{eq: lm discrete poisson}, let $h_0$ also satisfy $\gamma h_0 \Le 1$, so that $\sum_{n \Ge 0} e^{-\gamma n h} \Le \frac{2}{\gamma h}$. By \eqref{eq: lm ergodicity}, the series defining $\Phi_h$ converges absolutely and satisfies \eqref{eq: lm poisson}, and dominated convergence with \eqref{eq: lm moment bound} for $i = 1$ gives \eqref{eq: lm discrete poisson}:
\begin{equation*}
    \widebar{\mathcal P}_h \Phi_h = \sum_{n \Ge 1} \bigl( \widebar{\mathcal P}_h^n F - \widebar\mu_h(F) \bigr) = \Phi_h - \bigl( F - \widebar\mu_h(F) \bigr) .
\end{equation*}
\end{proof}

Lemma~\ref{lem: lm semigroup} below derives the semigroup estimates of $\widebar{\mathcal P}_h$ on functions $F$ with $\norm{F}_{\mathrm w} < \infty$.

\begin{lemma}
\label{lem: lm semigroup}
Under Assumption~\ref{ass: U}, let $h \in (0,h_0]$, and let $F$ be measurable with $\norm{F}_{\mathrm w} < \infty$ for the norm \eqref{eq: weighted norm}. Then the one-step operator $\widebar{\mathcal P}_h$ of LM in \eqref{eq: one step operators} satisfies $\widebar{\mathcal P}_h F \in C^3(\mathbb R^d)$ and
\begin{equation}
    \bigl\| \nabla^j (\widebar{\mathcal P}_h F)(y) \bigr\| \Le C h^{-\frac j2}\, \norm{F}_{\mathrm w} (1 + |y|)^6 , \qquad j = 1, 2, 3 , \qquad y \in \mathbb R^d .
    \label{eq: lm semigroup}
\end{equation}
\end{lemma}

\begin{proof}[Proof of Lemma~\ref{lem: lm semigroup}]
To prove \eqref{eq: lm semigroup}, we bound the derivatives in $y$ of $\widebar{\mathcal P}_h^*(y, y')$ and differentiate
\begin{equation}
    (\widebar{\mathcal P}_h F)(y) = \int_{\mathbb R^d} F(y')\, \widebar{\mathcal P}_h^*(y, y')\, \D y'
    \label{eq: lm semigroup integral}
\end{equation}
under the integral. Fix $y' \in \mathbb R^d$. By \eqref{eq: lm density}, \eqref{eq: lm density factor} and \eqref{eq: preimage midpoint},
\begin{equation}
    \widebar{\mathcal P}_h^*(y, y') = (4\pi h)^{-\frac d2} \det\Bigl( I_d + \frac h2\, \nabla^2 V_h\Bigl( \frac{y + y'}2 \Bigr) \Bigr) \exp\Bigl( -\frac1h\, \Bigl| w_h\Bigl( \frac{y + y'}2 \Bigr) - y \Bigr|^2 \Bigr) .
    \label{eq: lm semigroup kernel}
\end{equation}
With $y'$ fixed, the vector in the exponent of \eqref{eq: lm semigroup kernel} is the function of $y$
\begin{equation*}
    \mathcal Q_h(y) := w_h\Bigl( \frac{y + y'}2 \Bigr) - y , \qquad y \in \mathbb R^d .
\end{equation*}
At the state $y' = y + \widebar D_0$ after the LM step from the initial state $Y_0 = y$, \eqref{eq: preimage midpoint} and \eqref{eq: lm midpoint step} give
\begin{equation}
    \mathcal Q_h(y) = \sqrt{\frac h2}\, \chi_0 .
    \label{eq: lm semigroup scale}
\end{equation}

By \eqref{eq: Vh spectrum} and \eqref{eq: preimage bounds}, the derivatives of $\mathcal Q_h(y)$ with respect to $y$ satisfy
\begin{equation}
    \bigl\| \nabla \mathcal Q_h(y) \bigr\| \Le 2 , \qquad
    \bigl\| \nabla^i \mathcal Q_h(y) \bigr\| \Le C h , \quad i = 2, 3, 4 .
    \label{eq: lm semigroup derivatives}
\end{equation}
Since $(\nabla w_h)(\frac{y + y'}2) = 2 (I_d + \nabla \mathcal Q_h(y))$, \eqref{eq: Vh spectrum} and \eqref{eq: lm semigroup derivatives} give
\begin{equation}
\begin{gathered}
    \det\Bigl( I_d + \frac h2\, \nabla^2 V_h\Bigl( \frac{y + y'}2 \Bigr) \Bigr) = 2^d \det\bigl( I_d + \nabla \mathcal Q_h(y) \bigr) \Ge \Bigl( \frac89 \Bigr)^d , \\
    \bigl\| \nabla^j \det\bigl( I_d + \nabla \mathcal Q_h(y) \bigr) \bigr\| \Le C \det\bigl( I_d + \nabla \mathcal Q_h(y) \bigr) , \qquad j = 1, 2, 3 .
\end{gathered}
    \label{eq: lm semigroup det}
\end{equation}
The Leibniz rule for the product \eqref{eq: lm semigroup kernel}, with \eqref{eq: lm semigroup det} for its determinant and the chain rule for $\exp(-\frac1h\, |\mathcal Q_h(y)|^2)$, gives, for $j = 1, 2, 3$,
\begin{equation}
    \bigl\| \nabla^j \widebar{\mathcal P}_h^*(y, y') \bigr\| \Le C\, \widebar{\mathcal P}_h^*(y, y') \sum_{\ell=0}^{j}\, \sum_{i_1 + \dots + i_q = \ell}\, \prod_{k=1}^{q} \frac1h\, \bigl\| \nabla^{i_k} |\mathcal Q_h(y)|^2 \bigr\| ,
    \label{eq: lm semigroup leibniz}
\end{equation}
where the inner sum runs over the partitions of the $\ell$ directions of differentiation into blocks of sizes $i_1, \dots, i_q$, and the empty product for $\ell = 0$ is $1$.
By the Leibniz rule and \eqref{eq: lm semigroup derivatives},
\begin{equation*}
    \frac1h\, \bigl\| \nabla |\mathcal Q_h(y)|^2 \bigr\| \Le \frac4h\, |\mathcal Q_h(y)| , \quad
    \frac1h\, \bigl\| \nabla^2 |\mathcal Q_h(y)|^2 \bigr\| \Le \frac8h + C\, |\mathcal Q_h(y)| , \quad
    \frac1h\, \bigl\| \nabla^3 |\mathcal Q_h(y)|^2 \bigr\| \Le C + C\, |\mathcal Q_h(y)| ,
\end{equation*}
so that, for $h \Le 1$ and $i = 1, 2, 3$,
\begin{equation}
    \frac1h\, \bigl\| \nabla^i |\mathcal Q_h(y)|^2 \bigr\| \Le C h^{-\frac i2} \bigl( 1 + h^{-\frac12}\, |\mathcal Q_h(y)| \bigr)^i .
    \label{eq: lm semigroup blocks}
\end{equation}
In each product of \eqref{eq: lm semigroup leibniz}, the sizes $i_k$ add up to $\ell \Le j$, so that \eqref{eq: lm semigroup blocks} and $h \Le 1$ give, for $j = 1, 2, 3$,
\begin{equation}
    \bigl\| \nabla^j \widebar{\mathcal P}_h^*(y, y') \bigr\| \Le C h^{-\frac j2} \bigl( 1 + h^{-\frac12}\, |\mathcal Q_h(y)| \bigr)^j\, \widebar{\mathcal P}_h^*(y, y') .
    \label{eq: lm kernel derivatives}
\end{equation}
Since \eqref{eq: preimage midpoint}, \eqref{eq: Vh hessian}, \eqref{eq: preimage bounds} and $hM \Le \frac14$ give $|\mathcal Q_h(y)| \Ge \frac38\, |y' - y| - \frac14\, (1 + |y|)$, the right side of \eqref{eq: lm kernel derivatives} is bounded by a Gaussian function of $y'$ uniformly for $y$ in bounded sets, so that dominated convergence allows differentiating \eqref{eq: lm semigroup integral} under the integral. Since $\widebar{\mathcal P}_h^*(y, \cdot)$ is the law of the state $y + \widebar D_0$ after the LM step, \eqref{eq: lm kernel derivatives}, \eqref{eq: lm semigroup scale} and \eqref{eq: lm step bound} give, for $j = 1, 2, 3$,
\begin{equation*}
    \int_{\mathbb R^d} |F(y')|\, \bigl\| \nabla^j \widebar{\mathcal P}_h^*(y, y') \bigr\|\, \D y' \Le C h^{-\frac j2}\, \norm{F}_{\mathrm w}\, \mathbb E\Bigl[ (1 + |\chi_0|)^3 \bigl( 1 + |y + \widebar D_0|^6 \bigr) \Bigr] \Le C h^{-\frac j2}\, \norm{F}_{\mathrm w} (1 + |y|)^6 ,
\end{equation*}
which gives $\widebar{\mathcal P}_h F \in C^3(\mathbb R^d)$ and \eqref{eq: lm semigroup}.
\end{proof}

\subsection{One step of NC-SGLM against one step of LM}
\label{app: one step comparison}

We compare NC-SGLM with LM through the one-step operators $\mathcal P_h$ and $\widebar{\mathcal P}_h$ of \eqref{eq: one step operators}, on test functions whose derivatives of orders $2$ and $3$ grow at most polynomially.

\begin{lemma}
\label{lem: one step comparison}
Under Assumptions~\ref{ass: U} and \ref{ass: g}, let $h \in (0,h_0]$ and $P \Ge 2$, and let $K \Ge 0$ and $G \in C^3(\mathbb R^d)$ satisfy $\norm{\nabla^2 G(x)} + \norm{\nabla^3 G(x)} \Le K (1 + |x|)^6$ for $x \in \mathbb R^d$. Then the one-step operators $\mathcal P_h$ and $\widebar{\mathcal P}_h$ of \eqref{eq: one step operators} satisfy
\begin{equation}
    \bigl| (\mathcal P_h G)(y) - (\widebar{\mathcal P}_h G)(y) \bigr| \Le C K\, \frac{h^3}{P}\, (1 + |y|)^{10} , \qquad y \in \mathbb R^d .
    \label{eq: one step comparison}
\end{equation}
\end{lemma}

\begin{proof}[Proof of Lemma~\ref{lem: one step comparison}]
Fix the initial state $Y_0 = y$. With the SGLM displacement $D_0$ and the noise correction $\zeta_0$ of \eqref{eq: step split} and the LM step $\widebar D_0$ of \eqref{eq: lm step}, the state $Y_1$ after one step of NC-SGLM reads
\begin{equation}
    Y_1 = Y_0 + D_0 + \zeta_0 = Y_0 + \widebar D_0 + \hat \zeta_0 , \qquad \hat\zeta_0 := -h \bigl( \hat g_P(Z_0;\bm\xi_0) - \nabla U(Z_0) \bigr) + \zeta_0 ,
    \label{eq: comparison difference}
\end{equation}
where $\hat\zeta_0$ is the difference between the states after one step of NC-SGLM and of LM, and the second equality follows from $D_0 - \widebar D_0 = -h \bigl( \hat g_P(Z_0;\bm\xi_0) - \nabla U(Z_0) \bigr)$ in \eqref{eq: lm step}.

For $x \in \mathbb R^d$, the batch noise $\hat g_P(x;\bm\xi) - \nabla U(x)$ is the mean of the $P$ independent vectors $g(x;\xi^{(p)}) - \nabla U(x)$, which have mean $0$ and satisfy $\mathbb E_\xi |g(x;\xi) - \nabla U(x)|^q \Le C (1 + |x|)^q$ for $q = 2, 4$ by \eqref{eq: g bounds} and $|\nabla U(x)| \Le M(1 + |x|)$. In the expansion of $|\sum_{p=1}^P (g(x;\xi^{(p)}) - \nabla U(x))|^4$, the terms in which some index $p$ occurs in only $1$ of the $4$ factors have mean $0$, and the other terms, at most $3P^2$ in number, give
\begin{equation}
    \mathbb E_{\bm\xi}\bigl[ |\hat g_P(x;\bm\xi) - \nabla U(x)|^4 \bigr] \Le \frac{C}{P^2}\, (1 + |x|)^4 .
    \label{eq: batch noise moment}
\end{equation}

For $x, x' \in \mathbb R^d$, the difference of the batch noise at $x'$ and at $x$ is the mean of the $P$ independent vectors $g(x';\xi^{(p)}) - g(x;\xi^{(p)}) - \nabla U(x') + \nabla U(x)$ of mean $0$, so that its moment of order $2$ is at most $\frac1P\, \mathbb E_\xi |g(x';\xi) - g(x;\xi)|^2$. Since $g(x';\xi) - g(x;\xi) = \int_0^1 \nabla g\bigl( x + s(x' - x);\xi \bigr) (x' - x)\, \D s$, Jensen's inequality over $s$ and the bound on $\nabla g$ in \eqref{eq: g bounds} give
\begin{equation}
    \mathbb E_{\bm\xi}\Bigl[ \bigl| \bigl( \hat g_P(x';\bm\xi) - \nabla U(x') \bigr) - \bigl( \hat g_P(x;\bm\xi) - \nabla U(x) \bigr) \bigr|^2 \Bigr] \Le \frac{M^2}{P}\, |x' - x|^2 , \qquad x, x' \in \mathbb R^d .
    \label{eq: batch noise}
\end{equation}

Since $\bm\xi_0$ is independent of $\chi_0$, \eqref{eq: batch noise moment} with $x = Z_0$ holds given $\chi_0$. H\"older's inequality between the moments of orders $4$ and $14$ of the batch noise, with the moment of order $14$ bounded by \eqref{eq: batch moments}, and the bound $|\zeta_0| \Le h\, \norm{\hat{\mathcal C}_P(Y_0;\bm\xi_0)}^{1/2} |\chi_0|$ of \eqref{eq: correction size} with \eqref{eq: covariance approximation bound} give
\begin{equation}
    \mathbb E|\hat\zeta_0|^4 \Le \frac{C h^4}{P^2}\, (1 + |Y_0|)^4 , \qquad
    \mathbb E|\hat\zeta_0|^9 \Le \frac{C h^9}{P}\, (1 + |Y_0|)^9 .
    \label{eq: comparison moments}
\end{equation}
Taylor's formula for $G$ about $Y_0 + \widebar D_0$ to the order $2$ gives
\begin{equation}
    \mathbb E\bigl[ G(Y_1) - G(Y_0 + \widebar D_0) \bigr] = \mathbb E\bigl[ \nabla G(Y_0 + \widebar D_0) \cdot \hat\zeta_0 \bigr] + \frac12\, \mathbb E\bigl[ \nabla^2 G(Y_0 + \widebar D_0) : \hat\zeta_0^{\otimes 2} \bigr] + \mathbb E\bigl[ \varrho_3^{Y_1} \bigr] ,
    \label{eq: comparison taylor}
\end{equation}
where the remainder $\varrho_3^{Y_1}$ satisfies, by $\norm{\nabla^3 G(x)} \Le K (1 + |x|)^6$, H\"older's inequality, \eqref{eq: comparison moments} and \eqref{eq: lm step bound},
\begin{equation}
    |\varrho_3^{Y_1}| \Le C K \Bigl( \bigl( 1 + |Y_0 + \widebar D_0| \bigr)^6 |\hat\zeta_0|^3 + |\hat\zeta_0|^9 \Bigr) , \qquad
    \mathbb E|\varrho_3^{Y_1}| \Le C K \frac{h^3}{P} (1 + |Y_0|)^9 .
    \label{eq: comparison remainder}
\end{equation}

Since $\widebar D_0$ is a function of $\chi_0$ and the batch noise has mean $0$ given $\chi_0$, \eqref{eq: comparison difference} gives
\begin{equation}
    \mathbb E\bigl[ \nabla G(Y_0 + \widebar D_0) \cdot \hat\zeta_0 \bigr] = \mathbb E\bigl[ \nabla G(Y_0 + \widebar D_0) \cdot \zeta_0 \bigr] .
    \label{eq: comparison gradient mean}
\end{equation}
For $\psi \in C^1(\mathbb R^d)$ such that $\psi$ and $\nabla \psi$ grow at most polynomially, Gaussian integration by parts in $\chi_0$ and the Jacobian of $\widebar D_0$ in $\chi_0$ read
\begin{equation}
    \mathbb E\bigl[ \chi_0\, \psi(\chi_0) \bigr] = \mathbb E\bigl[ \nabla \psi(\chi_0) \bigr] , \qquad
    \nabla_{\chi_0} \widebar D_0 = \sqrt{2h}\, I_d - h \sqrt{\frac h2}\, \nabla^2 U(Z_0) .
    \label{eq: gaussian ibp}
\end{equation}
Since $\mathcal S_h\bigl( \hat{\mathcal C}_P(Y_0;\bm\xi_0) \bigr)$ is independent of $\chi_0$, \eqref{eq: gaussian ibp} gives
\begin{equation}
\begin{aligned}
    \mathbb E\bigl[ \nabla G(Y_0 + \widebar D_0) \cdot \zeta_0 \bigr] & = \sqrt{2h}\, \mathbb E\Bigl[ \nabla G(Y_0 + \widebar D_0) \cdot \Bigl( \mathbb E\bigl[ \mathcal S_h\bigl( \hat{\mathcal C}_P(Y_0;\bm\xi_0) \bigr) \bigr] - I_d \Bigr) \chi_0 \Bigr] \\
    & = 2h\, \mathbb E\bigl[ \nabla^2 G(Y_0 + \widebar D_0) \bigr] : \Bigl( \mathbb E\bigl[ \mathcal S_h\bigl( \hat{\mathcal C}_P(Y_0;\bm\xi_0) \bigr) \bigr] - I_d \Bigr) \\
    & \quad - h^2\, \mathbb E\Bigl[ \mathrm{Tr}\Bigl[ \Bigl( \mathbb E\bigl[ \mathcal S_h\bigl( \hat{\mathcal C}_P(Y_0;\bm\xi_0) \bigr) \bigr] - I_d \Bigr)\, \nabla^2 G(Y_0 + \widebar D_0)\, \nabla^2 U(Z_0) \Bigr] \Bigr] .
\end{aligned}
    \label{eq: zeta gradient term}
\end{equation}
By \eqref{eq: factor bounds}, the mean in \eqref{eq: covariance approximation} and \eqref{eq: covariance approximation bound},
\begin{equation*}
    \Bigl\| \mathbb E\bigl[ \mathcal S_h\bigl( \hat{\mathcal C}_P(Y_0;\bm\xi_0) \bigr) \bigr] - I_d + \frac{h}{4P}\, \mathcal C(Y_0) \Bigr\| \Le \frac{C h^2}{P^2}\, (1 + |Y_0|)^4 , \qquad
    \Bigl\| \mathbb E\bigl[ \mathcal S_h\bigl( \hat{\mathcal C}_P(Y_0;\bm\xi_0) \bigr) \bigr] - I_d \Bigr\| \Le \frac{C h}{P}\, (1 + |Y_0|)^2 ,
\end{equation*}
so that \eqref{eq: zeta gradient term}, the bound on $\nabla^2 G$ and \eqref{eq: lm step bound} give
\begin{equation}
    \Bigl| \mathbb E\bigl[ \nabla G(Y_0 + \widebar D_0) \cdot \zeta_0 \bigr] + \frac{h^2}{2P}\, \mathbb E\bigl[ \nabla^2 G(Y_0 + \widebar D_0) \bigr] : \mathcal C(Y_0) \Bigr| \Le C K \frac{h^3}{P} (1 + |Y_0|)^{10} .
    \label{eq: comparison gradient}
\end{equation}

By \eqref{eq: comparison difference}, the term of \eqref{eq: comparison taylor} quadratic in $\hat\zeta_0$ is the expectation of
\begin{equation}
    \frac12\, \nabla^2 G(Y_0 + \widebar D_0) : \hat\zeta_0^{\otimes 2} = \mathcal T_1 + \mathcal T_2 + \mathcal T_3 ,
    \label{eq: comparison hessian split}
\end{equation}
where the three terms are defined as
\begin{equation}
\begin{gathered}
    \mathcal T_1 := \frac{h^2}{2}\, \nabla^2 G(Y_0 + \widebar D_0) : \bigl( \hat g_P(Z_0;\bm\xi_0) - \nabla U(Z_0) \bigr)^{\otimes 2} , \qquad
    \mathcal T_2 := \frac12\, \nabla^2 G(Y_0 + \widebar D_0) : \zeta_0^{\otimes 2} , \\
    \mathcal T_3 := -h\, \nabla^2 G(Y_0 + \widebar D_0)\bigl[ \hat g_P(Z_0;\bm\xi_0) - \nabla U(Z_0),\, \zeta_0 \bigr] .
\end{gathered}
    \label{eq: comparison hessian terms}
\end{equation}
Since the batch noise has the covariance $\mathcal C(Z_0)/P$ given $\chi_0$ by \eqref{eq: batch covariance} at $x = Z_0$, \eqref{eq: comparison hessian terms} gives
\begin{equation}
    \mathbb E[\mathcal T_1] = \frac{h^2}{2P}\, \mathbb E\bigl[ \nabla^2 G(Y_0 + \widebar D_0) : \mathcal C(Z_0) \bigr] .
    \label{eq: comparison batch square}
\end{equation}
The bound on $\nabla^2 G$ with \eqref{eq: lm step bound}, the bound $|\zeta_0| \Le \frac h2 \sqrt{2h}\, \norm{\hat{\mathcal C}_P(Y_0;\bm\xi_0)}\, |\chi_0|$ of \eqref{eq: correction size} and \eqref{eq: covariance approximation bound} with $r = 2$ give
\begin{equation}
    \bigl| \mathbb E[\mathcal T_2] \bigr| \Le C K \frac{h^3}{P^2} (1 + |Y_0|)^{10} .
    \label{eq: zeta square}
\end{equation}

In $\mathcal T_3$, we split the batch noise at $Z_0$ into the batch noise at $Y_0$, which is independent of $\chi_0$, and the difference of the batch noise at $Z_0$ and at $Y_0$, bounded in \eqref{eq: batch noise}:
\begin{equation}
    \mathcal T_3 = \mathcal T_{3,a} + \mathcal T_{3,b} ,
    \label{eq: cross split}
\end{equation}
where $\mathcal T_{3,a}$ and $\mathcal T_{3,b}$ are defined as
\begin{equation}
\begin{aligned}
    \mathcal T_{3,a} & := -h\, \nabla^2 G(Y_0 + \widebar D_0)\bigl[ \hat g_P(Y_0;\bm\xi_0) - \nabla U(Y_0),\, \zeta_0 \bigr] , \\
    \mathcal T_{3,b} & := -h\, \nabla^2 G(Y_0 + \widebar D_0)\bigl[ \hat g_P(Z_0;\bm\xi_0) - \nabla U(Z_0) - \hat g_P(Y_0;\bm\xi_0) + \nabla U(Y_0),\, \zeta_0 \bigr] .
\end{aligned}
    \label{eq: cross terms}
\end{equation}
For $\mathcal T_{3,a}$ of \eqref{eq: cross terms}, \eqref{eq: gaussian ibp} given $\bm\xi_0$ replaces the factor $\chi_0$ of $\zeta_0$ by the derivative of $\nabla^2 G(Y_0 + \widebar D_0)$ in $\chi_0$. The bound on $\nabla^3 G$ with \eqref{eq: lm step bound}, the Jacobian of $\widebar D_0$ in \eqref{eq: gaussian ibp} and \eqref{eq: factor bounds} then give
\begin{equation*}
    \bigl| \mathbb E[\mathcal T_{3,a}] \bigr| \Le C K h^3 (1 + |Y_0|)^6\, \mathbb E\Bigl[ |\hat g_P(Y_0;\bm\xi_0) - \nabla U(Y_0)|\, \norm{\hat{\mathcal C}_P(Y_0;\bm\xi_0)} \Bigr] ,
\end{equation*}
and the Cauchy--Schwarz inequality with \eqref{eq: batch variance} and \eqref{eq: covariance approximation bound} for $r = 2$ gives
\begin{equation}
    \bigl| \mathbb E[\mathcal T_{3,a}] \bigr| \Le C K \frac{h^3}{P^{\frac32}} (1 + |Y_0|)^9 .
    \label{eq: cross batch}
\end{equation}
For $\mathcal T_{3,b}$, the bound on $\nabla^2 G$ and the bound $|\zeta_0| \Le \frac h2 \sqrt{2h}\, \norm{\hat{\mathcal C}_P(Y_0;\bm\xi_0)}\, |\chi_0|$ of \eqref{eq: correction size} give
\begin{equation*}
    |\mathcal T_{3,b}| \Le K h^{\frac52}\, \bigl( 1 + |Y_0 + \widebar D_0| \bigr)^6\, |\chi_0|\, \bigl| \hat g_P(Z_0;\bm\xi_0) - \nabla U(Z_0) - \hat g_P(Y_0;\bm\xi_0) + \nabla U(Y_0) \bigr|\, \norm{\hat{\mathcal C}_P(Y_0;\bm\xi_0)} ,
\end{equation*}
and the Cauchy--Schwarz inequality over $\bm\xi_0$ given $\chi_0$, with \eqref{eq: batch noise} at $x = Y_0$ and $x' = Z_0 = Y_0 + \sqrt{h/2}\, \chi_0$, \eqref{eq: covariance approximation bound} for $r = 2$ and \eqref{eq: lm step bound}, gives
\begin{equation}
    \bigl| \mathbb E[\mathcal T_{3,b}] \bigr| \Le C K \frac{h^3}{P^{\frac32}} (1 + |Y_0|)^9 .
    \label{eq: cross batch difference}
\end{equation}
By \eqref{eq: comparison hessian split}--\eqref{eq: cross batch difference},
\begin{equation}
    \Bigl| \frac12\, \mathbb E\bigl[ \nabla^2 G(Y_0 + \widebar D_0) : \hat\zeta_0^{\otimes 2} \bigr] - \frac{h^2}{2P}\, \mathbb E\bigl[ \nabla^2 G(Y_0 + \widebar D_0) : \mathcal C(Z_0) \bigr] \Bigr| \Le C K \frac{h^3}{P^{\frac32}} (1 + |Y_0|)^{10} .
    \label{eq: comparison hessian}
\end{equation}
Inserting \eqref{eq: comparison gradient mean}, \eqref{eq: comparison gradient}, \eqref{eq: comparison hessian} and \eqref{eq: comparison remainder} into \eqref{eq: comparison taylor} gives
\begin{equation}
    \Bigl| \mathbb E\bigl[ G(Y_1) - G(Y_0 + \widebar D_0) \bigr] - \frac{h^2}{2P}\, \mathbb E\Bigl[ \nabla^2 G(Y_0 + \widebar D_0) : \bigl( \mathcal C(Z_0) - \mathcal C(Y_0) \bigr) \Bigr] \Bigr| \Le C K \frac{h^3}{P} (1 + |Y_0|)^{10} .
    \label{eq: comparison collected}
\end{equation}

It remains to bound the term with $\mathcal C(Z_0) - \mathcal C(Y_0)$ in \eqref{eq: comparison collected}. The bound \eqref{eq: covariance shift bound} at $k = 0$ and \eqref{eq: covariance growth} give
\begin{equation*}
    \bigl\| \mathbb E[\mathcal C(Z_0)] - \mathcal C(Y_0) \bigr\| \Le C h (1 + |Y_0|)^2 , \qquad
    \bigl\| \mathcal C(Z_0) - \mathcal C(Y_0) \bigr\| \Le 4M^2 (1 + |Y_0| + |Z_0|)^2\, |Z_0 - Y_0| .
\end{equation*}
The bound on $\nabla^3 G$ gives
\begin{equation*}
    \bigl\| \nabla^2 G(Y_0 + \widebar D_0) - \nabla^2 G(Y_0) \bigr\| \Le K \bigl( 1 + |Y_0| + |\widebar D_0| \bigr)^6\, |\widebar D_0| .
\end{equation*}
We split $\nabla^2 G(Y_0 + \widebar D_0)$ into $\nabla^2 G(Y_0)$ and $\nabla^2 G(Y_0 + \widebar D_0) - \nabla^2 G(Y_0)$. The bound on $\mathbb E[\mathcal C(Z_0)] - \mathcal C(Y_0)$ and $\norm{\nabla^2 G(Y_0)} \Le K (1 + |Y_0|)^6$ bound the term with $\nabla^2 G(Y_0)$, and the bounds on $\mathcal C(Z_0) - \mathcal C(Y_0)$ and on $\nabla^2 G(Y_0 + \widebar D_0) - \nabla^2 G(Y_0)$, with $|Z_0 - Y_0| = \sqrt{h/2}\, |\chi_0|$ and \eqref{eq: lm step bound}, bound the other term, so that
\begin{equation*}
    \Bigl| \mathbb E\Bigl[ \nabla^2 G(Y_0 + \widebar D_0) : \bigl( \mathcal C(Z_0) - \mathcal C(Y_0) \bigr) \Bigr] \Bigr| \Le C K h\, (1 + |Y_0|)^9 ,
\end{equation*}
and with \eqref{eq: comparison collected} we prove \eqref{eq: one step comparison}.
\end{proof}
% review ends here

\subsection{The midpoint distribution and its change under LM}
\label{app: second target}

This subsection constructs the density $\nu_h$ that meets the two requirements stated in the opening of Appendix~\ref{app: bias}; it involves LM only, not the stochastic gradient. By \eqref{eq: lm density}, the product $e^{-V_h(y)}\, \widebar{\mathcal P}_h^*(y, y')$ is symmetric in $(y, y')$ up to a factor whose exponent is half the error of the midpoint rule bounded in \eqref{eq: midpoint}. Hence one step of LM changes $e^{-V_h}$ only through this error, which gives a term of order $h^2$ and terms of order $h^3$. We seek $\nu_h \propto \exp(-V_h + \Theta_h)$ with a correction $\Theta_h$ of order $h$. To match the expansion \eqref{eq: nu expansion}, \eqref{eq: Vh expansion} formally gives
\begin{equation*}
    \Theta_h - \frac h4\,\Delta V_h = -\frac{h^2}{16}\Bigl(\nabla^2U:\nabla^2U + \frac12\,\Delta^2U\Bigr) + \mathcal O(h^3) .
\end{equation*}
By \eqref{eq: Vh expansion}, $\nabla^2 V_h : \nabla^2 V_h + \frac12\, \Delta^2 V_h = \nabla^2 U : \nabla^2 U + \frac12\, \Delta^2 U + \mathcal O\bigl( h (1 + |x|)^4 \bigr)$. Hence, formally,
\begin{equation*}
    \Theta_h = \frac h4\,\Delta V_h - \frac{h^2}{16}\Bigl(\nabla^2V_h:\nabla^2V_h + \frac12\,\Delta^2V_h\Bigr) + \mathcal O(h^3) .
\end{equation*}
Under one step of LM, the term $\frac h4\, \Delta V_h$ of $\Theta_h$ also cancels the change of order $h^2$ of $e^{-V_h}$, and $\Theta_h$ cancels the changes of order $h^3$ other than the explicit term of order $h^3$ of the second requirement. Next we drop $\mathcal O(h^3)$ and define the midpoint correction potential and the midpoint distribution.

\medskip
\noindent\colorbox{gray!10}{\begin{minipage}{\dimexpr\linewidth-2\fboxsep\relax}
The \emph{midpoint correction potential} $\Theta_h$ and the \emph{midpoint distribution} $\nu_h$ are
\begin{equation}
    \Theta_h(x) := \frac h4\, \Delta V_h(x) - \frac{h^2}{16} \Bigl( \nabla^2 V_h(x) : \nabla^2 V_h(x) + \frac12\, \Delta^2 V_h(x) \Bigr) , \qquad x \in \mathbb R^d ,
    \label{eq: second target correction}
\end{equation}
\begin{equation}
    \nu_h(x) := \frac{1}{\mathcal Z_h} \exp\bigl( -V_h(x) + \Theta_h(x) \bigr) , \qquad x \in \mathbb R^d ,
    \label{eq: second target}
\end{equation}
where $\mathcal Z_h$ is the normalizing constant.
\end{minipage}}
\medskip

First, we show that the convolution of $\nu_h$ with $\mathcal N(0, \frac h2 I_d)$ differs from $\pi$ by $\mathcal O(h^3)$.

\begin{lemma}
\label{lem: target shift}
Under Assumption~\ref{ass: U}, for every $h \in (0,h_0]$, the midpoint distribution $\nu_h$ of \eqref{eq: second target} satisfies
\begin{equation}
    \int_{\mathbb R^d} (1 + |x|)\, \Bigl| \Bigl( \nu_h * \mathcal N\Bigl( 0, \frac h2 I_d \Bigr) \Bigr)(x) - \pi(x) \Bigr|\, \D x \Le C h^3 .
    \label{eq: target shift}
\end{equation}
\end{lemma}

\begin{proof}[Proof of Lemma~\ref{lem: target shift}]
By \eqref{eq: U bounds} and \eqref{eq: Vh expansion}, $V_h(x) - U(0) \Le C$ for $|x| \Le 1$. This bound, \eqref{eq: second target correction} and \eqref{eq: Vh bounds} give $\mathcal Z_h \Ge e^{-U(0)}/C$ and
\begin{equation}
    \max_{0 \Le i \Le 4}\, \norm{\nabla^i \Theta_h(x)} \Le C h , \qquad \nu_h(x) \Le C e^{-\frac m{64} |x|^2} , \qquad x \in \mathbb R^d ,
    \label{eq: second target bounds}
\end{equation}
so that $\nu_h(|x|^p) \Le C$ for every $p \Ge 1$, with $C$ depending also on $p$.

We next expand $\nu_h$ about $\pi$. The identities $\Delta e^{-U} = (|\nabla U|^2 - \Delta U)\, e^{-U}$ and
\begin{equation}
    \Delta^2 e^{-U} = \Bigl( \bigl( |\nabla U|^2 - \Delta U \bigr)^2 + 2\, \nabla^2 U : \nabla^2 U + 4\, \nabla U \cdot \nabla \Delta U - \Delta^2 U - 4\, \nabla^2 U[\nabla U, \nabla U] \Bigr)\, e^{-U} ,
    \label{eq: exp bilaplacian}
\end{equation}
together with \eqref{eq: second target correction} and \eqref{eq: Vh expansion}, give
\begin{equation}
    -V_h(x) + \Theta_h(x) = -U(x) + a_h(x) + \varrho_3^{V_h}(x) , \qquad
    |\varrho_3^{V_h}(x)| \Le C h^3 (1 + |x|)^4 ,
    \label{eq: target exponent}
\end{equation}
where $a_h(x)$, which contains the terms of first and second order in $h$ of the expansion, is defined as
\begin{equation}
    a_h(x) := -\frac h4\, e^{U} \Delta e^{-U} + \frac{h^2}{32} \Bigl( e^{U} \Delta^2 e^{-U} - \bigl( e^{U} \Delta e^{-U} \bigr)^2 \Bigr) .
    \label{eq: target exponent coefficient}
\end{equation}
By \eqref{eq: exp bilaplacian}, the term $(|\nabla U|^2 - \Delta U)^2$ of $e^{U} \Delta^2 e^{-U}$ cancels $(e^{U} \Delta e^{-U})^2$, so that \eqref{eq: U bounds} gives $|a_h| \Le C h (1 + |x|)^2$. We apply Taylor's formula for the exponential function about $0$ to the order $2$ at $a_h + \varrho_3^{V_h}$ of \eqref{eq: target exponent}, and bound the factor $\max\{e^{-U}, e^{-V_h + \Theta_h}\}$ in its remainder by the lower bounds on $U$ of \citep[Lemma~11]{ye2026sglm} and on $V_h$ in \eqref{eq: Vh bounds}, with \eqref{eq: second target bounds}:
\begin{equation*}
    \Bigl| e^{-V_h + \Theta_h} - e^{-U} \Bigl( 1 + a_h + \frac12\, a_h^2 \Bigr) \Bigr| \Le C h^3 (1 + |x|)^{12} e^{-U(0) - \frac m{64} |x|^2} ,
\end{equation*}
and, with \eqref{eq: target exponent coefficient} and $\frac12\, a_h^2 = \frac{h^2}{32}\, (e^{U} \Delta e^{-U})^2 + \mathcal O(h^3 (1 + |x|)^4)$, this bound gives
\begin{equation}
    \Bigl| e^{-V_h + \Theta_h} - e^{-U} + \frac h4\, \Delta e^{-U} - \frac{h^2}{32}\, \Delta^2 e^{-U} \Bigr| \Le C h^3 (1 + |x|)^{12} e^{-U(0) - \frac m{64} |x|^2} .
    \label{eq: target pointwise}
\end{equation}
Integrating \eqref{eq: target pointwise} over $\mathbb R^d$, since $\Delta e^{-U}$ and $\Delta^2 e^{-U}$ integrate to $0$, gives $\mathcal Z_h = (1 + \mathcal O(h^3)) \int_{\mathbb R^d} e^{-U} \D x$, and \eqref{eq: target pointwise} divided by $\mathcal Z_h$ then gives
\begin{equation}
    \nu_h = \pi - \frac h4\, \Delta \pi + \frac{h^2}{32}\, \Delta^2 \pi + \varrho_3^{\nu_h} , \qquad \int_{\mathbb R^d} (1 + |x|)\, |\varrho_3^{\nu_h}(x)|\, \D x \Le C h^3 .
    \label{eq: target expansion}
\end{equation}

Finally, we convolve \eqref{eq: target expansion} with $\mathcal N(0, \frac h2 I_d)$. For a function $\omega$ integrable against $1 + |x|$, the heat semigroup satisfies $\omega * \mathcal N(0, \frac h2 I_d) = e^{\frac h4 \Delta} \omega$ and
\begin{equation}
    \int_{\mathbb R^d} (1 + |x|)\, \bigl| e^{t\Delta} \omega \bigr|\, \D x \Le \bigl( 1 + \sqrt{2td} \bigr) \int_{\mathbb R^d} (1 + |x|)\, |\omega|\, \D x , \qquad t \Ge 0 .
    \label{eq: heat weighted}
\end{equation}
For $j \in \{0, 1, 2\}$ and $\omega \in C^{2j+2}(\mathbb R^d)$ whose derivatives of orders $0$ to $2j+2$ are integrable against $1 + |x|$, Taylor's formula in time for the heat semigroup, with \eqref{eq: heat weighted} for $\Delta^{j+1} \omega$ in place of $\omega$, gives
\begin{equation}
    \int_{\mathbb R^d} (1 + |x|)\, \biggl| \omega * \mathcal N\Bigl( 0, \frac h2 I_d \Bigr) - \sum_{i=0}^{j} \frac{h^i}{4^i\, i!}\, \Delta^i \omega \biggr|\, \D x \Le C h^{j+1} \int_{\mathbb R^d} (1 + |x|)\, |\Delta^{j+1} \omega|\, \D x .
    \label{eq: heat taylor}
\end{equation}
The bound \eqref{eq: heat taylor} applies to the terms of \eqref{eq: target expansion} with $j = 2$ for $\pi$, $j = 1$ for $\Delta\pi$ and $j = 0$ for $\Delta^2 \pi$. In each case $\Delta^{j+1} \omega = \Delta^3 \pi$, which involves the derivatives of $U$ of orders up to $6$. With \eqref{eq: heat weighted} at $t = \frac h4$ for $\omega = \varrho_3^{\nu_h}$, the bounds \eqref{eq: heat taylor} for $\pi$, $\Delta \pi$ and $\Delta^2 \pi$ give
\begin{equation*}
    \int_{\mathbb R^d} (1 + |x|)\, \biggl| \nu_h * \mathcal N\Bigl( 0, \frac h2 I_d \Bigr) - \pi - \frac h4\, \Delta \pi - \frac{h^2}{32}\, \Delta^2 \pi + \frac h4 \Bigl( \Delta \pi + \frac h4\, \Delta^2 \pi \Bigr) - \frac{h^2}{32}\, \Delta^2 \pi \biggr|\, \D x \Le C h^3 ,
\end{equation*}
in which the terms with $\Delta \pi$ and $\Delta^2 \pi$ cancel, so that the bound reduces to \eqref{eq: target shift}.
\end{proof}

Second, we show that the change of $\nu_h$ under one step of LM has an explicit term of order $h^3$.

\begin{lemma}
\label{lem: target defect}
Under Assumption~\ref{ass: U}, for every $h \in (0,h_0]$, the midpoint distribution $\nu_h$ of \eqref{eq: second target} and its image $\widebar{\mathcal P}_h^* \nu_h$ of \eqref{eq: density step} under one step of LM satisfy
\begin{equation}
    \int_{\mathbb R^d} (1 + |x|)^6\, \bigl| (\widebar{\mathcal P}_h^* \nu_h)(x) - \nu_h(x) \bigr|\, \D x \Le C h^2 ,
    \label{eq: target defect weighted}
\end{equation}
and, for every $K \Ge 0$ and every $\psi \in C^4(\mathbb R^d)$ with $\max_{1 \Le j \Le 4} \norm{\nabla^j \psi}_\infty \Le K$,
\begin{equation}
    \Bigl| \nu_h\bigl( \widebar{\mathcal P}_h \psi - \psi \bigr) - \frac{h^3}{24}\, \pi\bigl( \nabla^3 \psi : \nabla^3 U \bigr) \Bigr| \Le C K h^4 .
    \label{eq: target defect}
\end{equation}
\end{lemma}

\begin{proof}[Proof of Lemma~\ref{lem: target defect}]
To prove \eqref{eq: target defect weighted} and \eqref{eq: target defect}, we write the LM step through its midpoint. Let the initial state $Y_0 \sim \nu_h$ be independent of $\chi_0$, and let $\widebar D_0$ be the LM step of \eqref{eq: lm step}. The step from $Y_0$ to $Y_0 + \widebar D_0$ has the midpoint $Y_0 + \frac12 \widebar D_0$. The pair $(Y_0, Y_0 + \widebar D_0)$ has the density $\nu_h(y)\, \widebar{\mathcal P}_h^*(y, y')$ at $(y, y')$. By \eqref{eq: lm density} and \eqref{eq: second target}, the change of variables $(y, y') = (x - \eta, x + \eta)$, with the Jacobian determinant $2^d$, shows that the pair $(Y_0 + \frac12 \widebar D_0, \frac12 \widebar D_0)$ has the density
\begin{equation}
	\mathfrak p(x,\eta) := 
    \Lambda_h(x)\, \bigl( \nu_h(x + \eta)\, \nu_h(x - \eta) \bigr)^{\frac12} e^{\Xi_h(x, \eta)}\, (\pi h)^{-\frac d2} e^{-\frac{|\eta|^2}h} , \qquad x, \eta \in \mathbb R^d ,
    \label{eq: midpoint pair}
\end{equation}
where $(\pi h)^{-\frac d2} e^{-|\eta|^2/h}$ is the density of $\mathcal N(0, \frac h2 I_d)$ at $\eta$, and the exponent $\Xi_h$ is defined as
\begin{equation}
    \Xi_h(x, \eta) := \frac12 \bigl( V_h(x + \eta) - V_h(x - \eta) \bigr) - \eta \cdot \nabla V_h(x) - \frac12 \bigl( \Theta_h(x + \eta) - \Theta_h(x - \eta) \bigr) , \qquad x, \eta \in \mathbb R^d .
    \label{eq: Xi}
\end{equation}
The pair $(Y_0 + \frac12 \widebar D_0, -\frac12 \widebar D_0)$ has the density $\mathfrak p(x, -\eta)$ at $(x, \eta)$.

The function
\begin{equation}
    \mathfrak P_h(x,\eta) := \Lambda_h(x)\, \bigl( \nu_h(x + \eta)\, \nu_h(x - \eta) \bigr)^{\frac12}\, \Xi_h(x, \eta) , \qquad x, \eta \in \mathbb R^d ,
    \label{eq: P}
\end{equation}
is odd in $\eta$, since $\Xi_h$ is odd in $\eta$ and the other two factors are even in $\eta$. We next bound $\Xi_h$, the factors $\Lambda_h$ and $(\nu_h(x + \eta)\, \nu_h(x - \eta))^{1/2}$ of $\mathfrak p$ in \eqref{eq: midpoint pair}, and $\nabla_x \mathfrak P_h$. The bound \eqref{eq: midpoint} at $(y, y') = (x - \eta, x + \eta)$, the odd part of Taylor's formula for $\nabla V_h$ about $x$ to the order $2$, \eqref{eq: Vh bounds} and \eqref{eq: second target bounds} give
\begin{equation}
    |\Xi_h(x, \eta)| + \bigl| \nabla_x \Xi_h(x, \eta) \bigr| \Le C \bigl( |\eta|^3 + h |\eta| \bigr) , \qquad x, \eta \in \mathbb R^d .
    \label{eq: Xi bound}
\end{equation}
By \eqref{eq: lm density factor}, \eqref{eq: Vh spectrum} and \eqref{eq: Vh bounds},
\begin{equation}
    \Lambda_h(x) \Le \Bigl( \frac87 \Bigr)^d , \qquad |\Lambda_h(x) - 1| + |\nabla \log \Lambda_h(x)| \Le C h (1 + |x|)^2 , \qquad x \in \mathbb R^d .
    \label{eq: Lambda bounds}
\end{equation}
The bound on $\nu_h$ in \eqref{eq: second target bounds} gives
\begin{equation}
    \bigl( \nu_h(x + \eta)\, \nu_h(x - \eta) \bigr)^{\frac12} \Le C e^{-\frac m{64} (|x|^2 + |\eta|^2)} , \qquad x, \eta \in \mathbb R^d .
    \label{eq: midpoint weight bound}
\end{equation}
By \eqref{eq: Vh bounds} and \eqref{eq: second target bounds}, $|\nabla \log \nu_h(x)| = |\nabla \Theta_h(x) - \nabla V_h(x)| \Le C (1 + |x|)$. Then \eqref{eq: Xi bound}--\eqref{eq: midpoint weight bound} give
\begin{equation}
    |\nabla_x \mathfrak P_h(x, \eta)| \Le C (1 + |x| + |\eta|)^2 \bigl( |\eta|^3 + h |\eta| \bigr) e^{-\frac m{64} (|x|^2 + |\eta|^2)} , \qquad x, \eta \in \mathbb R^d .
    \label{eq: P gradient}
\end{equation}

To prove \eqref{eq: target defect weighted}, we write the change of the density with \eqref{eq: midpoint pair}. The densities of $Y_0 + \widebar D_0$ and of $Y_0$ at $z \in \mathbb R^d$ are the integrals over $\eta$ of $\mathfrak p(z - \eta, \eta)$ and of $\mathfrak p(z - \eta, -\eta)$, so that
\begin{equation}
    (\widebar{\mathcal P}_h^* \nu_h)(z) - \nu_h(z) = \int_{\mathbb R^d} \bigl( \mathfrak p(z - \eta, \eta) - \mathfrak p(z - \eta, -\eta) \bigr) \D \eta , \qquad z \in \mathbb R^d .
    \label{eq: defect formula}
\end{equation}
Since $\Xi_h$ is odd in $\eta$ and the other factors of $\mathfrak p$ are even in $\eta$, \eqref{eq: P} gives
\begin{equation}
    \Bigl| \mathfrak p(x, \eta) - \mathfrak p(x, -\eta) - 2\, \mathfrak P_h(x, \eta)\, (\pi h)^{-\frac d2} e^{-\frac{|\eta|^2}h} \Bigr| \Le \frac16\, |\Xi_h(x, \eta)|^3 \bigl( \mathfrak p(x, \eta) + \mathfrak p(x, -\eta) \bigr) , \qquad x, \eta \in \mathbb R^d .
    \label{eq: pair difference}
\end{equation}
In every expectation over $\eta$ from here on in this proof, $\eta = \sqrt{h/2}\, \chi$ with $\chi \sim \mathcal N(0, I_d)$, so that the expectation is the integral against the factor $(\pi h)^{-\frac d2} e^{-|\eta|^2/h}$ of $\mathfrak p$, not against $\mathfrak p(x, \eta)$. Since $\mathfrak p(x, \pm \eta)$ are the densities of the pairs $(Y_0 + \frac12 \widebar D_0, \pm \frac12 \widebar D_0)$, \eqref{eq: defect formula}, \eqref{eq: pair difference} with $x = z - \eta$ and \eqref{eq: Xi bound} give
\begin{equation}
    \int_{\mathbb R^d} (1 + |z|)^6\, \Bigl| (\widebar{\mathcal P}_h^* \nu_h)(z) - \nu_h(z) - 2\, \mathbb E\bigl[ \mathfrak P_h(z - \eta, \eta) \bigr] \Bigr| \D z  \Le C\, \mathbb E\Bigl[ \bigl( 1 + |Y_0| + |\widebar D_0| \bigr)^6 \bigl( |\widebar D_0|^3 + h |\widebar D_0| \bigr)^3 \Bigr] \Le C h^{\frac92} ,
    \label{eq: defect remainder weighted}
\end{equation}
where the bound $C h^{\frac92}$ on the expectation over $Y_0 \sim \nu_h$ and $\chi_0$ follows from \eqref{eq: lm step bound} and the moments of $\nu_h$ from \eqref{eq: second target bounds}.
Since $\mathfrak P_h$ is odd in $\eta$, $\mathbb E[\mathfrak P_h(z, \eta)] = 0$, so that $\mathbb E[\mathfrak P_h(z - \eta, \eta)] = \mathbb E[\mathfrak P_h(z - \eta, \eta) - \mathfrak P_h(z, \eta)]$. The identity $\mathfrak P_h(z - \eta, \eta) - \mathfrak P_h(z, \eta) = -\int_0^1 \nabla_x \mathfrak P_h(z - s\eta, \eta) \cdot \eta\, \D s$ and \eqref{eq: P gradient} give
\begin{equation}
    \int_{\mathbb R^d} (1 + |z|)^6\, \bigl| \mathbb E\bigl[ \mathfrak P_h(z - \eta, \eta) - \mathfrak P_h(z, \eta) \bigr] \bigr|\, \D z \Le C\, \mathbb E\Bigl[ |\eta|\, (1 + |\eta|)^8 \bigl( |\eta|^3 + h |\eta| \bigr) \Bigr] \Le C h^2 .
    \label{eq: defect main weighted}
\end{equation}
The bounds \eqref{eq: defect main weighted} and \eqref{eq: defect remainder weighted} give \eqref{eq: target defect weighted}.

To prove \eqref{eq: target defect}, let $\psi$ have bounded derivatives as in Lemma~\ref{lem: target defect}. Since $\widebar{\mathcal P}_h^* \nu_h$ and $\nu_h$ are probability densities, $\nu_h(\widebar{\mathcal P}_h \psi - \psi)$ is the integral of $\psi(z) - \psi(0)$ against $(\widebar{\mathcal P}_h^* \nu_h)(z) - \nu_h(z)$ in \eqref{eq: defect formula}. Then $|\psi(z) - \psi(0)| \Le K |z|$, \eqref{eq: defect remainder weighted}, the substitution $x = z - \eta$ and the oddness of $\mathfrak P_h$ in $\eta$ give
\begin{equation}
    \biggl| \nu_h\bigl( \widebar{\mathcal P}_h \psi - \psi \bigr) - \int_{\mathbb R^d} \mathbb E\Bigl[ \mathfrak P_h(x, \eta)\, \bigl( \psi(x + \eta) - \psi(x - \eta) \bigr) \Bigr] \D x \biggr| \Le C K h^{\frac92} .
    \label{eq: defect tested}
\end{equation}

We next expand about $x$ the two factors $\mathfrak P_h(x, \eta)$ and $\psi(x + \eta) - \psi(x - \eta)$ of the integrand of \eqref{eq: defect tested}. For the factor $(\nu_h(x + \eta)\, \nu_h(x - \eta))^{1/2}$ of $\mathfrak P_h(x, \eta)$ in \eqref{eq: P}, we apply Taylor's formula at $x + \eta$ and $x - \eta$ for $V_h$ to the order $3$ and for $\Theta_h$ to the order $1$, with \eqref{eq: Vh bounds} and \eqref{eq: second target bounds}, and then Taylor's formula for the exponential function to the order $1$. The remainder of Taylor's formula for the exponential function carries the factor $\max\{\nu_h(x), (\nu_h(x + \eta)\, \nu_h(x - \eta))^{1/2}\} \Le C e^{-\frac m{64} |x|^2}$ by \eqref{eq: second target bounds} and \eqref{eq: midpoint weight bound}, so that, for $x, \eta \in \mathbb R^d$,
\begin{equation}
    \Bigl| \bigl( \nu_h(x + \eta)\, \nu_h(x - \eta) \bigr)^{\frac12} - \nu_h(x) \Bigl( 1 - \frac12\, \nabla^2 V_h(x) : \eta^{\otimes 2} \Bigr) \Bigr| \Le C \bigl( |\eta|^4 + h |\eta|^2 \bigr) \bigl( 1 + |\eta|^4 \bigr) e^{-\frac m{64} |x|^2} .
    \label{eq: midpoint weight}
\end{equation}
Taylor's formula about $x$ for $V_h$ to the order $6$, for $\Delta V_h$ to the order $4$ and for $\nabla^2 V_h : \nabla^2 V_h + \frac12\, \Delta^2 V_h$ to the order $2$ at $x + \eta$ and $x - \eta$ in \eqref{eq: Xi}, with \eqref{eq: second target correction}, gives
\begin{equation}
    \Xi_h(x, \eta) = \Xi_h^{(3)}(x, \eta) + \Xi_h^{(5)}(x, \eta) + \Xi_h^{(7)}(x, \eta) ,
    \label{eq: Xi expansion}
\end{equation}
where, with all derivatives evaluated at $x$ from here on in this proof, $\Xi_h^{(3)}$ and $\Xi_h^{(5)}$ are defined as follows, and \eqref{eq: Vh bounds} bounds the remainder $\Xi_h^{(7)}$:
\begin{equation}
\begin{aligned}
    \Xi_h^{(3)}(x, \eta) & := \frac16\, \nabla^3 V_h : \eta^{\otimes 3} - \frac h4\, \nabla \Delta V_h \cdot \eta , \\
    \Xi_h^{(5)}(x, \eta) & := \frac1{120}\, \nabla^5 V_h : \eta^{\otimes 5} - \frac h{24}\, \nabla^3 \Delta V_h : \eta^{\otimes 3} + \frac{h^2}{16}\, \nabla \Bigl( \nabla^2 V_h : \nabla^2 V_h + \frac12\, \Delta^2 V_h \Bigr) \cdot \eta , \\
    |\Xi_h^{(7)}(x, \eta)| & \Le C \bigl( |\eta|^7 + h |\eta|^5 + h^2 |\eta|^3 \bigr) .
\end{aligned}
    \label{eq: Xi parts}
\end{equation}
Taylor's formula for $\psi$ about $x$ to the order $3$ gives
\begin{equation}
    \psi(x + \eta) - \psi(x - \eta) = 2\, \nabla \psi(x) \cdot \eta + \frac13\, \nabla^3 \psi(x) : \eta^{\otimes 3} + \varrho_4^{\psi}(x, \eta) ,
    \label{eq: psi expansion}
\end{equation}
where, by the integral form of Taylor's remainder and the bound on $\nabla^4 \psi$, the remainder $\varrho_4^{\psi}$ satisfies
\begin{equation}
    \varrho_4^{\psi}(x, \eta) = \int_0^1 \frac{(1 - s)^3}{6} \bigl( \nabla^4 \psi(x + s\eta) - \nabla^4 \psi(x - s\eta) \bigr) : \eta^{\otimes 4}\, \D s , \qquad
    |\varrho_4^{\psi}(x, \eta)| \Le \frac K{12}\, |\eta|^4 .
    \label{eq: psi remainder}
\end{equation}

We insert \eqref{eq: Xi expansion} and \eqref{eq: psi expansion} into \eqref{eq: defect tested}, and, in the term with the product of $\Xi_h^{(3)} + \Xi_h^{(5)}$ and $2\, \nabla \psi \cdot \eta + \frac13\, \nabla^3 \psi : \eta^{\otimes 3}$, we replace $(\nu_h(x + \eta)\, \nu_h(x - \eta))^{1/2}$ by $\nu_h(x) (1 - \frac12\, \nabla^2 V_h(x) : \eta^{\otimes 2})$ from \eqref{eq: midpoint weight}. Since $\mathbb E|\eta|^b \Le C h^{b/2}$, we call a term of the product $(1 - \frac12\, \nabla^2 V_h : \eta^{\otimes 2}) (\Xi_h^{(3)} + \Xi_h^{(5)}) (2\, \nabla \psi \cdot \eta + \frac13\, \nabla^3 \psi : \eta^{\otimes 3})$ with the factor $h^a$ and $b$ factors of $\eta$ a term of order $h^{a + b/2}$. The term of order $h^2$ is $2\, \Xi_h^{(3)}\, (\nabla \psi \cdot \eta)$, and the terms of order $h^3$ are $\frac13\, \Xi_h^{(3)}\, (\nabla^3 \psi : \eta^{\otimes 3})$, $2\, \Xi_h^{(5)}\, (\nabla \psi \cdot \eta)$ and $-(\nabla^2 V_h : \eta^{\otimes 2})\, \Xi_h^{(3)}\, (\nabla \psi \cdot \eta)$. Counting the pairings of the factors of $\chi$ gives their expectations
\begin{equation}
\begin{gathered}
    2\, \mathbb E\bigl[ \Xi_h^{(3)}\, (\nabla \psi \cdot \eta) \bigr] = 0 , \qquad
    \frac13\, \mathbb E\bigl[ \Xi_h^{(3)}\, (\nabla^3 \psi : \eta^{\otimes 3}) \bigr] = \frac{h^3}{24}\, \nabla^3 \psi : \nabla^3 V_h , \\
    2\, \mathbb E\bigl[ \Xi_h^{(5)}\, (\nabla \psi \cdot \eta) \bigr] = \frac{h^3}{16}\, \nabla \bigl( \nabla^2 V_h : \nabla^2 V_h \bigr) \cdot \nabla \psi = \mathbb E\bigl[ (\nabla^2 V_h : \eta^{\otimes 2})\, \Xi_h^{(3)}\, (\nabla \psi \cdot \eta) \bigr] .
\end{gathered}
    \label{eq: defect pairings}
\end{equation}
By \eqref{eq: defect pairings}, the term of order $h^2$ has the expectation $0$, and the terms of order $h^3$ have the total expectation $\frac{h^3}{24}\, \nabla^3 \psi : \nabla^3 V_h$. By \eqref{eq: Vh bounds} and the bound $K$ on the derivatives of $\psi$, the terms of order $h^4$ and higher have expectations bounded by $C K h^4$, so that
\begin{equation}
    \biggl| \mathbb E\Bigl[ \Bigl( 1 - \frac12\, \nabla^2 V_h : \eta^{\otimes 2} \Bigr) \bigl( \Xi_h^{(3)} + \Xi_h^{(5)} \bigr) \Bigl( 2\, \nabla \psi \cdot \eta + \frac13\, \nabla^3 \psi : \eta^{\otimes 3} \Bigr) \Bigr] - \frac{h^3}{24}\, \nabla^3 \psi : \nabla^3 V_h \biggr| \Le C K h^4 , \quad x \in \mathbb R^d .
    \label{eq: defect main}
\end{equation}

It remains to bound the three remainders in the comparison of \eqref{eq: defect tested} with \eqref{eq: defect main}: $\mathcal R_1$ from the approximation of $(\nu_h(x + \eta)\, \nu_h(x - \eta))^{1/2}$, $\mathcal R_2$ from $\Xi_h^{(7)}$, and $\mathcal R_3$ from $\varrho_4^{\psi}$. The remainders are defined as
\begin{equation}
\begin{aligned}
    \mathcal R_1(x, \eta) & := \Lambda_h(x) \Bigl( \bigl( \nu_h(x + \eta)\, \nu_h(x - \eta) \bigr)^{\frac12} - \nu_h(x) \Bigl( 1 - \frac12\, \nabla^2 V_h : \eta^{\otimes 2} \Bigr) \Bigr) \\
    & \quad \times \bigl( \Xi_h^{(3)} + \Xi_h^{(5)} \bigr) \Bigl( 2\, \nabla \psi \cdot \eta + \frac13\, \nabla^3 \psi : \eta^{\otimes 3} \Bigr) , \\
    \mathcal R_2(x, \eta) & := \Lambda_h(x) \bigl( \nu_h(x + \eta)\, \nu_h(x - \eta) \bigr)^{\frac12}\, \Xi_h^{(7)}(x, \eta) \Bigl( 2\, \nabla \psi \cdot \eta + \frac13\, \nabla^3 \psi : \eta^{\otimes 3} \Bigr) , \\
    \mathcal R_3(x, \eta) & := \mathfrak P_h(x, \eta)\, \varrho_4^{\psi}(x, \eta) .
\end{aligned}
    \label{eq: defect remainders}
\end{equation}
Inserting these three approximations into $\mathfrak P_h(x, \eta)\, (\psi(x + \eta) - \psi(x - \eta))$ gives
\begin{equation}
\begin{aligned}
    & \mathfrak P_h(x, \eta)\, \bigl( \psi(x + \eta) - \psi(x - \eta) \bigr) - \mathcal R_1(x, \eta) - \mathcal R_2(x, \eta) - \mathcal R_3(x, \eta) \\
    & \quad = \Lambda_h(x)\, \nu_h(x) \Bigl( 1 - \frac12\, \nabla^2 V_h : \eta^{\otimes 2} \Bigr) \bigl( \Xi_h^{(3)} + \Xi_h^{(5)} \bigr) \Bigl( 2\, \nabla \psi \cdot \eta + \frac13\, \nabla^3 \psi : \eta^{\otimes 3} \Bigr) .
\end{aligned}
    \label{eq: defect split}
\end{equation}

For $\mathcal R_1$ and $\mathcal R_2$, \eqref{eq: Lambda bounds}, \eqref{eq: Xi parts} with \eqref{eq: Vh bounds}, the bound $K$ on the derivatives of $\psi$, \eqref{eq: midpoint weight} for $\mathcal R_1$ and \eqref{eq: midpoint weight bound} for $\mathcal R_2$ give, for $x, \eta \in \mathbb R^d$,
\begin{equation}
    |\mathcal R_1(x, \eta)| \Le C K (|\eta|^2 + h)^4 (1 + |\eta|^8)\, e^{-\frac m{64} |x|^2} , \qquad |\mathcal R_2(x, \eta)| \Le C K (|\eta|^2 + h)^4 (1 + |\eta|^2)\, e^{-\frac m{64} |x|^2} .
    \label{eq: R1 R2 bounds}
\end{equation}
Since $\mathbb E[(|\eta|^2 + h)^4 (1 + |\eta|^8)] \Le C h^4$, \eqref{eq: R1 R2 bounds} gives $\mathbb E|\mathcal R_1(x, \eta)| + \mathbb E|\mathcal R_2(x, \eta)| \Le C K h^4 e^{-\frac m{64} |x|^2}$. By \eqref{eq: psi remainder},
\begin{equation*}
    \int_{\mathbb R^d} \mathbb E\bigl[ \mathcal R_3(x, \eta) \bigr] \D x = \int_0^1 \frac{(1 - s)^3}{6}\, \mathbb E\Bigl[ \int_{\mathbb R^d} \mathfrak P_h(x, \eta) \bigl( \nabla^4 \psi(x + s\eta) - \nabla^4 \psi(x - s\eta) \bigr) : \eta^{\otimes 4}\, \D x \Bigr] \D s ,
\end{equation*}
and, for $s \in [0, 1]$, the substitutions $x = z \mp s\eta$ give
\begin{equation*}
    \int_{\mathbb R^d} \mathfrak P_h(x, \eta) \bigl( \nabla^4 \psi(x + s\eta) - \nabla^4 \psi(x - s\eta) \bigr) : \eta^{\otimes 4}\, \D x = \int_{\mathbb R^d} \bigl( \mathfrak P_h(z - s\eta, \eta) - \mathfrak P_h(z + s\eta, \eta) \bigr)\, \nabla^4 \psi(z) : \eta^{\otimes 4}\, \D z .
\end{equation*}
The identity $\mathfrak P_h(z - s\eta, \eta) - \mathfrak P_h(z + s\eta, \eta) = -\int_{-s}^{s} \nabla_x \mathfrak P_h(z + r\eta, \eta) \cdot \eta\, \D r$ and \eqref{eq: P gradient} then give
\begin{equation*}
    \Bigl| \int_{\mathbb R^d} \mathfrak P_h(x, \eta) \bigl( \nabla^4 \psi(x + s\eta) - \nabla^4 \psi(x - s\eta) \bigr) : \eta^{\otimes 4}\, \D x \Bigr| \Le C K |\eta|^5 (1 + |\eta|)^2 \bigl( |\eta|^3 + h |\eta| \bigr) ,
\end{equation*}
and $\mathbb E\big[|\eta|^5 (1 + |\eta|)^2 (|\eta|^3 + h |\eta|)\big] \Le C h^4$. Hence
\begin{equation}
    \Bigl| \int_{\mathbb R^d} \mathbb E\bigl[ \mathcal R_1(x, \eta) \bigr] \D x \Bigr| + \Bigl| \int_{\mathbb R^d} \mathbb E\bigl[ \mathcal R_2(x, \eta) \bigr] \D x \Bigr| + \Bigl| \int_{\mathbb R^d} \mathbb E\bigl[ \mathcal R_3(x, \eta) \bigr] \D x \Bigr| \Le C K h^4 .
    \label{eq: defect remainder bounds}
\end{equation}
Combining \eqref{eq: defect tested}, \eqref{eq: defect split}, \eqref{eq: defect main} and the remainder estimates \eqref{eq: defect remainder bounds} gives
\begin{equation}
    \Bigl| \nu_h\bigl( \widebar{\mathcal P}_h \psi - \psi \bigr) - \frac{h^3}{24} \int_{\mathbb R^d} \Lambda_h(x)\, \nu_h(x)\, \nabla^3 \psi(x) : \nabla^3 V_h(x)\, \D x \Bigr| \Le C K h^4 .
    \label{eq: defect collected}
\end{equation}

Finally, we pass from \eqref{eq: defect collected} to \eqref{eq: target defect}. By \eqref{eq: Lambda bounds}, $\norm{\nabla^3 V_h(x) - \nabla^3 U(x)} \Le C h (1 + |x|)$ from \eqref{eq: Vh bounds}, the moments of $\nu_h$ from \eqref{eq: second target bounds} and $\int_{\mathbb R^d} |\nu_h(x) - \pi(x)|\, \D x \Le C h$ from \eqref{eq: target expansion},
\begin{equation*}
    \Bigl| \int_{\mathbb R^d} \Lambda_h(x)\, \nu_h(x)\, \nabla^3 \psi(x) : \nabla^3 V_h(x)\, \D x - \pi\bigl( \nabla^3 \psi : \nabla^3 U \bigr) \Bigr| \Le C K h .
\end{equation*}
This bound and \eqref{eq: defect collected} give \eqref{eq: target defect}.
\end{proof}

\subsection{Proof of Theorem~\ref{thm: bias}}
\label{app: bias proof}

\begin{proof}[Proof of Theorem~\ref{thm: bias}]
Let $h \in (0,h_0]$ and $P \Ge 2$. Lemma~\ref{lem: invariant} gives the unique invariant distribution $\mu_h$ of NC-SGLM, with $\mu_h(|y|^{12}) \Le C$. By \eqref{eq: numerical invariant} and \eqref{eq: modified test function}, $\pi_h(f) = \mu_h(\tilde f_h)$ and $\widebar\pi_h(f) = \widebar\mu_h(\tilde f_h)$.

We split the bias $\pi_h(f) - \pi(f)$ into the bias $\widebar\pi_h(f) - \pi(f)$ of the LM discretization and the error $\pi_h(f) - \widebar\pi_h(f)$ of the random batch, and show
\begin{equation}
    \Bigl| \widebar\pi_h(f) - \pi(f) - \frac{h^2}{24}\, \pi\bigl( \nabla^3 \phi_0 : \nabla^3 U \bigr) \Bigr| \Le C L h^3
    \label{eq: lm part}
\end{equation}
and
\begin{equation}
    \bigl| \pi_h(f) - \widebar\pi_h(f) \bigr| \Le C L\, \frac{h^2}{P} ,
    \label{eq: batch part}
\end{equation}
which together give \eqref{eq: bias}. Both proofs use a solution of the discrete Poisson equation \eqref{eq: lm discrete poisson} of LM, constructed with Lemma~\ref{lem: lm ergodicity}.

We first solve the discrete Poisson equation of LM with the right side $h (\tilde f_h - \widebar\mu_h(\tilde f_h))$, starting from the modified discrete Poisson solution $\tilde\phi_h$ of \eqref{eq: modified poisson}. Let
\begin{equation}
    \tilde F^\star := \tilde\phi_h - \widebar{\mathcal P}_h \tilde\phi_h - h \bigl( \tilde f_h - \tilde\pi_h(\tilde f_h) \bigr) .
    \label{eq: tilde F star}
\end{equation}
For the initial state $Y_0 = y$, \eqref{eq: modified poisson}, \eqref{eq: one step operators} and \eqref{eq: modified semigroup} give
\begin{equation*}
    \tilde F^\star(y) = \bigl( e^{h \tilde{\mathcal L}_h} \tilde\phi_h \bigr)(y) - (\widebar{\mathcal P}_h \tilde\phi_h)(y) = \mathbb E\bigl[ \tilde\phi_h(\tilde Y_0(h)) - \tilde\phi_h(Y_0 + \widebar D_0) \bigr] .
\end{equation*}
Hence $-\tilde F^\star(y)$ is the local weak error of one step of LM against the modified dynamics. By \eqref{eq: modified class bounds}, Lemma~\ref{lem: local} with $g = \nabla U$, $G = \tilde\phi_h$ and $k = 0$ gives, for the norm $\norm{\cdot}_{\mathrm w}$ of \eqref{eq: weighted norm},
\begin{equation}
    |\tilde F^\star(y)| \Le C L h^3 (1 + |y|)^6 , \qquad \norm{\tilde F^\star}_{\mathrm w} \Le C L h^3 , \qquad y \in \mathbb R^d .
    \label{eq: F bound}
\end{equation}
By \eqref{eq: F bound}, Lemma~\ref{lem: lm ergodicity} with $F = \tilde F^\star$ gives a solution $\tilde\Phi_h^\star$ with
\begin{equation}
    |\tilde\Phi_h^\star(y)| \Le C L h^2 (1 + |y|^6) , \qquad \tilde\Phi_h^\star - \widebar{\mathcal P}_h \tilde\Phi_h^\star = \tilde F^\star - \widebar\mu_h(\tilde F^\star) , \qquad y \in \mathbb R^d .
    \label{eq: Phi}
\end{equation}
Integrating \eqref{eq: tilde F star} against the invariant distribution $\widebar\mu_h$ of LM gives
\begin{equation}
    \widebar\mu_h(\tilde F^\star) - h\, \tilde\pi_h(\tilde f_h) = -h\, \widebar\mu_h(\tilde f_h) ,
    \label{eq: F mean}
\end{equation}
so that \eqref{eq: tilde F star}, \eqref{eq: Phi} and \eqref{eq: F mean} give
\begin{equation}
    (\tilde\phi_h - \tilde\Phi_h^\star) - \widebar{\mathcal P}_h (\tilde\phi_h - \tilde\Phi_h^\star) = h \bigl( \tilde f_h - \widebar\mu_h(\tilde f_h) \bigr) .
    \label{eq: Phi poisson}
\end{equation}

We then compare $\tilde\phi_h$ with the solution $\phi_0$ in \eqref{eq: poisson solution} of the Poisson equation \eqref{eq: poisson}, which satisfies \eqref{eq: phi0 bounds} by Lemma~\ref{lem: regular}. For the initial state $Y_0 = y$, the symmetry of $\chi_0$, Taylor's formula for $\nabla U$ about $y$ to the order $1$ and \eqref{eq: lm step bound} give, for the LM step $\widebar D_0$,
\begin{equation}
\begin{gathered}
    \bigl| \mathbb E[\widebar D_0] + h\, \nabla U(y) \bigr| \Le C h^2 , \qquad
    \bigl\| \mathbb E\bigl[ (\widebar D_0)^{\otimes 2} \bigr] - 2h I_d \bigr\| \Le C h^2 (1 + |y|)^2 , \\
    \bigl\| \mathbb E\bigl[ (\widebar D_0)^{\otimes 3} \bigr] \bigr\| \Le C h^2 (1 + |y|)^3 , \qquad
    \mathbb E|\widebar D_0|^4 \Le C h^2 (1 + |y|)^4 .
\end{gathered}
    \label{eq: lm step moments}
\end{equation}
By \eqref{eq: phi0 bounds} and \eqref{eq: lm step moments}, Taylor's formula for $\phi_0$ about $y$ to the order $3$ gives
\begin{equation}
    \bigl| (\widebar{\mathcal P}_h \phi_0)(y) - \phi_0(y) - h\, (\mathcal L \phi_0)(y) \bigr| \Le C L h^2 (1 + |y|)^4 .
    \label{eq: phi0 one step}
\end{equation}

By \eqref{eq: tilde F star} and the Poisson equation \eqref{eq: poisson},
\begin{equation}
    (\tilde\phi_h - \phi_0) - \widebar{\mathcal P}_h (\tilde\phi_h - \phi_0) - h \bigl( \pi(f) - \tilde\pi_h(\tilde f_h) \bigr) = \tilde F^\star + \bigl( \widebar{\mathcal P}_h \phi_0 - \phi_0 - h\, \mathcal L \phi_0 \bigr) + h (\tilde f_h - f) .
    \label{eq: difference defect}
\end{equation}
By \eqref{eq: F bound}, \eqref{eq: phi0 one step} and $|\tilde f_h - f| \Le \frac{dLh}4$ from \eqref{eq: f bounds}, the right side $F^\star$ of \eqref{eq: difference defect} satisfies $\norm{F^\star}_{\mathrm w} \Le C L h^2$. Lemma~\ref{lem: lm ergodicity} with $F = F^\star$ gives a solution $\Phi_h^\star$ with
\begin{equation}
    |\Phi_h^\star(y)| \Le C L h (1 + |y|^6) , \qquad \Phi_h^\star - \widebar{\mathcal P}_h \Phi_h^\star = F^\star - \widebar\mu_h(F^\star) , \qquad y \in \mathbb R^d .
    \label{eq: Phi0}
\end{equation}
Integrating \eqref{eq: difference defect} against $\widebar\mu_h$ shows that the constant $h(\pi(f) - \tilde\pi_h(\tilde f_h))$ equals $-\widebar\mu_h(F^\star)$. Hence, by \eqref{eq: difference defect} and \eqref{eq: Phi0}, $\tilde\phi_h - \phi_0 - \Phi_h^\star$ is invariant under $\widebar{\mathcal P}_h$. Since $\tilde\phi_h$ and $\phi_0$ have bounded gradients, \eqref{eq: Phi0} gives $\norm{\tilde\phi_h - \phi_0 - \Phi_h^\star}_{\mathrm w} < \infty$, and \eqref{eq: lm ergodicity} as $n \to \infty$ shows that $\tilde\phi_h - \phi_0 - \Phi_h^\star$ is a constant $c_h \in \mathbb R$, that is,
\begin{equation}
    \tilde\phi_h - \phi_0 = \Phi_h^\star + c_h .
    \label{eq: solutions difference}
\end{equation}

To prove \eqref{eq: lm part}, we compare $\widebar\mu_h(\tilde f_h)$ with $\nu_h(\tilde f_h)$ by Lemma~\ref{lem: target defect} and $\nu_h(\tilde f_h)$ with $\pi(f)$ by Lemma~\ref{lem: target shift}, and then replace $\tilde\phi_h$ by $\phi_0$ in the resulting coefficient of $h^2$. Integrating \eqref{eq: Phi poisson} against $\nu_h$ gives
\begin{equation}
    \widebar\mu_h(\tilde f_h) - \nu_h(\tilde f_h) = \frac1h\, \nu_h\bigl( \widebar{\mathcal P}_h \tilde\phi_h - \tilde\phi_h \bigr) - \frac1h \int_{\mathbb R^d} \bigl( (\widebar{\mathcal P}_h^* \nu_h)(x) - \nu_h(x) \bigr)\, \tilde\Phi_h^\star(x)\, \D x .
    \label{eq: lm nu identity}
\end{equation}
Since $\nu_h(\tilde f_h) = (\nu_h * \mathcal N(0, \frac h2 I_d))(f)$ and $|f(x) - f(0)| \Le L|x|$, Lemma~\ref{lem: target shift} gives $|\nu_h(\tilde f_h) - \pi(f)| \Le C L h^3$. By \eqref{eq: modified class bounds}, $\tilde\phi_h$ satisfies the hypothesis of Lemma~\ref{lem: target defect} with $K = C L$. The bounds \eqref{eq: target defect} with $\psi = \tilde\phi_h$ and \eqref{eq: target defect weighted}, the bound on $\tilde\Phi_h^\star$ in \eqref{eq: Phi} and the bound on $\nu_h(\tilde f_h) - \pi(f)$ turn \eqref{eq: lm nu identity} into
\begin{equation}
    \Bigl| \widebar\pi_h(f) - \pi(f) - \frac{h^2}{24}\, \pi\bigl( \nabla^3 \tilde\phi_h : \nabla^3 U \bigr) \Bigr| \Le C L h^3 .
    \label{eq: lm part tilde}
\end{equation}

To replace $\tilde\phi_h$ by $\phi_0$ in the coefficient $\pi(\nabla^3 \tilde\phi_h : \nabla^3 U)$, we write $\pi(\nabla^3 \psi : \nabla^3 U)$ as $\pi(W_3\, \psi)$ for $\psi = \tilde\phi_h$ and $\psi = \phi_0$, where $W_3$ is defined as
\begin{equation}
    W_3 := -e^{U} \sum_{i,j,k=1}^d \partial_i \partial_j \partial_k \bigl( e^{-U}\, \partial_i \partial_j \partial_k U \bigr) .
    \label{eq: W3}
\end{equation}
Since $e^{U} \partial_i (e^{-U}\, \cdot\,) = \partial_i - \partial_i U$, the function $W_3$ in \eqref{eq: W3} is a polynomial of degree at most $3$ in $\nabla U$ with coefficients formed by the derivatives of $U$ of orders $2$ to $6$. Hence \eqref{eq: U bounds} gives
\begin{equation}
    |W_3(x)| \Le C (1 + |x|)^3 , \qquad x \in \mathbb R^d .
    \label{eq: W3 growth}
\end{equation}
Let $\psi \in C^3(\mathbb R^d)$ have derivatives of orders $0$ to $3$ that grow at most polynomially. Since $\pi(x) \Le C e^{-m|x|^2/8}$ \citep[Lemma~11]{ye2026sglm}, integrating by parts $3$ times in $\int_{\mathbb R^d} \psi\, W_3\, e^{-U}\, \D x$ gives
\begin{equation}
    \pi(W_3\, \psi) = \pi\bigl( \nabla^3 \psi : \nabla^3 U \bigr) .
    \label{eq: W3 ibp}
\end{equation}
In particular, $\pi(W_3) = 0$, so that \eqref{eq: solutions difference} and \eqref{eq: W3 ibp} with $\psi = \tilde\phi_h$ and $\psi = \phi_0$ give
\begin{equation}
    \pi\bigl( \nabla^3 \tilde\phi_h : \nabla^3 U \bigr) - \pi\bigl( \nabla^3 \phi_0 : \nabla^3 U \bigr) = \pi\bigl( W_3\, (\tilde\phi_h - \phi_0) \bigr) = \pi\bigl( W_3\, \Phi_h^\star \bigr) .
    \label{eq: coefficient difference}
\end{equation}
By \eqref{eq: Phi0} and \eqref{eq: W3 growth}, $|\pi(W_3\, \Phi_h^\star)| \Le C L h$. Hence \eqref{eq: coefficient difference} and \eqref{eq: lm part tilde} give \eqref{eq: lm part}.

To prove \eqref{eq: batch part}, we first check the hypothesis of Lemma~\ref{lem: one step comparison} with $K = C L$ for the solution $\tilde\phi_h - \tilde\Phi_h^\star$ of \eqref{eq: Phi poisson}. By \eqref{eq: U bounds}, the state $y + \widebar D_0$ after the LM step from the initial state $Y_0 = y$ satisfies $\norm{\nabla_y^j (y + \widebar D_0)} \Le C$ for $j = 1, 2, 3$. Then \eqref{eq: modified class bounds}, \eqref{eq: f bounds} and the chain rule under the expectation in \eqref{eq: one step operators} give
\begin{equation}
    \norm{\nabla^j (\widebar{\mathcal P}_h \tilde\phi_h)}_\infty + \norm{\nabla^j \tilde F^\star}_\infty \Le C L , \qquad j = 2, 3 .
    \label{eq: F derivatives}
\end{equation}
By \eqref{eq: Phi}, $\tilde\Phi_h^\star = \tilde F^\star - \widebar\mu_h(\tilde F^\star) + \widebar{\mathcal P}_h \tilde\Phi_h^\star$ and $\norm{\tilde\Phi_h^\star}_{\mathrm w} \Le C L h^2$. Lemma~\ref{lem: lm semigroup} with $F = \tilde\Phi_h^\star$ and \eqref{eq: F derivatives} then give $\tilde\Phi_h^\star \in C^3(\mathbb R^d)$ and, for $j = 2, 3$,
\begin{equation*}
    \bigl\| \nabla^j (\tilde\phi_h - \tilde\Phi_h^\star)(y) \bigr\| \Le \norm{\nabla^j \tilde\phi_h}_\infty + \norm{\nabla^j \tilde F^\star}_\infty + \norm{\nabla^j (\widebar{\mathcal P}_h \tilde\Phi_h^\star)(y)} \Le C L + C L h^{2 - \frac j2} (1 + |y|)^6 \Le C L (1 + |y|)^6 .
\end{equation*}
Integrating \eqref{eq: Phi poisson} against the invariant distribution $\mu_h$ and applying Lemma~\ref{lem: one step comparison} with $G = \tilde\phi_h - \tilde\Phi_h^\star$ give
\begin{equation*}
    h\, \bigl| \mu_h(\tilde f_h) - \widebar\mu_h(\tilde f_h) \bigr| = \Bigl| \mu_h\Bigl( \mathcal P_h (\tilde\phi_h - \tilde\Phi_h^\star) - \widebar{\mathcal P}_h (\tilde\phi_h - \tilde\Phi_h^\star) \Bigr) \Bigr| \Le C L\, \frac{h^3}{P}\, \mu_h\bigl( (1 + |y|)^{10} \bigr) \Le C L\, \frac{h^3}{P} .
\end{equation*}
Dividing by $h$ gives \eqref{eq: batch part}.
\end{proof}

\section{Proof of Theorem~\ref{thm: capping}: capping probability}
\label{app: capping}

The proof bounds the largest eigenvalue of $\hat{\mathcal C}_P(x;\bm\xi)$ by a sum of $P$ independent terms, bounds the probability of \eqref{eq: capping condition} at a fixed $x$ through the moments of this sum, and integrates the result against $\pi$.

\begin{proof}[Proof of Theorem~\ref{thm: capping}]
Fix $x \in \mathbb R^d$. Since $\hat{\mathcal C}_P(x;\bm\xi)$ is positive semidefinite and $\hat g_P(x;\bm\xi)$ minimizes $v \mapsto \sum_{p=1}^P |g(x;\xi^{(p)}) - v|^2$, \eqref{eq: covariance approximation} gives
\begin{equation}
    \lambda_{\max}\bigl( \hat{\mathcal C}_P(x;\bm\xi) \bigr) \Le \frac1{P(P-1)} \sum_{p=1}^P |g(x;\xi^{(p)}) - \nabla U(x)|^2 ,
    \label{eq: capping trace}
\end{equation}
where each term of the sum has the mean $\mathrm{Tr}[\mathcal C(x)] \Le M^2 (1 + |x|)^2$ by \eqref{eq: covariance trace}.

To prove \eqref{eq: capping probability}, we first consider $x$ with $\mathrm{Tr}[\mathcal C(x)] \Le (P-1)/h$. By \eqref{eq: capping trace}, $\lambda_{\max}(\hat{\mathcal C}_P(x;\bm\xi)) > \frac2h$ implies
\begin{equation*}
    \sum_{p=1}^P \Bigl( |g(x;\xi^{(p)}) - \nabla U(x)|^2 - \mathrm{Tr}[\mathcal C(x)] \Bigr) > \frac{2P(P-1)}h - P\, \mathrm{Tr}[\mathcal C(x)] \Ge \frac{P(P-1)}h .
\end{equation*}
The $P$ terms are independent with mean $0$, and \eqref{eq: g bounds}, \eqref{eq: U bounds} and the Marcinkiewicz--Zygmund inequality give
\begin{equation*}
    \mathbb E_{\bm\xi}\biggl[ \Bigl| \sum_{p=1}^P \Bigl( |g(x;\xi^{(p)}) - \nabla U(x)|^2 - \mathrm{Tr}[\mathcal C(x)] \Bigr) \Bigr|^{12} \biggr] \Le C P^6 (1 + |x|)^{24} ,
\end{equation*}
and Markov's inequality gives
\begin{equation*}
    \mathbb P_{\bm\xi}\biggl( \lambda_{\max}\bigl( \hat{\mathcal C}_P(x;\bm\xi) \bigr) > \frac2h \biggr) \Le \Bigl( \frac{h}{P(P-1)} \Bigr)^{12} C P^6 (1 + |x|)^{24} = C \biggl( \frac{h}{\sqrt P\, (P-1)} \biggr)^{12} (1 + |x|)^{24} .
\end{equation*}
If instead $\mathrm{Tr}[\mathcal C(x)] > (P-1)/h$, then $M^2 h (1 + |x|)^2/(P-1) > 1$, so that, with $h \Le 1$ and $P \Le 2(P-1)$,
\begin{equation*}
    \mathbb P_{\bm\xi}\biggl( \lambda_{\max}\bigl( \hat{\mathcal C}_P(x;\bm\xi) \bigr) > \frac2h \biggr) \Le \biggl( \frac{M^2 h (1 + |x|)^2}{P-1} \biggr)^{18} \Le C \biggl( \frac{h}{\sqrt P\, (P-1)} \biggr)^{12} (1 + |x|)^{36} .
\end{equation*}
In both cases,
\begin{equation*}
    \mathbb P_{\bm\xi}\biggl( \lambda_{\max}\bigl( \hat{\mathcal C}_P(x;\bm\xi) \bigr) > \frac2h \biggr) \Le C \biggl( \frac{h}{\sqrt P\, (P-1)} \biggr)^{12} (1 + |x|)^{36} ,
\end{equation*}
and integrating against $\pi$, whose moments are bounded \citep[Lemma~11]{ye2026sglm}, gives \eqref{eq: capping probability}.
\end{proof}

\section{Proof of Theorem~\ref{thm: gaussian bias}: explicit coefficient under Gaussian noise}
\label{app: gaussian}

The proof of Theorem~\ref{thm: gaussian bias} refines the proof of Theorem~\ref{thm: bias} under Assumption~\ref{ass: gaussian}. The bound \eqref{eq: lm part} already gives the LM coefficient $\mathsf K^{\mathrm{LM}}(f)$, and it remains to refine \eqref{eq: batch part} to $|\pi_h(f) - \widebar\pi_h(f) - \frac{h^2}P\, \mathsf K^{\mathrm{SG}}(f)| \Le C L h^{5/2}/P$. Appendix~\ref{app: gaussian setting} checks that Theorem~\ref{thm: bias}, its proof and the lemmas of Appendices~\ref{app: tools} and~\ref{app: bias} apply under Assumption~\ref{ass: gaussian}, Appendix~\ref{app: gaussian one step} expands one step of NC-SGLM against one step of LM to the order $h^3$, and Appendix~\ref{app: gaussian proof} compares $\mu_h$ with $\pi$ and combines these results. Throughout this appendix, the noise corrector $\mathcal S_h$ satisfies the polynomial bound \eqref{eq: corrector conditions} and the additional polynomial bound \eqref{eq: corrector square}, and $h_0$ satisfies the conditions of Appendix~\ref{app: bias}.

\subsection{Setting under Gaussian noise}
\label{app: gaussian setting}

This subsection writes the batch gradient and the batch approximation in terms of the mean of the batch and a matrix independent of this mean, and bounds the moments of the mean, of the batch approximation and of the difference between the noise factor and $I_d$. It then bounds the derivatives of the covariance $\mathcal C$ and checks that Assumption~\ref{ass: g} holds under Assumption~\ref{ass: gaussian}.

Under Assumption~\ref{ass: gaussian}, the batch gradient \eqref{eq: batch gradient} and the batch approximation \eqref{eq: covariance approximation} depend on a batch $\bm\xi = (\xi^{(1)}, \dots, \xi^{(P)})$ of $P$ independent vectors drawn from $\mathcal N(0, I_d)$ through its mean $\hat\xi$ and the matrix $\hat\Sigma$,
\begin{equation}
    \hat\xi := \frac1P \sum_{p=1}^P \xi^{(p)} , \qquad
    \hat\Sigma := \frac1{P-1} \sum_{p=1}^P \bigl( \xi^{(p)} - \hat\xi \bigr)^{\otimes 2} ,
    \label{eq: batch statistics}
\end{equation}
since \eqref{eq: gaussian noise} gives
\begin{equation}
    \hat g_P(x;\bm\xi) = \nabla U(x) + \eta(x)\, \hat\xi , \qquad
    \hat{\mathcal C}_P(x;\bm\xi) = \frac1P\, \eta(x)\, \hat\Sigma\, \eta(x)^\top , \qquad x \in \mathbb R^d .
    \label{eq: gaussian batch}
\end{equation}
The vectors $\hat\xi$ and $\xi^{(p)} - \hat\xi$, $p = 1, \dots, P$, form a Gaussian vector, and $\mathbb E[\hat\xi\, (\xi^{(p)} - \hat\xi)^\top] = 0$ for every $p$, so $\hat\xi$ and $\hat\Sigma$ are independent. Since $\hat\xi \sim \mathcal N(0, \frac1P I_d)$,
\begin{equation}
    \mathbb E\bigl[ \hat\xi \bigr] = 0 , \qquad
    \mathbb E\bigl[ \hat\xi^{\otimes 3} \bigr] = 0 , \qquad
    \mathbb E\bigl[ |\hat\xi|^q \bigr] \Le \frac C{P^{\frac q2}} , \quad 1 \Le q \Le 12 .
    \label{eq: batch mean moments}
\end{equation}
Since $\hat\Sigma$ is positive semidefinite and $\sum_{p=1}^P |\xi^{(p)} - \hat\xi|^2 \Le \sum_{p=1}^P |\xi^{(p)}|^2$, Jensen's inequality and $P \Le 2(P-1)$ give $\mathbb E[\norm{\hat\Sigma}^r] \Le \mathbb E[\mathrm{Tr}[\hat\Sigma]^r] \Le 2^r\, \mathbb E[|\xi^{(1)}|^{2r}] \Le C$ for $1 \Le r \Le 12$. Hence \eqref{eq: gaussian batch}, \eqref{eq: eta bounds} and \eqref{eq: factor bounds} give, for every $x \in \mathbb R^d$ and $1 \Le r \Le 12$,
\begin{equation}
    \mathbb E\bigl[ \norm{\hat{\mathcal C}_P(x;\bm\xi)}^r \bigr] + h^{-r}\, \mathbb E\Bigl[ \Bigl\| \mathcal S_h\bigl( \hat{\mathcal C}_P(x;\bm\xi) \bigr) - I_d \Bigr\|^r \Bigr] \Le \frac C{P^r} .
    \label{eq: gaussian factor}
\end{equation}
Since $\mathcal C = \eta\, \eta^\top$ under Assumption~\ref{ass: gaussian}, the Leibniz rule and \eqref{eq: eta bounds} give
\begin{equation}
    \max_{0 \Le i \Le 4}\, \norm{\nabla^i \mathcal C(x)} \Le 16 M^2 , \qquad x \in \mathbb R^d .
    \label{eq: covariance derivatives}
\end{equation}
Assumption~\ref{ass: g} holds with $M$ replaced, here and in Assumption~\ref{ass: U}, by a larger constant depending only on $M$ and $d$: by \eqref{eq: U bounds} and \eqref{eq: eta bounds}, $|g(x;\xi)| \Le M (1 + |x|) + M |\xi|$ and $\norm{\nabla g(x;\xi)} \Le M + M |\xi|$, the moments of $|\xi|$ of orders up to $24$ depend only on $d$, and $\norm{\Delta \mathcal C(x)} \Le 16 d M^2$ by \eqref{eq: covariance derivatives}. Hence Theorem~\ref{thm: bias}, its proof and the lemmas of Appendices~\ref{app: tools} and~\ref{app: bias} apply under Assumptions~\ref{ass: U}, \ref{ass: f} and \ref{ass: gaussian}.

\subsection{Expansion of one step of NC-SGLM against one step of LM}
\label{app: gaussian one step}

Lemma~\ref{lem: gaussian one step} below refines the bound \eqref{eq: one step comparison} on $\mathcal P_h G - \widebar{\mathcal P}_h G$ and expresses the term of order $h^3/P$ of this difference through the operator $\mathcal A$, defined for $G \in C^3(\mathbb R^d)$ as
\begin{equation}
    \mathcal A G := \frac18\, \Delta \mathcal C : \nabla^2 G + \frac12\, \nabla \mathcal C : \nabla^3 G + \frac14\, \nabla^2 G : \bigl( \mathcal C\, \nabla^2 U \bigr) ,
    \label{eq: operator A}
\end{equation}
where $\nabla \mathcal C : \nabla^3 G = \sum_{i,j,k=1}^d \partial_k \mathcal C_{ij}\, \partial_i \partial_j \partial_k G$.

\begin{lemma}
\label{lem: gaussian one step}
Under Assumptions~\ref{ass: U} and \ref{ass: gaussian}, let $h \in (0,h_0]$ and $P \Ge 2$, and let $K \Ge 0$ and $G \in C^4(\mathbb R^d)$ satisfy $\norm{\nabla^2 G(x)} + \norm{\nabla^3 G(x)} + \norm{\nabla^4 G(x)} \Le K (1 + |x|)^6$ for $x \in \mathbb R^d$. Then the one-step operators $\mathcal P_h$ and $\widebar{\mathcal P}_h$ of \eqref{eq: one step operators} and the operator $\mathcal A$ of \eqref{eq: operator A} satisfy
\begin{equation}
    \Bigl| (\mathcal P_h G)(y) - (\widebar{\mathcal P}_h G)(y) - \frac{h^3}P\, (\mathcal A G)(y) \Bigr| \Le C K\, \frac{h^{\frac72}}P\, (1 + |y|)^8 , \qquad y \in \mathbb R^d .
    \label{eq: gaussian one step}
\end{equation}
\end{lemma}

\begin{proof}[Proof of Lemma~\ref{lem: gaussian one step}]
Fix the initial state $Y_0 = y$, and let $\hat\xi$ and $\hat\Sigma$ be given by \eqref{eq: batch statistics} for the batch $\bm\xi_0$. Since $\chi_0$ is independent of $\bm\xi_0$ and $\hat\xi$ is independent of $\hat\Sigma$, the vectors $\chi_0$ and $\hat\xi$ and the matrix $\hat\Sigma$ are independent. By \eqref{eq: comparison difference} and \eqref{eq: gaussian batch}, the state after one step of NC-SGLM is $Y_1 = Y_0 + \widebar D_0 + \hat\zeta_0$ with
\begin{equation}
    \hat\zeta_0 = -h\, \eta(Z_0)\, \hat\xi + \zeta_0 ,
    \label{eq: gaussian difference}
\end{equation}
where $\zeta_0$ is the noise correction of \eqref{eq: step split}. By \eqref{eq: eta bounds}, \eqref{eq: batch mean moments} and \eqref{eq: gaussian factor}, for $1 \Le q \Le 12$,
\begin{equation}
    \mathbb E\bigl[ |h\, \eta(Z_0)\, \hat\xi|^q \bigr] \Le C\, \frac{h^q}{P^{\frac q2}} , \qquad
    \mathbb E\bigl[ |\zeta_0|^q \bigr] \Le C\, \frac{h^{\frac{3q}2}}{P^q} ,
    \label{eq: gaussian difference moments}
\end{equation}
and, by \eqref{eq: lm step bound} and $Z_0 - Y_0 = \sqrt{h/2}\, \chi_0$,
\begin{equation}
    |\widebar D_0| + |Z_0 - Y_0| \Le C h^{\frac12} (1 + |Y_0|) (1 + |\chi_0|) .
    \label{eq: gaussian lm step}
\end{equation}

Taylor's formula for $G$ about $Y_0 + \widebar D_0$ to the order $3$ gives
\begin{equation}
    G(Y_1) - G(Y_0 + \widebar D_0) = \sum_{i=1}^3 \frac1{i!}\, \nabla^i G(Y_0 + \widebar D_0) : \hat\zeta_0^{\otimes i} + \varrho_4^{Y_1} , \qquad
    |\varrho_4^{Y_1}| \Le \frac K{24} \bigl( 1 + |Y_0 + \widebar D_0| + |\hat\zeta_0| \bigr)^6\, |\hat\zeta_0|^4.
    \label{eq: gaussian taylor}
\end{equation}
The bounds \eqref{eq: gaussian difference moments} and \eqref{eq: gaussian lm step} and H\"older's inequality give $\mathbb E|\varrho_4^{Y_1}| \Le C K\, \frac{h^4}{P^2}\, (1 + |Y_0|)^6$. Inserting \eqref{eq: gaussian difference} into the terms of orders $1$ to $3$ of \eqref{eq: gaussian taylor} gives products of degrees $0$ to $3$ in $\hat\xi$, with coefficients that are functions of $\chi_0$ and $\hat\Sigma$. Since $\hat\xi$ is independent of $\chi_0$ and $\hat\Sigma$, the products of degrees $1$ and $3$ have mean $0$ by \eqref{eq: batch mean moments}. The product of degree $2$ from the term with $\nabla^2 G$ is $\mathcal T_1$ of \eqref{eq: comparison hessian terms}, so that \eqref{eq: comparison batch square} gives
\begin{equation}
    \frac12\, \mathbb E\bigl[ \nabla^2 G(Y_0 + \widebar D_0) : \bigl( h\, \eta(Z_0)\, \hat\xi \bigr)^{\otimes 2} \bigr] = \mathbb E[\mathcal T_1] = \frac{h^2}{2P}\, \mathbb E\bigl[ \nabla^2 G(Y_0 + \widebar D_0) : \mathcal C(Z_0) \bigr] .
    \label{eq: gaussian T1 mean}
\end{equation}
By the bound on $\nabla^3 G$, \eqref{eq: gaussian difference moments}, \eqref{eq: gaussian lm step} and H\"older's inequality, the products of degrees $2$ and $0$ from the term with $\nabla^3 G$ satisfy
\begin{equation}
    \Bigl| \mathbb E\Bigl[ \frac12\, \nabla^3 G(Y_0 + \widebar D_0)\bigl[ h\, \eta(Z_0)\, \hat\xi,\, h\, \eta(Z_0)\, \hat\xi,\, \zeta_0 \bigr] + \frac16\, \nabla^3 G(Y_0 + \widebar D_0) : \zeta_0^{\otimes 3} \Bigr] \Bigr| \Le C K\, \frac{h^{\frac72}}{P^2}\, (1 + |Y_0|)^6 .
    \label{eq: gaussian order three}
\end{equation}
Inserting the bound on $\mathbb E|\varrho_4^{Y_1}|$, \eqref{eq: gaussian T1 mean} and \eqref{eq: gaussian order three} into \eqref{eq: gaussian taylor} gives
\begin{equation}
\begin{aligned}
    & \Bigl| \mathbb E\Bigl[ G(Y_1) - G(Y_0 + \widebar D_0) - \nabla G(Y_0 + \widebar D_0) \cdot \zeta_0 \\
    & \quad - \frac12\, \nabla^2 G(Y_0 + \widebar D_0) : \zeta_0^{\otimes 2} - \frac{h^2}{2P}\, \nabla^2 G(Y_0 + \widebar D_0) : \mathcal C(Z_0) \Bigr] \Bigr| \Le C K\, \frac{h^{\frac72}}{P^2}\, (1 + |Y_0|)^6 .
\end{aligned}
    \label{eq: gaussian taylor collected}
\end{equation}

We next estimate the means of the products with $\zeta_0$ in \eqref{eq: gaussian taylor collected}. For $\nabla G(Y_0 + \widebar D_0) \cdot \zeta_0$, \eqref{eq: factor bounds}, the mean in \eqref{eq: covariance approximation} and \eqref{eq: gaussian factor} with $r = 2$ give
\begin{equation}
    \Bigl\| \mathbb E\bigl[ \mathcal S_h\bigl( \hat{\mathcal C}_P(Y_0;\bm\xi_0) \bigr) \bigr] - I_d + \frac h{4P}\, \mathcal C(Y_0) \Bigr\| \Le C\, \frac{h^2}{P^2} ,
    \label{eq: gaussian factor mean}
\end{equation}
and the bounds on $\nabla^2 G$ and $\nabla^3 G$, \eqref{eq: U bounds} and \eqref{eq: gaussian lm step} give
\begin{equation}
    \Bigl\| \mathbb E\bigl[ \nabla^2 G(Y_0 + \widebar D_0)\, \nabla^2 U(Z_0) \bigr] - \nabla^2 G(Y_0)\, \nabla^2 U(Y_0) \Bigr\| \Le C K h^{\frac12} (1 + |Y_0|)^7 .
    \label{eq: gaussian hessian product}
\end{equation}
Inserting \eqref{eq: gaussian factor mean} and \eqref{eq: gaussian hessian product} into \eqref{eq: zeta gradient term}, with $\norm{\mathcal C(Y_0)} \Le 16 M^2$ of \eqref{eq: covariance derivatives}, gives
\begin{equation}
\begin{aligned}
    & \Bigl| \mathbb E\bigl[ \nabla G(Y_0 + \widebar D_0) \cdot \zeta_0 \bigr] - 2h\, \mathbb E\bigl[ \nabla^2 G(Y_0 + \widebar D_0) \bigr] : \Bigl( \mathbb E\bigl[ \mathcal S_h\bigl( \hat{\mathcal C}_P(Y_0;\bm\xi_0) \bigr) \bigr] - I_d \Bigr) \\
    & \quad - \frac{h^3}{4P}\, \nabla^2 G(Y_0) : \bigl( \mathcal C(Y_0)\, \nabla^2 U(Y_0) \bigr) \Bigr| \Le C K\, \frac{h^{\frac72}}P\, (1 + |Y_0|)^7 .
\end{aligned}
    \label{eq: gaussian zeta gradient}
\end{equation}
For $\frac12\, \nabla^2 G(Y_0 + \widebar D_0) : \zeta_0^{\otimes 2}$, since $\mathbb E[\chi_0^{\otimes 2}] = I_d$,
\begin{equation}
    \frac12\, \mathbb E\bigl[ \nabla^2 G(Y_0) : \zeta_0^{\otimes 2} \bigr] = h\, \nabla^2 G(Y_0) : \mathbb E\Bigl[ \Bigl( \mathcal S_h\bigl( \hat{\mathcal C}_P(Y_0;\bm\xi_0) \bigr) - I_d \Bigr)^2 \Bigr] .
    \label{eq: gaussian zeta identity}
\end{equation}
By the bound on $\nabla^3 G$, \eqref{eq: gaussian lm step} and \eqref{eq: gaussian factor}, replacing $\nabla^2 G(Y_0)$ by $\nabla^2 G(Y_0 + \widebar D_0)$ on the left side and by $\mathbb E[\nabla^2 G(Y_0 + \widebar D_0)]$ on the right side of \eqref{eq: gaussian zeta identity} gives
\begin{equation}
    \Bigl| \frac12\, \mathbb E\bigl[ \nabla^2 G(Y_0 + \widebar D_0) : \zeta_0^{\otimes 2} \bigr] - h\, \mathbb E\bigl[ \nabla^2 G(Y_0 + \widebar D_0) \bigr] : \mathbb E\Bigl[ \Bigl( \mathcal S_h\bigl( \hat{\mathcal C}_P(Y_0;\bm\xi_0) \bigr) - I_d \Bigr)^2 \Bigr] \Bigr| \Le C K\, \frac{h^{\frac72}}{P^2}\, (1 + |Y_0|)^7 .
    \label{eq: gaussian zeta square}
\end{equation}
The terms with the factor $\mathbb E[\nabla^2 G(Y_0 + \widebar D_0)]$ in \eqref{eq: gaussian zeta gradient} and \eqref{eq: gaussian zeta square} add up to
\begin{equation}
    h\, \mathbb E\bigl[ \nabla^2 G(Y_0 + \widebar D_0) \bigr] : \Bigl( \mathbb E\Bigl[ \mathcal S_h\bigl( \hat{\mathcal C}_P(Y_0;\bm\xi_0) \bigr)^2 \Bigr] - I_d \Bigr) .
    \label{eq: gaussian zeta sum}
\end{equation}
Since $\mathcal S_h\bigl( \hat{\mathcal C}_P(Y_0;\bm\xi_0) \bigr)$ has the eigenvectors of $\hat{\mathcal C}_P(Y_0;\bm\xi_0)$, the additional polynomial bound \eqref{eq: corrector square} at each eigenvalue of $\hat{\mathcal C}_P(Y_0;\bm\xi_0)$ gives
\begin{equation*}
    \Bigl\| \mathcal S_h\bigl( \hat{\mathcal C}_P(Y_0;\bm\xi_0) \bigr)^2 - I_d + \frac h2\, \hat{\mathcal C}_P(Y_0;\bm\xi_0) \Bigr\| \Le \frac{h^3}8\, \bigl\| \hat{\mathcal C}_P(Y_0;\bm\xi_0) \bigr\|^3 ,
\end{equation*}
and \eqref{eq: gaussian factor} with $r = 3$ and the mean in \eqref{eq: covariance approximation} give
\begin{equation}
    \Bigl\| \mathbb E\Bigl[ \mathcal S_h\bigl( \hat{\mathcal C}_P(Y_0;\bm\xi_0) \bigr)^2 \Bigr] - I_d + \frac h{2P}\, \mathcal C(Y_0) \Bigr\| \Le C\, \frac{h^3}{P^3} .
    \label{eq: gaussian factor square}
\end{equation}
Inserting \eqref{eq: gaussian zeta gradient}--\eqref{eq: gaussian factor square} into \eqref{eq: gaussian taylor collected} gives
\begin{equation}
\begin{aligned}
    & \Bigl| \mathbb E\bigl[ G(Y_1) - G(Y_0 + \widebar D_0) \bigr] - \frac{h^2}{2P}\, \mathbb E\Bigl[ \nabla^2 G(Y_0 + \widebar D_0) : \bigl( \mathcal C(Z_0) - \mathcal C(Y_0) \bigr) \Bigr] \\
    & \quad - \frac{h^3}{4P}\, \nabla^2 G(Y_0) : \bigl( \mathcal C(Y_0)\, \nabla^2 U(Y_0) \bigr) \Bigr| \Le C K\, \frac{h^{\frac72}}P\, (1 + |Y_0|)^7 .
\end{aligned}
    \label{eq: gaussian one step split}
\end{equation}

It remains to expand the mean with the factor $\mathcal C(Z_0) - \mathcal C(Y_0)$ in \eqref{eq: gaussian one step split}. With $Z_0 - Y_0 = \sqrt{h/2}\, \chi_0$, Taylor's formula for $\mathcal C$ about $Y_0$ to the order $2$ with \eqref{eq: covariance derivatives}, and for $\nabla^2 G$ to the order $1$ with the bound on $\nabla^4 G$, gives
\begin{equation}
\begin{gathered}
    \mathcal C(Z_0) - \mathcal C(Y_0) = \sqrt{\frac h2}\, \nabla \mathcal C(Y_0)[\chi_0] + \frac h4\, \nabla^2 \mathcal C(Y_0)[\chi_0, \chi_0] + \varrho_3^{\chi_0} , \qquad \norm{\varrho_3^{\chi_0}} \Le M^2 h^{\frac32}\, |\chi_0|^3 , \\
    \nabla^2 G(Y_0 + \widebar D_0) = \nabla^2 G(Y_0) + \nabla^3 G(Y_0)[\widebar D_0] + \varrho_2^{\chi_0} , \qquad \norm{\varrho_2^{\chi_0}} \Le \frac K2 \bigl( 1 + |Y_0| + |\widebar D_0| \bigr)^6\, |\widebar D_0|^2 .
\end{gathered}
    \label{eq: gaussian covariance taylor}
\end{equation}
In the expansion of $\nabla^2 G(Y_0 + \widebar D_0) : (\mathcal C(Z_0) - \mathcal C(Y_0))$ by \eqref{eq: gaussian covariance taylor}, the term with $\nabla^3 G(Y_0)[\widebar D_0]$ splits by $\widebar D_0 = \sqrt{2h}\, \chi_0 - h\, \nabla U(Z_0)$ of \eqref{eq: lm step}, and the bound on $\nabla^3 G$, \eqref{eq: U bounds}, \eqref{eq: covariance derivatives} and \eqref{eq: gaussian lm step} give
\begin{equation}
\begin{gathered}
    \Bigl| \mathbb E\Bigl[ h\, \nabla^3 G(Y_0)[\nabla U(Z_0)] : \bigl( \mathcal C(Z_0) - \mathcal C(Y_0) \bigr) \Bigr] \Bigr| \Le C K h^{\frac32} (1 + |Y_0|)^7 , \\
    \Bigl| \mathbb E\Bigl[ \sqrt{2h}\, \nabla^3 G(Y_0)[\chi_0] : \Bigl( \mathcal C(Z_0) - \mathcal C(Y_0) - \sqrt{\frac h2}\, \nabla \mathcal C(Y_0)[\chi_0] \Bigr) \Bigr] \Bigr| \Le C K h^{\frac32} (1 + |Y_0|)^6 .
\end{gathered}
    \label{eq: gaussian covariance contractions}
\end{equation}
Since $\mathbb E[\chi_0] = 0$ and $\mathbb E[\chi_0^{\otimes 2}] = I_d$, \eqref{eq: gaussian covariance taylor}, \eqref{eq: gaussian covariance contractions}, the bound on $\nabla^2 G$, \eqref{eq: covariance derivatives} and \eqref{eq: gaussian lm step} give
\begin{equation}
    \Bigl| \mathbb E\Bigl[ \nabla^2 G(Y_0 + \widebar D_0) : \bigl( \mathcal C(Z_0) - \mathcal C(Y_0) \bigr) \Bigr] - \frac h4\, \nabla^2 G(Y_0) : \Delta \mathcal C(Y_0) - h\, \nabla \mathcal C(Y_0) : \nabla^3 G(Y_0) \Bigr| \Le C K h^{\frac32} (1 + |Y_0|)^8 .
    \label{eq: gaussian covariance mean}
\end{equation}
By \eqref{eq: one step operators} with $Y_0 = y$ and \eqref{eq: operator A}, inserting \eqref{eq: gaussian covariance mean} into \eqref{eq: gaussian one step split} gives \eqref{eq: gaussian one step}.
\end{proof}

\subsection{Proof of Theorem~\ref{thm: gaussian bias}}
\label{app: gaussian proof}

The proof of Theorem~\ref{thm: gaussian bias} replaces the mean of a function under $\mu_h$ by its mean under $\pi$, and Lemma~\ref{lem: lipschitz comparison} bounds the error of this replacement by applying Theorem~\ref{thm: bias} to the heat flow of the function.

\begin{lemma}
\label{lem: lipschitz comparison}
Under Assumptions~\ref{ass: U} and \ref{ass: gaussian}, for every $h \in (0,h_0]$ and $P \Ge 2$, the invariant distribution $\mu_h$ of NC-SGLM satisfies, for every $\psi \in C^1(\mathbb R^d)$ with $\norm{\nabla \psi}_\infty < \infty$,
\begin{equation}
    |\mu_h(\psi) - \pi(\psi)| \Le C h^{\frac12}\, \norm{\nabla \psi}_\infty .
    \label{eq: lipschitz comparison}
\end{equation}
\end{lemma}

\begin{proof}[Proof of Lemma~\ref{lem: lipschitz comparison}]
For $\tau \in (0,1]$, we define the heat flow $\psi_\tau$ of $\psi$ by
\begin{equation}
    \psi_\tau(x) := \mathbb E\bigl[ \psi( x + \sqrt\tau\, \chi ) \bigr] , \qquad \chi \sim \mathcal N(0, I_d) , \qquad x \in \mathbb R^d .
    \label{eq: lipschitz heat flow}
\end{equation}
Then $\norm{\psi_\tau - \psi}_\infty \Le (\tau d)^{1/2}\, \norm{\nabla \psi}_\infty$, and $j - 1$ Gaussian integrations by parts in $\chi$ in \eqref{eq: lipschitz heat flow} give $\norm{\nabla^j \psi_\tau}_\infty \Le C \tau^{-(j-1)/2}\, \norm{\nabla \psi}_\infty$ for $j = 1, \dots, 4$. Hence Assumption~\ref{ass: f} holds with $\psi_\tau$ in place of $f$ and $C \tau^{-3/2}\, \norm{\nabla \psi}_\infty$ in place of $L$, and Theorem~\ref{thm: bias}, the bound on $\nabla^3 \phi_0$ in \eqref{eq: phi0 bounds} for the test function $\psi_\tau$ and $\norm{\nabla^3 U} \Le M$ give $|\pi_h(\psi_\tau) - \pi(\psi_\tau)| \Le C h^2 \tau^{-3/2}\, \norm{\nabla \psi}_\infty$. By \eqref{eq: numerical invariant}, $\pi_h(\psi_{h/2}) = \mu_h\bigl( (\psi_{h/2})_{h/2} \bigr) = \mu_h(\psi_h)$. Hence the bounds on $\psi_\tau - \psi$ with $\tau = h$ and $\tau = h/2$, and on $\pi_h(\psi_\tau) - \pi(\psi_\tau)$ with $\tau = h/2$, give
\begin{equation*}
    |\mu_h(\psi) - \pi(\psi)| \Le \norm{\psi - \psi_h}_\infty + |\pi_h(\psi_{h/2}) - \pi(\psi_{h/2})| + \norm{\psi_{h/2} - \psi}_\infty \Le C h^{\frac12}\, \norm{\nabla \psi}_\infty ,
\end{equation*}
which is \eqref{eq: lipschitz comparison}.
\end{proof}

\begin{proof}[Proof of Theorem~\ref{thm: gaussian bias}]
Let $h \in (0,h_0]$ and $P \Ge 2$. By Appendix~\ref{app: gaussian setting}, the proof of Theorem~\ref{thm: bias} applies and gives the solutions $\tilde\Phi_h^\star$ of \eqref{eq: Phi} and $\Phi_h^\star$ of \eqref{eq: Phi0}, the identity \eqref{eq: solutions difference} and the bound \eqref{eq: lm part}. By \eqref{eq: numerical invariant} and \eqref{eq: modified test function}, $\pi_h(f) - \widebar\pi_h(f) = \mu_h(\tilde f_h) - \widebar\mu_h(\tilde f_h)$. We show
\begin{equation}
    \Bigl| \mu_h(\tilde f_h) - \widebar\mu_h(\tilde f_h) - \frac{h^2}P\, \mathsf K^{\mathrm{SG}}(f) \Bigr| \Le C L\, \frac{h^{\frac52}}P ,
    \label{eq: gaussian batch part}
\end{equation}
which, with \eqref{eq: lm part} and \eqref{eq: lm coefficient}, gives \eqref{eq: gaussian bias bound}.

To prove \eqref{eq: gaussian batch part}, we integrate \eqref{eq: Phi poisson} against the invariant distribution $\mu_h$ of NC-SGLM:
\begin{equation}
    h \bigl( \mu_h(\tilde f_h) - \widebar\mu_h(\tilde f_h) \bigr) = \mu_h\Bigl( \mathcal P_h (\tilde\phi_h - \tilde\Phi_h^\star) - \widebar{\mathcal P}_h (\tilde\phi_h - \tilde\Phi_h^\star) \Bigr) .
    \label{eq: gaussian batch identity}
\end{equation}
By \eqref{eq: Phi poisson},
\begin{equation}
    \tilde\phi_h - \tilde\Phi_h^\star = \bigl( \widebar{\mathcal P}_h \tilde\phi_h + h \tilde f_h \bigr) - \widebar{\mathcal P}_h \tilde\Phi_h^\star - h\, \widebar\mu_h(\tilde f_h) ,
    \label{eq: gaussian solution split}
\end{equation}
where the constant $h\, \widebar\mu_h(\tilde f_h)$ cancels in \eqref{eq: gaussian batch identity}. By the bound on $\tilde\Phi_h^\star$ in \eqref{eq: Phi}, Lemma~\ref{lem: lm semigroup} with $F = \tilde\Phi_h^\star$ gives
\begin{equation*}
    \bigl\| \nabla^j (\widebar{\mathcal P}_h \tilde\Phi_h^\star)(y) \bigr\| \Le C L h^{2 - \frac j2} (1 + |y|)^6 \Le C L h^{\frac12} (1 + |y|)^6 , \qquad j = 2, 3 , \qquad y \in \mathbb R^d ,
\end{equation*}
and Lemma~\ref{lem: one step comparison} with $G = \widebar{\mathcal P}_h \tilde\Phi_h^\star$ and $K = C L h^{1/2}$, together with $\mu_h(|y|^{12}) \Le C$ of Lemma~\ref{lem: invariant}, gives
\begin{equation}
    \Bigl| \mu_h\Bigl( \mathcal P_h (\widebar{\mathcal P}_h \tilde\Phi_h^\star) - \widebar{\mathcal P}_h (\widebar{\mathcal P}_h \tilde\Phi_h^\star) \Bigr) \Bigr| \Le C L\, \frac{h^{\frac72}}P .
    \label{eq: gaussian Phi part}
\end{equation}
By \eqref{eq: U bounds}, the state $y + \widebar D_0$ after the LM step from the initial state $Y_0 = y$ satisfies $\norm{\nabla_y^j (y + \widebar D_0)} \Le C$ for $j = 1, \dots, 4$. Then \eqref{eq: modified class bounds}, \eqref{eq: f bounds} and the chain rule under the expectations in \eqref{eq: one step operators} and \eqref{eq: modified test function} give $\widebar{\mathcal P}_h \tilde\phi_h + h \tilde f_h \in C^4(\mathbb R^d)$ and
\begin{equation}
    \norm{\nabla^j (\widebar{\mathcal P}_h \tilde\phi_h + h \tilde f_h)}_\infty \Le C L , \qquad j = 1, \dots, 4 .
    \label{eq: gaussian smooth parts}
\end{equation}
Hence \eqref{eq: gaussian batch identity}--\eqref{eq: gaussian Phi part}, Lemma~\ref{lem: gaussian one step} with $G = \widebar{\mathcal P}_h \tilde\phi_h + h \tilde f_h$ and $K = C L$ of \eqref{eq: gaussian smooth parts} and $\mu_h(|y|^{12}) \Le C$ give
\begin{equation}
    \Bigl| h \bigl( \mu_h(\tilde f_h) - \widebar\mu_h(\tilde f_h) \bigr) - \frac{h^3}P\, \mu_h\bigl( \mathcal A (\widebar{\mathcal P}_h \tilde\phi_h + h \tilde f_h) \bigr) \Bigr| \Le C L\, \frac{h^{\frac72}}P .
    \label{eq: gaussian batch expansion}
\end{equation}
By \eqref{eq: gaussian batch expansion}, \eqref{eq: gaussian batch part} follows from
\begin{equation}
    \Bigl| \mu_h\bigl( \mathcal A (\widebar{\mathcal P}_h \tilde\phi_h + h \tilde f_h) \bigr) - \mathsf K^{\mathrm{SG}}(f) \Bigr| \Le C L h^{\frac12} .
    \label{eq: coefficient convergence}
\end{equation}

To prove \eqref{eq: coefficient convergence}, we first replace $\mu_h$ by $\pi$. By \eqref{eq: operator A}, \eqref{eq: gaussian smooth parts}, \eqref{eq: covariance derivatives} and \eqref{eq: U bounds}, $\norm{\nabla \mathcal A (\widebar{\mathcal P}_h \tilde\phi_h + h \tilde f_h)}_\infty \Le C L$, and Lemma~\ref{lem: lipschitz comparison} with $\psi = \mathcal A (\widebar{\mathcal P}_h \tilde\phi_h + h \tilde f_h)$ gives
\begin{equation}
    \Bigl| \mu_h\bigl( \mathcal A (\widebar{\mathcal P}_h \tilde\phi_h + h \tilde f_h) \bigr) - \pi\bigl( \mathcal A (\widebar{\mathcal P}_h \tilde\phi_h + h \tilde f_h) \bigr) \Bigr| \Le C L h^{\frac12} .
    \label{eq: gaussian mean comparison}
\end{equation}

It remains to compare $\pi(\mathcal A (\widebar{\mathcal P}_h \tilde\phi_h + h \tilde f_h))$ with $\mathsf K^{\mathrm{SG}}(f)$. By \eqref{eq: tilde F star} and \eqref{eq: solutions difference},
\begin{equation*}
    \widebar{\mathcal P}_h \tilde\phi_h + h \tilde f_h = \phi_0 + \Phi_h^\star - \tilde F^\star + c_h + h\, \tilde\pi_h(\tilde f_h) ,
\end{equation*}
so that, by \eqref{eq: gaussian smooth parts} and \eqref{eq: phi0 bounds}, $\Phi_h^\star - \tilde F^\star$ is in $C^4(\mathbb R^d)$ with bounded derivatives of orders $1$ to $4$, and
\begin{equation}
    \mathcal A (\widebar{\mathcal P}_h \tilde\phi_h + h \tilde f_h) = \mathcal A \phi_0 + \mathcal A (\Phi_h^\star - \tilde F^\star) .
    \label{eq: gaussian A phi0 split}
\end{equation}
Since $\pi(x) \Le C e^{-m|x|^2/8}$ \citep[Lemma~11]{ye2026sglm} and $\nabla \pi = -\pi\, \nabla U$, integrating by parts gives
\begin{equation*}
    \pi\bigl( \nabla \mathcal C : \nabla^3 \phi_0 \bigr) = \pi\Bigl( \nabla^2 \phi_0 : \bigl( (\nabla U \cdot \nabla) \mathcal C - \Delta \mathcal C \bigr) \Bigr) .
\end{equation*}
Hence \eqref{eq: operator A} and \eqref{eq: sg coefficient} give
\begin{equation}
    \pi(\mathcal A \phi_0) = \frac18\, \pi\Bigl( \nabla^2 \phi_0 : \bigl( 4\, (\nabla U \cdot \nabla) \mathcal C - 3\, \Delta \mathcal C + 2\, \mathcal C\, \nabla^2 U \bigr) \Bigr) = \mathsf K^{\mathrm{SG}}(f) .
    \label{eq: gaussian coefficient identity}
\end{equation}
Integrating by parts gives $\pi(\mathcal A (\Phi_h^\star - \tilde F^\star)) = \int_{\mathbb R^d} (\Phi_h^\star - \tilde F^\star)\, \mathcal A^* \pi\, \D x$, where $\mathcal A^*$ is the adjoint in $L^2(\mathbb R^d)$, and
\begin{equation}
    \mathcal A^* \pi = \frac18 \sum_{i,j=1}^d \partial_i \partial_j \bigl( (\Delta \mathcal C)_{ij}\, \pi \bigr) - \frac12 \sum_{i,j,k=1}^d \partial_i \partial_j \partial_k \bigl( \partial_k \mathcal C_{ij}\, \pi \bigr) + \frac14 \sum_{i,j=1}^d \partial_i \partial_j \bigl( (\mathcal C\, \nabla^2 U)_{ij}\, \pi \bigr) .
    \label{eq: gaussian A adjoint}
\end{equation}
Since $\nabla \pi = -\pi\, \nabla U$, \eqref{eq: gaussian A adjoint}, \eqref{eq: covariance derivatives} and \eqref{eq: U bounds} give $|(\mathcal A^* \pi)(x)| \Le C (1 + |x|)^3\, \pi(x)$. Hence \eqref{eq: gaussian A phi0 split}, \eqref{eq: gaussian coefficient identity}, the bound on $\Phi_h^\star$ in \eqref{eq: Phi0}, the bound \eqref{eq: F bound} on $\tilde F^\star$ and the moments of $\pi$ \citep[Lemma~11]{ye2026sglm} give
\begin{equation*}
    \Bigl| \pi\bigl( \mathcal A (\widebar{\mathcal P}_h \tilde\phi_h + h \tilde f_h) \bigr) - \mathsf K^{\mathrm{SG}}(f) \Bigr| = \Bigl| \pi\bigl( \mathcal A (\Phi_h^\star - \tilde F^\star) \bigr) \Bigr| \Le C L h ,
\end{equation*}
which, with \eqref{eq: gaussian mean comparison}, gives \eqref{eq: coefficient convergence}.
\end{proof}

\end{document}